\documentclass[10pt,oneside]{article}

\usepackage[T1]{fontenc}
\usepackage{lmodern}
\IfFileExists{newtxtext.sty}{\usepackage{newtxtext}}{\usepackage{times}} 

\usepackage{amsmath,amssymb,amsthm,mathtools}
\usepackage{graphicx,booktabs}
\usepackage{xcolor}
\definecolor{brick}{RGB}{121,48,38}

\usepackage[letterpaper,left=2.8cm,textwidth=15.8cm,top=2.6cm,
            textheight=22.4cm,headheight=14pt,headsep=0.55cm]{geometry}
\usepackage{titlesec}
\titleformat{\section}{\normalfont\normalsize\bfseries}{\thesection.}{0.5em}{}
\titlespacing*{\section}{0pt}{1.4\baselineskip plus .3\baselineskip minus .1\baselineskip}{0.6\baselineskip}
\titleformat{\subsection}{\normalfont\normalsize\itshape}{\thesubsection.}{0.5em}{}
\titlespacing*{\subsection}{0pt}{1.0\baselineskip plus .2\baselineskip minus .1\baselineskip}{0.4\baselineskip}
\titleformat{\subsubsection}[runin]{\normalfont\normalsize\itshape}{\thesubsubsection.}{0.5em}{}[.]

\usepackage{etoolbox}
\appto\appendix{\titleformat{\section}{\normalfont\normalsize\bfseries}{Appendix \thesection.}{0.5em}{}}

\usepackage{fancyhdr}
\fancypagestyle{plain}{\fancyhf{}\fancyfoot[C]{\small\thepage}}

\usepackage[font=small,labelsep=period,skip=6pt]{caption}
\newenvironment{paperabstract}
  {\par\vspace{1.1em}\small
   \list{}{\leftmargin=1.4cm\rightmargin=1.4cm\parsep=0pt}\item\relax}
  {\endlist\par\vspace{0.4em}}

\usepackage[hyperfootnotes=false,colorlinks,linkcolor=brick,citecolor=brick,urlcolor=brick]{hyperref}
\hypersetup{
  pdftitle={Vortex crystallization in rapidly rotating Bose--Einstein condensates. I. Single-crystal selection and bulk vortex density},
  pdfauthor={Giovanni Di Fratta and Valeriy V. Slastikov},
  bookmarksnumbered=true
}

\numberwithin{equation}{section}

\newtheorem{theorem}{Theorem}[section]
\newtheorem{lemma}[theorem]{Lemma}
\newtheorem{proposition}[theorem]{Proposition}
\newtheorem{corollary}[theorem]{Corollary}
\theoremstyle{remark}
\newtheorem*{example}{Example}
\newtheorem{remark}[theorem]{Remark}

\newcommand{\R}{\mathbb R}
\newcommand{\C}{\mathbb C}
\newcommand{\Z}{\mathbb Z}
\newcommand{\eps}{\varepsilon}
\newcommand{\dd}{\,\mathrm d}
\renewcommand{\le}{\leqslant}
\renewcommand{\ge}{\geqslant}

\newcommand{\op}{\operatorname}
\newcommand{\Ree}{\operatorname{Re}}
\newcommand{\Imt}{\operatorname{Im}\tau}
\newcommand{\dist}{\operatorname{dist}}
\newcommand{\supp}{\operatorname{supp}}
\newcommand{\Span}{\operatorname{span}}
\newcommand{\covol}{\operatorname{covol}}

\newcommand{\av}[1]{\langle #1\rangle_\triangle}

\newcommand{\E}{\mathcal E}
\newcommand{\F}{\mathcal F}
\newcommand{\Egp}{\mathcal E_\Omega^{\mathrm{GP}}}
\newcommand{\Zs}{\mathcal Z}
\newcommand{\G}{\mathcal G_\delta}

\newcommand{\bt}{b_\triangle}
\newcommand{\ltri}{\Lambda_\triangle}
\newcommand{\utri}{U_\triangle}
\newcommand{\gtri}{\gamma_\triangle}
\newcommand{\T}{\mathcal T_\triangle}

\newcommand{\rhotf}{\rho_*}
\newcommand{\rhoom}{\rho_{*,\Omega}}
\newcommand{\muTF}{\mu_\Omega}
\newcommand{\vtrap}{V_\Omega}
\newcommand{\vout}{V_{\mathrm{out}}}

\newcommand{\byeq}[2]{\overset{\text{\scriptsize\eqref{#1}}}{#2}}
\newcommand{\bylemma}[2]{\overset{\text{\scriptsize Lemma~\ref{#1}}}{#2}}

\begin{document}
\thispagestyle{plain}
\begin{center}
 {\Large Vortex crystallization in rapidly rotating Bose--Einstein condensates\par}
 \vspace{0.45em}
 {\large\itshape I. Single-crystal selection and bulk vortex density\par}
 \vspace{1.3em}
 {\normalsize Giovanni Di Fratta\textsuperscript{1}
  and Valeriy V. Slastikov\textsuperscript{2}\par}
 \vspace{0.7em}
 {\small\itshape
  \textsuperscript{1}Dipartimento di Matematica e Applicazioni
  R. Caccioppoli, Universit\`a degli Studi di Napoli Federico~II,\\
  Via Cintia, 80126 Napoli, Italy\\[2pt]
  \textsuperscript{2}School of Mathematics, University of Bristol,
  Bristol BS8 1TW, United Kingdom\par}
\end{center}
{\let\thefootnote\relax\footnotetext{Email\quad
 \href{mailto:giovanni.difratta@unina.it}{giovanni.difratta@unina.it},
 \href{mailto:valeriy.slastikov@bristol.ac.uk}{valeriy.slastikov@bristol.ac.uk}}}
\begin{paperabstract}

We prove single-crystal selection for the vortex lattice of a
two-dimensional Gross--Pitaevskii condensate in an isotropic harmonic
trap as the angular velocity $\Omega$ approaches the critical value
$1$. At unit coupling, every ground state, and more generally every
mass-one constrained stationary state whose energy exceeds the minimum
by $o(1-\Omega)$, has a single rotated and translated triangular lattice
fitting all physical vortices throughout every fixed interior fraction
of the condensate. Bulk vortices are simple, have degree $+1$, and have
six Delaunay neighbors; moreover, the total squared bond error tends to
zero and the root-mean-square displacement from the fitted lattice
vanishes in units of the vortex spacing.

At the next scale the lattice exhibits a nontrivial accumulated
deformation. We determine the first correction to the smooth vortex
count and the corresponding outward displacement, and show that the
total squared displacement remains bounded away from zero. Without
stationarity, the same near-minimality condition yields strong $L^2$
crystallization of the particle density by a single triangular
microscopic pattern modulated by the Thomas--Fermi profile. For the
zeros of the lowest-Landau-level projection, we classify all possible
first-order displacement limits: their divergence is fixed, while an
arbitrary locally square-integrable divergence-free component may occur.
We also identify the first energy correction due to the higher Landau
levels.

\vspace{0.7em}

\vspace{0.3em}
\end{paperabstract}
\raggedbottom

\section{Introduction and main results}\label{sec:intro}

\begin{figure}[t]
 \centering
 \includegraphics{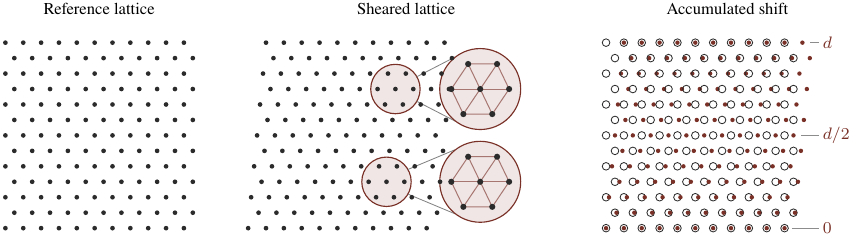}
 \caption{A small shear across many rows. Starting with the triangular
 lattice of bond length $d$ (left), shift row $j$ to the right by $jd/m$,
 $0\le j\le m$, with $m=12$ here. The two enlarged neighborhoods
 (middle) agree after translation. On the right, open circles mark the
 original sites and solid dots their images. Halfway up, the shift is
 $d/2$. The top row has moved by a full spacing $d$ and again appears
 aligned except at the ends.}
 \label{fig:drift}
\end{figure}

A triangular array of vortices can look undistorted in every fixed window
and still drift by a full lattice spacing across the sample. A shear of
size $1/m$ across $m$ rows has precisely this effect
(Figure~\ref{fig:drift}). The issue for a rapidly rotating condensate
is whether such an accumulated drift can occur in a ground state as the
cloud expands.

We prove that it cannot occur arbitrarily. A ground state in an isotropic
harmonic trap selects a single triangular lattice throughout the bulk:
after one rotation and one translation, the vortices approach the sites of
this lattice in mean square, and their bond vectors approach those of the triangular
array. At the same time, the lattice is not perfectly rigid. We determine the systematic outward
displacement in smooth radial averages and show that its total effect
remains visible in the limit.

\emph{The physical question.}
In the Gross--Pitaevskii description of a rotating Bose--Einstein
condensate, vortices are the zeros of a complex order parameter and carry
quantized circulation. This description arises from the rotating
many-body problem in the dilute limit~\cite{ls}. As the rotation frequency
approaches the trap frequency, the effective confinement weakens and the
condensate expands, while the distance between neighboring vortices
remains of order one. Large triangular vortex arrays have been observed
experimentally~\cite{abo}, and ordered arrays persist even at rotation
frequencies very close to the trap frequency~\cite{schweikhard}.

This raises a natural question: how does an almost rigid vortex lattice
accommodate the strong inhomogeneity of the condensate near its boundary?
A striking observation is that the lattice spacing varies only weakly even
where the particle density changes substantially~\cite{codd}. Such a small
variation, accumulated over many cells, produces a systematic deficit in
the number of vortices relative to a perfectly uniform lattice. Sheehy and
Radzihovsky related this effect to the inhomogeneity of the underlying
superfluid density~\cite{sr,sr2}. In the regime considered here, this mechanism
leads to a characteristic radial vortex deficit together with an outward
displacement of the lattice from its ideal uniform configuration~\cite{wbp}.

\emph{The mathematical question.}
Near the centrifugal limit, rotation acts as an effective magnetic field,
and to leading order the condensate is described by the lowest Landau
level (LLL)~\cite{ho,fetter,cooper}. The same mathematical structure
appears in the theory of type~II superconductors near the upper critical
field~\cite{abrikosov,ss03,as07,fk11}. In this regime the interaction energy is governed
by the Abrikosov parameter. Among lattices, its minimum is
attained by the triangular lattice~\cite{kra,montgomery}. The corresponding lower bound holds on rectangular
magnetic tori with an integer number of flux quanta~\cite[Theorems~8.5 and~8.6]{dfs}. The same
triangular value has been shown to govern the leading interaction energy
without imposing periodicity on the admissible LLL fields~\cite{dfs}.

What, then, does this leading-order theory actually determine? It selects
the triangular lattice structure, but it does not determine the precise
positions of the vortices. Translations and rotations leave the bulk
energy unchanged, while a defect affecting only finitely many cells
becomes invisible after averaging over an expanding cloud. More generally,
a deformation may be arbitrarily small on every fixed window and yet
accumulate to a displacement of the order of one lattice spacing across
the sample, as Figure~\ref{fig:drift} illustrates. Thus leading-order
crystallization does not by itself give a global description of the vortex
array.

The first task of this paper is to recover the individual vortices from the
energy. To distinguish configurations on the scale of a single lattice
cell, one must compare energies with an error smaller than the contribution
of one cell. At this precision the restriction to the lowest Landau level
is no longer sufficient: a small occupation of higher Landau levels
produces a non-negligible energy gain. We compute this correction in
Corollary~\ref{co:energy}. Once it is accounted for, the remaining
estimates become sufficiently rigid that their equality cases determine
the vortex lattice. This leads to the single-crystal selection result of
Theorem~\ref{th:main}.

The second task is to describe the small but cumulative deformation of this 
lattice caused by the inhomogeneous condensate density. We show that the same 
finer-scale analysis detects this deformation through a deficit in the smooth 
vortex count. This deficit fixes every first-order displacement limit up to 
the addition of a divergence-free field; see Theorems~\ref{th:bulk-count} 
and \ref{th:displacement-limits}. The picture that emerges is
therefore a two-scale one: the leading-order energy selects the triangular
crystal, while the finer energy scale determines how that crystal is
positioned and deformed inside the condensate.

Throughout we work within the Gross--Pitaevskii description. The strongly
correlated many-body regimes that may arise at still higher rotation rates
lie outside the scope of the present work~\cite{fetter,cooper}.

\subsection{The Gross--Pitaevskii model and its two length scales}\label{sec:model}

We normalize the trap frequency and the interaction coefficient to one.
For $y=(y_1,y_2)\in\R^2$ write \mbox{$Jy=y^\perp=(-y_2,y_1)$}.
At angular speed $0<\Omega<1$, the Gross--Pitaevskii energy in the
rotating frame is
\begin{equation}\label{eq:GP}
 \Egp(\Psi)=\int_{\R^2}
 \left(\big|(\nabla-i\Omega y^\perp)\Psi\big|^2
       +(1-\Omega^2)|y|^2|\Psi|^2+|\Psi|^4\right)\dd y .
\end{equation}
We minimize~\eqref{eq:GP} over
\[
 \Psi\in H^1(\R^2;\C),\qquad
 \|\Psi\|_2=1,\qquad |y|\Psi\in L^2(\R^2).
\]
The magnetic term represents the rotation, the residual quadratic
potential confines the condensate, and the quartic term describes the
repulsive interaction. For every fixed $\Omega<1$, the direct method
gives a minimizer, and standard elliptic regularity makes every minimizer
smooth.

Our interest is in the rapid-rotation limit $\Omega\uparrow1$.
In this limit the residual confinement becomes weak and the condensate
expands, while the vortex spacing remains of order one in the physical
variable $y$. Consequently two very different length scales appear.
One is the scale of the entire condensate, on which the particle density
has a nontrivial limiting profile; the other is the scale of a single
vortex cell, on which the triangular lattice is visible. We introduce
coordinates adapted to each of these scales.

\medskip
\noindent\emph{The macroscopic scale.}
Set
\begin{equation}\label{eq:macro}
 \eps=\sqrt{1-\Omega},\qquad
 x=\sqrt\eps\,y,\qquad
 \psi(x)=\eps^{-1/2}\Psi(x/\sqrt\eps),\qquad
 \rho_\eps=|\psi|^2 .
\end{equation}
The normalization is chosen so that $\|\psi\|_2=1$. The radius of the
condensate in the physical $y$-plane is of order $\eps^{-1/2}$, and hence
the rescaled $x$-variable keeps the cloud at order-one size. This is the
natural scale for describing the slowly varying particle density and its
Thomas--Fermi limit.

The leading-order theory obtained in~\cite{dfs} is most naturally stated
on this scale. Let $\bt$ denote the triangular Abrikosov constant. The
limiting functional on nonnegative densities of mass one is
\begin{equation}\label{eq:previousF}
 \F(\rho)
   =2\int_{\R^2}|x|^2\rho(x)\dd x
    +\bt\int_{\R^2}\rho(x)^2\dd x .
\end{equation}
Its unique minimizer is the inverted parabola
\begin{equation}\label{eq:tf}
 s=\sqrt{2\bt/\pi},\qquad
 \rhotf(x)=\frac{(s-|x|^2)_+}{\bt},
 \qquad
 e_*=\F(\rhotf)=\frac{4s}{3}.
\end{equation}
For ground states,
\[
 \rho_\eps\rightharpoonup\rhotf\quad\text{in }L^2(\R^2),
 \qquad
 \min\Egp=2\Omega+\eps e_*+o(\eps)
\]
as $\Omega\uparrow1$~\cite[Corollary~2.5]{dfs}.
Thus the macroscopic density converges weakly to the Thomas--Fermi profile $\rhotf$,
supported on $B_{\sqrt s}$.

This description determines the large-scale density but deliberately
averages over the vortex lattice. In particular, translating or rotating
a triangular array leaves the Abrikosov constant unchanged. To locate
individual vortices we therefore need a second scale.

\medskip
\noindent\emph{The vortex-cell scale.}
The magnetic field associated with the vector potential
$\Omega y^\perp$ has strength $2\Omega$. One flux quantum therefore
occupies physical area $\ell_\Omega^2$, where $2\Omega\ell_\Omega^2=2\pi$.
We accordingly set
\begin{equation}\label{eq:microscale}
 \ell_\Omega=\sqrt{\pi/\Omega},\qquad
 z=\frac{y}{\ell_\Omega},\qquad
 \delta=\sqrt\eps\,\ell_\Omega,\qquad
 x=\delta z,\qquad
 u(z)=\psi(\delta z).
\end{equation}
In the $z$-plane a vortex cell has area one. The same cell has area
$\delta^2$ in the macroscopic $x$-plane, and
\[
 \delta\longrightarrow0\qquad\text{as }\Omega\uparrow1.
\]
Thus $\delta$ measures the separation between the two scales: a single
vortex cell becomes microscopic when viewed on the scale of the whole
condensate.

The rescaling also gives
\[
 \int_{\R^2}|u|^2\dd z=\delta^{-2}=:N.
\]
Hence $N$ is of the same order as the number of vortex cells in the
condensate. On the $z$-scale the cloud has radius of order
$\delta^{-1}$, while the vortex spacing is of order one. This is the
scale on which we formulate the crystallization results.

We normalize the reference triangular lattice so that one primitive cell
also has area one. Let
\begin{equation}\label{eq:geometry}
 \tau=\tfrac12+i\tfrac{\sqrt3}{2},\qquad
 \Imt=\tfrac{\sqrt3}{2},\qquad
 d=(\Imt)^{-1/2},
\end{equation}
and set
\[
 \ltri
 =d\bigl(\Z(1,0)+\Z(\tfrac12,\Imt)\bigr).
\]
Its nearest-neighbor distance is $d$, its primitive-cell area is one,
and its reciprocal lattice
\[
 \ltri^*
 =\{k\in\R^2:k\cdot\ell\in\Z
                  \text{ for every }\ell\in\ltri\}
\]
is $J\ltri$. We use $\ell,\ell'$ for sites of $\ltri$ and
$\gamma,\gamma'$ for points of $\ltri^*$.

With this normalization the triangular Abrikosov constant appearing in
the macroscopic functional~\eqref{eq:previousF} is
\begin{equation}\label{eq:btri}
 \bt
 =\sum_{\gamma\in\ltri^*}e^{-\pi|\gamma|^2}
 =\sum_{\ell\in\ltri}e^{-\pi|\ell|^2}
 \simeq1.1596.
\end{equation}
In~\cite[Theorems~2.2 and~8.1]{dfs}, this value was obtained by minimizing
the quartic interaction ratio over local lowest-Landau-level fields,
without imposing periodicity. The same constant therefore links the two
descriptions: on the macroscopic scale it enters the limiting
Thomas--Fermi density, while on the microscopic scale it is generated by
the triangular vortex pattern.

For reference, the three coordinate systems are summarized in
Table~\ref{tab:scales}. The physical coordinate $y$ describes the original
condensate; the macroscopic coordinate $x$ keeps the whole cloud at
order-one size; and the cell coordinate $z$ keeps the vortex spacing at
order one.

\begin{table}[ht]
\centering\small
\caption{The three coordinate systems. The $x$-scale resolves the
macroscopic density profile, whereas the $z$-scale resolves individual
vortex cells.}
\label{tab:scales}
\renewcommand{\arraystretch}{1.25}
\setlength{\tabcolsep}{6pt}
\begin{tabular}{@{}lllll@{}}
\toprule
Coordinate & Field & Mass & Cell area & Cloud radius\\
\midrule
physical $y$
 & $\Psi$ & $1$
 & $\ell_\Omega^2$ & $O(\eps^{-1/2})$\\
macroscopic $x=\sqrt\eps\,y$
 & $\psi$ & $1$
 & $\delta^2$ & $\sqrt s$\\
cell $z=x/\delta$
 & $u$ & $N=\delta^{-2}$
 & $1$ & $\sqrt s/\delta$\\
\bottomrule
\end{tabular}
\end{table}

The two rescaled variables will be used for different purposes throughout
the paper. The $x$-variable describes the slowly varying envelope
$\rhotf$, while the $z$-variable resolves the oscillatory vortex pattern.
The main results below show how these two descriptions fit together:
locally, the vortices form a single triangular crystal on the $z$-scale,
but the crystal carries a slowly varying displacement across the cloud on the
$x$-scale.

\subsection{Main results}

We now state the main results. Their common hypothesis is that the energy excess
lies below the scale of a single vortex cell. More precisely, we consider
mass-one families $\Psi_\Omega$, $\Omega\uparrow1$, in the form domain
of~\eqref{eq:GP} such that
\begin{equation}\label{eq:near-min}
 \Egp(\Psi_\Omega)-\min\Egp=o(1-\Omega).
\end{equation}
Recall that $\eps=\sqrt{1-\Omega}$ and
$\delta=\sqrt\eps\,\ell_\Omega$. Since one vortex cell occupies a
fraction of order $\delta^2$ of the macroscopic cloud, its contribution to the
physical energy above $2\Omega$ is of order $\eps\delta^2$.

Thus~\eqref{eq:near-min} asks for energy control at a precision
finer than the contribution of one cell. This is the scale at which the
position of the vortex lattice becomes visible.

There are two levels of conclusions. The energy bound alone already
determines the oscillatory particle density and the zeros of the
lowest-Landau-level projection. To identify the zeros of the original
field we additionally assume that $\Psi_\Omega$ is a constrained
stationary state, that is, that the first variation of~\eqref{eq:GP}
vanishes on the mass sphere. Ground states satisfy both assumptions.

We first state the crystallization result for the physical vortices. Since
the cell coordinate $z$ keeps the vortex spacing of order one, the whole
condensate occupies a disk whose radius diverges like $\delta^{-1}$.
To stay away from the boundary while still observing a macroscopic
fraction of the cloud, for $0<\eta<1$ we set
\begin{equation}\label{eq:bulk-disk}
 D_{\eta,\delta}
   :=B_{\eta\sqrt{s}/\delta}(0).
\end{equation}
Thus $D_{\eta,\delta}$ expands in the cell plane, whereas $\delta D_{\eta,\delta}=B_{\eta\sqrt s}(0)$
is a fixed interior fraction of the Thomas--Fermi disk in macroscopic
coordinates. All statements below are made on such fixed bulk fractions.

For a family $\Psi_\Omega$, let $u_\Omega$ denote the corresponding field
in cell coordinates, as in~\eqref{eq:microscale}. Whenever $u_\Omega$ has a continuous
representative, we use it and write \mbox{$\Zs_\Omega :=\{z\in\R^2:u_\Omega(z)=0\}$}
for its set of vortices. A vortex is called \emph{simple} if the real
derivative $D u_\Omega(z)$ is invertible; its degree is then the sign of
$\det D u_\Omega(z)$.

We shall also use the Voronoi and Delaunay structures of the vortex set.
For a locally finite set of points, the Voronoi cell of a point consists
of those locations that are at least as close to that point as to any
other. Two points are \emph{Delaunay neighbors} if their Voronoi cells
share an edge. Where exactly three cells meet at each Voronoi vertex,
as proved for bulk vortices in Section~\ref{sec:develop}, the corresponding Delaunay triangulation joins such
neighboring points. Equivalently, a Delaunay triangle is formed by three
points whose Voronoi cells meet at a common vertex.

There is a minor boundary issue in using this construction on a finite
observation region. If one formed the Voronoi diagram using only the
vortices inside $D_{\eta,\delta}$, vortices near its boundary could acquire
artificial neighbors simply because the points immediately outside the
disk had been discarded. We therefore fix $0<\eta<\eta'<1$
and define the Voronoi and Delaunay structures near
$D_{\eta,\delta}$ using the vortex set in the larger disk
$D_{\eta',\delta}$. Since both disks remain a fixed positive distance
from the edge of the condensate on the macroscopic scale, this convention
removes only this artificial boundary effect.

We use $\ltri$ for the unit-cell triangular lattice defined
in~\eqref{eq:geometry}, whose nearest-neighbor distance is $d$. Two sites
$\ell,\ell'\in\ltri$ are called adjacent, and we write $\ell\sim\ell'$,
when $|\ell-\ell'|=d$.

The first main result says that, throughout every fixed bulk fraction,
all physical vortices belong to one and the same triangular crystal.

\begin{theorem}[Single-crystal selection in the bulk]
\label{th:main}
Let $\Psi_\Omega$, $\Omega\uparrow1$, be mass-one constrained stationary
states satisfying~\eqref{eq:near-min}.
Then there exist, for each $\Omega$, a rotation
$Q_\Omega\in SO(2)$ and a translation $t_\Omega\in\R^2$ such that the
following conclusions hold simultaneously on every fixed interior
fraction of the cloud.

Fix $0<\eta<\eta'<1$, and use the Voronoi--Delaunay structure determined
by the vortices in $D_{\eta',\delta}$ as described above. For $\Omega$
sufficiently close to one, every vortex $z\in\Zs_\Omega\cap D_{\eta,\delta}$
is simple and has degree $+1$. It has exactly six Delaunay neighbors,
all lying within distance $4d/3$.

Moreover, the vortices in the bulk can be labelled by sites of the
triangular lattice. We write $z_\ell\in\Zs_\Omega$
for the vortex carrying the label $\ell\in\ltri$. The labelling can be
chosen compatibly on nested bulk disks: if
$0<\eta_1<\eta_2<1$, the labelling on $D_{\eta_1,\delta}$ is the
restriction of that on $D_{\eta_2,\delta}$.

Define on the labelled vortices $Y_\Omega(z_\ell)=\ell$
and extend $Y_\Omega$ affinely over the Delaunay triangles. Then
$Y_\Omega$ is injective on $D_{\eta,\delta}$; every Delaunay triangle
contained in $D_{\eta,\delta}$ is mapped onto an elementary triangle of
$\ltri$, and every lattice site in the image of $Y_\Omega$ has exactly
one vortex preimage. Furthermore,
\begin{equation}\label{eq:gradmain}
 \bigl\|
 \nabla Y_\Omega-Q_\Omega^{-1}
 \bigr\|_{L^\infty(D_{\eta,\delta})}
 \longrightarrow0
 \qquad\text{as }\Omega\uparrow1.
\end{equation}

Finally, compare each labelled vortex with the corresponding site of the
single rigid lattice $Q_\Omega\ltri+t_\Omega$.
Set
\begin{equation}\label{eq:vortex-displacement-definition}
 a_\ell:=Q_\Omega\ell+t_\Omega,
 \qquad
 h_\ell:=z_\ell-a_\ell .
\end{equation}
Then, in cell units,
\begin{align}
 \sum_{\substack{\ell,\ell'\in\ltri,\ |\ell-\ell'|=d\\
                  z_\ell,z_{\ell'}\in D_{\eta,\delta}}}
 |h_{\ell'}-h_\ell|^2
 &\longrightarrow0,
 \label{eq:bonds}\\
 \delta^2
 \sum_{z_\ell\in D_{\eta,\delta}}
 |h_\ell|^2
 &\longrightarrow0 .
 \label{eq:positions}
\end{align}
Each unoriented nearest-neighbor pair is counted once in~\eqref{eq:bonds}.
\end{theorem}

Theorem~\ref{th:main} contains three levels of information. First, the
vortex array has the correct local topology: every bulk vortex is simple,
has degree $+1$, and has six Delaunay neighbors. Second, these local
triangular configurations fit together into a \emph{single crystal}.
The same rotation $Q_\Omega$ and translation $t_\Omega$ work throughout
every fixed interior fraction of the cloud. In particular, dislocations,
vacancies and grain boundaries are excluded in the bulk.

The quantitative estimates describe how closely this crystal approximates
the actual vortex array. Equation~\eqref{eq:bonds} is especially strong:
the \emph{total} squared error in the nearest-neighbor vectors tends to
zero, without normalization by the number of bonds. By contrast,
\eqref{eq:positions} is a mean-square statement for the positions. Since
a fixed bulk fraction contains order $\delta^{-2}$ vortices, it says that
the root-mean-square displacement from the fitted lattice tends to zero
in units of the vortex spacing.

This does not imply that the cumulative displacement disappears. A displacement
of order $\delta$ at each of order $\delta^{-2}$ vortices is invisible in
the mean-square statement~\eqref{eq:positions}, while the corresponding
total squared displacement and smooth counting correction can remain of
order one. The second main theorem shows that such a first-order effect is
indeed forced by the inhomogeneous Thomas--Fermi profile.

\medskip
\noindent\emph{Vortex deficit and accumulated displacement.}
A rigid triangular lattice has one vortex per unit cell in the $z$-plane,
and hence vortex density $\delta^{-2}$ in macroscopic coordinates. We
compare the actual vortex count with this reference density using smooth
test functions to avoid the fluctuations caused by cells
intersecting the boundary of an observation region.

\begin{figure}[t]
 \centering
 \includegraphics[width=10.9cm]{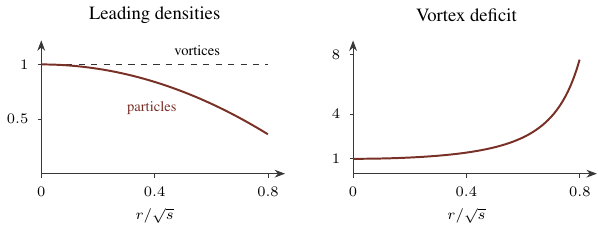}
 \caption{Macroscopic particle profile and vortex deficit.
 Left, the normalized particle density
 $\rhotf(r)/\rhotf(0)=1-r^2/s$ decreases across the cloud, whereas the
 leading vortex density is constant. Right, the magnitude of the
 correction in~\eqref{eq:bulk-count}, normalized by its value at the
 center, grows as $(1-r^2/s)^{-2}$. Both plots are restricted to
 $r\le0.8\sqrt{s}$.}
 \label{fig:bulk-profiles}
\end{figure}

\begin{theorem}[Vortex deficit and outward displacement]
\label{th:bulk-count}
Under the assumptions of Theorem~\ref{th:main}, for every real
$\varphi\in C_c^\infty(B_{\sqrt{s}})$ the physical vortices satisfy
\begin{equation}\label{eq:bulk-count}
\begin{aligned}
 \lim_{\Omega\uparrow1}
 \left(
   \sum_{z \in \Zs_\Omega}\varphi(\delta z)
   -\delta^{-2}\int_{\R^2}\varphi(x)\dd x
 \right)
 &=
 \frac{1}{4\pi}
 \int_{B_{\sqrt{s}}}\log\rhotf\,\Delta\varphi\dd x
 \\
 &=
 -\frac{s}{\pi}
 \int_{B_{\sqrt{s}}}
 \frac{\varphi(x)}{(s-|x|^2)^2}\dd x .
\end{aligned}
\end{equation}
The sum includes each zero with
$\delta z\in\supp\varphi$ once.

Fix any rigid fit $a_\ell=Q_\Omega\ell+t_\Omega$ satisfying
\eqref{eq:positions} on every fixed bulk disk, and set $h_\ell=z_\ell-a_\ell$.
Then, for $0<\eta<1$ and $\supp\varphi\subset B_{\eta\sqrt{s}}$, we have
\begin{equation}\label{eq:displacement}
 \lim_{\Omega\uparrow1}
 \delta
 \sum_{z_\ell\in D_{\eta,\delta}}
 h_\ell\cdot\nabla\varphi(\delta a_\ell)
 =
 \int_{B_{\eta\sqrt{s}}}
 \frac{x\cdot\nabla\varphi(x)}
      {2\pi(s-|x|^2)}\dd x .
\end{equation}
Consequently, for every fixed $0<\eta<1$,
\begin{equation}\label{eq:positionlower}
 \liminf_{\Omega\uparrow1}
 \sum_{z_\ell\in D_{\eta,\delta}}|h_\ell|^2
 \ge
 \frac{1}{4\pi}
 \left(
   \frac{1}{1-\eta^2}
   +\log(1-\eta^2)-1
 \right)
 >0.
\end{equation}
\end{theorem}
The theorem reveals the deformation that is invisible in the
single-crystal statement. For every nonnegative bulk test function that
is not identically zero, the correction in~\eqref{eq:bulk-count} is
strictly negative: the smooth vortex count has a deficit relative to the
uniform reference lattice (Figure~\ref{fig:bulk-profiles}). The corresponding deficit density increases
toward the edge of the condensate as
\[
 \left(1-\frac{|x|^2}{s}\right)^{-2}.
\]
Thus the lattice becomes asymptotically triangular on the scale of each
cell while retaining a cumulative deformation across the cloud.

The direction of the forced part of this deformation is particularly
transparent. Define
\begin{equation}\label{eq:radial-field}
 V(x)
   =-\frac{1}{4\pi}\nabla\log\rhotf(x)
   \byeq{eq:tf}{=}
   \frac{x}{2\pi(s-|x|^2)},
 \qquad x\in B_{\sqrt s}.
\end{equation}
Choosing radial test functions in~\eqref{eq:displacement} shows that the
radial component detected in smooth averages is
\begin{equation}\label{eq:radial-profile}
 \frac{r}{2\pi(s-r^2)}.
\end{equation}
This quantity is positive for $0<r<\sqrt s$, so the forced radial
displacement is outward.

Equations~\eqref{eq:positions} and~\eqref{eq:positionlower} capture the
two scales of the phenomenon. The root-mean-square displacement over the bulk vortices tends to zero in cell units, but the total squared
displacement does not: for every fixed bulk fraction it remains bounded
away from zero. In particular,~\eqref{eq:positions} rules out the shear shown in
Figure~\ref{fig:drift}.

Theorems~\ref{th:main} and~\ref{th:bulk-count} are the two principal
statements about the physical vortices. We next record three refinements
of this picture. The first shows that much of the crystallization is already
encoded in the energy, without using the Euler--Lagrange equation. The
second identifies the energetic correction that appears beyond the
lowest Landau level. The third describes exactly how much freedom remains
in the first-order displacement field.

\medskip
\noindent\emph{Crystallization of the particle density.}
The convergence $\rho_\eps\rightharpoonup\rhotf$
describes the condensate only on the macroscopic scale. It averages over
individual vortex cells and therefore loses the order-one oscillations of
the density inside each cell. Our next result recovers these oscillations.

Let $\Psi_\Omega$ be a mass-one family satisfying
\eqref{eq:near-min}. As in~\eqref{eq:macro}, set
\begin{equation}\label{eq:density-rescaling-reminder}
 \psi_\Omega(x)
   :=\eps^{-1/2}\Psi_\Omega(x/\sqrt\eps),
 \qquad
 \rho_\eps(x):=|\psi_\Omega(x)|^2 .
\end{equation}
Thus $\rho_\eps$ is the particle density viewed on the macroscopic
$x$-scale. Passing to cell coordinates as in~\eqref{eq:microscale}, we
also write $u_\Omega(z):=\psi_\Omega(\delta z)$,
so that
\begin{equation}\label{eq:density-cell-relation}
 \rho_\eps(x)=|u_\Omega(x/\delta)|^2 .
\end{equation}

Let $q_\triangle^0$ denote the $\ltri$-periodic density of the normalized
triangular lowest-Landau-level state, translated so that its zeros are the
sites of $\ltri$ and normalized to have cell average one. An explicit
theta-function representation is given in~\eqref{eq:theta}. The function
$q_\triangle^0$ describes the density profile inside one ideal triangular
vortex cell.

The following theorem says that the full condensate density is, to
leading order in strong $L^2$, the product of the slowly varying
Thomas--Fermi envelope and one microscopic triangular pattern.

\begin{theorem}[Strong crystallization of the density]
\label{th:density}
Let $\Psi_\Omega$, $\Omega\uparrow1$, be a mass-one family in the form
domain of~\eqref{eq:GP} satisfying~\eqref{eq:near-min}. Then there
exist rotations $Q_\Omega\in SO(2)$ and translations
$t_\Omega\in\R^2$ such that
\begin{equation}\label{eq:density}
 \left\|
 \rho_\eps(x)
 -
 \rhotf(x)\,
 q_\triangle^0\!
 \left(Q_\Omega^{-1}(x/\delta-t_\Omega)\right)
 \right\|_{L^2(\R^2)}
 \longrightarrow0 .
\end{equation}
\end{theorem}

\begin{figure}[t]
 \centering
 \includegraphics{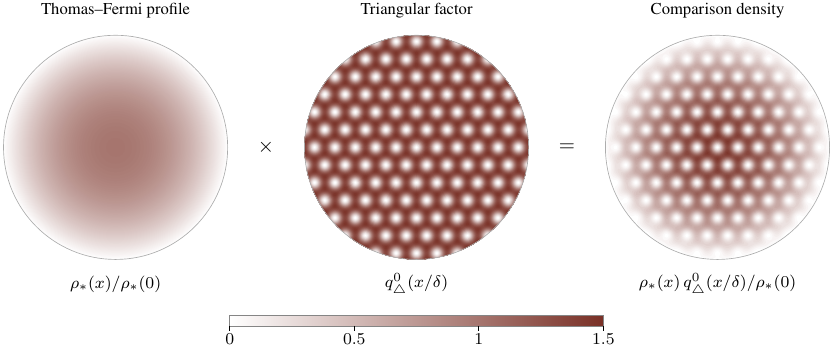}
 \caption{The two scales in~\eqref{eq:density}. The Thomas--Fermi
 profile gives the slowly varying macroscopic envelope, while
 $q_\triangle^0$ supplies the triangular modulation on the vortex-cell
 scale. The same rigid motion of the triangular pattern is used
 throughout the cloud.}
 \label{fig:density}
\end{figure}

Thus the Thomas--Fermi profile is only the slowly varying envelope of the
density. On the vortex-cell scale the density retains an order-one
triangular modulation, and Theorem~\ref{th:density} shows that the same
rotation and translation of this microscopic pattern work throughout the
cloud (Figure~\ref{fig:density}).

In particular, these oscillations do not disappear in strong $L^2$.
Since $q_\triangle^0$ has cell average one and \mbox{$\left\langle(q_\triangle^0-1)^2\right\rangle_\triangle=\bt-1$},
periodic averaging in~\eqref{eq:density} gives
\[
 \|\rho_\eps-\rhotf\|_{L^2(\R^2)}^2
 \longrightarrow
 (\bt-1)\|\rhotf\|_{L^2(\R^2)}^2 .
\]
Thus weak convergence to $\rhotf$ hides a nonvanishing microscopic
$L^2$ defect, whose leading-order structure is precisely the triangular
vortex pattern.

The same analysis also gives geometric information about the dominant
lowest-Landau-level component of the condensate. Since this is a
different conclusion from the density approximation, we record it
separately.

\begin{corollary}[Crystallization of the lowest-Landau-level projection]
\label{co:projected-crystallization}
Let $\Psi_\Omega$ satisfy the assumptions of
Theorem~\ref{th:density}, let $u_\Omega$ be its cell-scale
representation, and let $p_\Omega:=P u_\Omega$
be the orthogonal projection onto the lowest Landau level in cell
coordinates. Then the zeros of $p_\Omega$ satisfy the conclusions of
Theorems~\ref{th:main} and~\ref{th:bulk-count}, with $p_\Omega$ in place
of $u_\Omega$. The rotation $Q_\Omega$ and translation $t_\Omega$ may be
chosen to be the same as in Theorem~\ref{th:density}.
\end{corollary}

The distinction between the theorem and the corollary is useful. The
energy bound~\eqref{eq:near-min} alone already determines the
microscopic density pattern and crystallizes the zeros of the
lowest-Landau-level projection. Stationarity is needed only when one wants
to transfer this geometric information from $p_\Omega$ to the physical
zeros of $u_\Omega$, as in Theorems~\ref{th:main}
and~\ref{th:bulk-count}.

\medskip
\noindent\emph{The first correction to the energy.}
The precision needed for Theorem~\ref{th:main} also reveals an energetic
effect that is absent at leading order. The condensate is predominantly,
but not exactly, in the lowest Landau level. Allowing a small component
in the higher Landau levels lowers the energy by an amount of the same
order as the contribution of a single vortex cell.

Let $E_\Omega^{\mathrm{LLL}}$ denote the minimum of~\eqref{eq:GP} among
mass-one fields satisfying the lowest-Landau-level constraint
\[
 (2\partial_{\bar y}+\Omega y)\Psi=0,
 \qquad y=y_1+iy_2.
\]
The coefficient of the resulting energy gain is a local quantity: it is
determined entirely by the response of one ideal triangular cell to the
higher Landau levels. Set
\begin{equation}\label{eq:gamma-intro}
 \gtri
 =
 \av{
 \Ree\bigl(
   \overline{\mathcal N(\utri)}\,
   S\mathcal N(\utri)
 \bigr)},
 \qquad
 \mathcal N(v)=|v|^2v,
\end{equation}
where $\utri$ is the normalized triangular lowest-Landau-level field
introduced in~\eqref{eq:theta}, $\av{\cdot}$ denotes the average over one
period cell, and $S$ is the inverse of the shifted magnetic Laplacian on
the higher Landau levels, extended by zero on the lowest level; see
Section~\ref{sec:relaxation}.

\begin{corollary}[Energy gain from the higher Landau levels]
\label{co:energy}
The constant $\gtri$ is positive. With $\eps=\sqrt{1-\Omega}$,
\begin{align}
 E_\Omega^{\mathrm{LLL}}
   &=2\Omega+\eps e_*+o(\eps^2),
   \label{eq:lllminimum}\\
 \min\Egp
   &=2\Omega+\eps e_*
     -\frac{4\gtri}{\bt}\eps^2
     +o(\eps^2).
   \label{eq:physicalenergy}
\end{align}
\end{corollary}

Thus the lowest-Landau-level problem and the full Gross--Pitaevskii
problem agree at leading order but separate at the next order:
\[
 E_\Omega^{\mathrm{LLL}}-\min\Egp
 =
 \frac{4\gtri}{\bt}\eps^2+o(\eps^2).
\]
This is precisely the single-cell energy scale identified above. The
positive difference has a simple interpretation: once the
lowest-Landau-level constraint is removed, the condensate can lower its
energy by developing a small component in the higher Landau levels.
For higher Landau levels in type~II superconductors, see~\cite{lr}.

This correction is also essential for the crystallization argument.
Before the residual energy can be used to control vortex positions, the
higher-Landau-level gain must first be identified and removed. In cell
coordinates the corresponding gain is
\[
 4\gtri\int_{\R^2}\rhotf^3,
\]
and~\eqref{eq:tf} gives
$\int_{\R^2}\rhotf^3=1/(\pi\bt)$. Section~\ref{sec:energyproof} derives
the expansion above and shows that the slow variation of the
Thomas--Fermi envelope produces no additional contribution at this
order.

\medskip
\noindent\emph{First-order displacement fields.}
We now ask what remains of the vortex displacement after the single
rigid triangular lattice has been removed. We formulate this first-order
theory for the projected zeros of general near-minimizers and then explain
what can be said about the physical vortices.

Let $\Psi_\Omega$ be a mass-one family satisfying the near-minimality
condition~\eqref{eq:near-min}. Let $u_\Omega$ be its cell-scale
representation and set $p_\Omega:=Pu_\Omega$,
where $P$ is the orthogonal projection onto the lowest Landau level.
By Corollary~\ref{co:projected-crystallization}, the zeros of $p_\Omega$
form a single triangular crystal throughout every fixed bulk fraction.
We denote these projected zeros by $\zeta_\ell$ for $\ell\in\ltri$,
and write $a_\ell=Q_\Omega\ell+t_\Omega$
for the corresponding sites of the fitted rigid lattice.

If $\Psi_\Omega$ is in addition a constrained stationary state, then
Theorem~\ref{th:main} gives the analogous single-crystal description for
the physical zeros of $u_\Omega$, which we denote by $z_\ell$. Thus, in
the full Gross--Pitaevskii problem, $\zeta_\ell$ always refers to the
zeros of the lowest-Landau-level projection, while $z_\ell$ refers to the
physical vortices. For arbitrary near-minimizers, the energy bound alone does not
imply the corresponding conclusions for the physical vortices.

We next identify the scale at which the residual displacement first
becomes visible. For every fixed $0<R<\sqrt s$, the single-crystal
estimates give
\[
 \delta^2\sum_{\delta\zeta_\ell\in B_R}
 |\zeta_\ell-a_\ell|^2\longrightarrow0,
\]
so the root-mean-square displacement tends to zero in cell units. On the
other hand, the counterpart of~\eqref{eq:positionlower} for the
projected zeros gives a strictly positive lower bound for
\[
 \sum_{\delta\zeta_\ell\in B_R}|\zeta_\ell-a_\ell|^2.
\]
Since a fixed macroscopic bulk region contains order $\delta^{-2}$
vortices, the root-mean-square displacement is bounded below by
$c_R\delta$ for some $c_R>0$. A matching upper bound need not hold,
even after optimizing the rigid fit (Remark~\ref{rem:noncompact}).

Set $D:=B_{\sqrt s}$.
On the macroscopic triangulation with vertices
$\delta\zeta_\ell$, define the piecewise affine displacement field
$H_\delta$ by
\begin{equation}\label{eq:scaled-nodes}
 H_\delta(\delta\zeta_\ell)
   :=\frac{\zeta_\ell-a_\ell}{\delta}.
\end{equation}
Thus $H_\delta$ records the first-order deformation left after the
global rotation and translation of the crystal have been removed.

The restriction on possible limits of $H_\delta$ is already contained
in the displacement identity of Theorem~\ref{th:bulk-count}, applied to
the projected zeros through
Corollary~\ref{co:projected-crystallization}. Suppose that, along a
subsequence,
\[
 H_\delta\to H
 \qquad\text{locally in }L^2(D;\R^2).
\]
Then for every $\varphi\in C_c^\infty(D)$,
\begin{equation}\label{eq:first-order-divergence}
 \int_D H\cdot\nabla\varphi\,\dd x
 =
 \int_D V\cdot\nabla\varphi\,\dd x,
\end{equation}
where $V$ is the radial field defined in~\eqref{eq:radial-field}.
Equivalently,
\begin{equation}\label{eq:divergence-constraint}
 \op{div}(H-V)=0
 \qquad\text{in }\mathcal D'(D).
\end{equation}

This gives a precise interpretation of the information contained in the
smooth vortex-counting law. It does not determine the full displacement
field. Rather, it determines its divergence. The inhomogeneous
Thomas--Fermi profile fixes this divergence, with the radial field $V$ as
a canonical representative, while any divergence-free addition is
invisible to~\eqref{eq:first-order-divergence}.

The next theorem shows that there is no further restriction at this
energy precision.

\begin{theorem}[Classification of first-order displacement limits]
\label{th:displacement-limits}
Let $\Psi_\Omega$, $\Omega\uparrow1$, be mass-one families satisfying the
near-minimality condition~\eqref{eq:near-min}. Let $u_\Omega$ be the
corresponding cell-scale fields and $p_\Omega:=Pu_\Omega$
their projections onto the lowest Landau level. Denote the zeros of
$p_\Omega$ by $\zeta_\ell$, labelled by $\ell\in\ltri$ as in
Corollary~\ref{co:projected-crystallization}, and choose an admissible
rigid fit $a_\ell=Q_\Omega\ell+t_\Omega$.
A fit is admissible if~\eqref{eq:gradmain}, \eqref{eq:bonds}
and~\eqref{eq:positions} hold for the projected zeros on every fixed
bulk disk.
Form the piecewise affine displacement field $H_\delta$ as in
\eqref{eq:scaled-nodes}. As the near-minimizing family and the admissible
rigid fit vary, the set of all possible strong
$L^2_{\mathrm{loc}}(D;\R^2)$ limits of $H_\delta$, as
$\Omega\uparrow1$, is exactly
\begin{equation}\label{eq:displacement-class}
 \left\{
 V+W:
 W\in L^2_{\mathrm{loc}}(D;\R^2),\qquad
 \op{div}W=0
 \ \text{in }\mathcal D'(D)
 \right\}.
\end{equation}
The set of all possible weak
$L^2_{\mathrm{loc}}(D;\R^2)$ limits is the same.

Moreover, every field in~\eqref{eq:displacement-class} can be realized
by a near-minimizing family $\Psi_\Omega$ in the full Gross--Pitaevskii
problem for which both the projected zeros and the physical vortices 
have the same strong first-order displacement limit \(H\), with respect 
to the same admissible rigid fit.
\end{theorem}

The theorem has two parts. The necessity of
\eqref{eq:divergence-constraint} follows from the weighted displacement
identity: every limiting first-order displacement has the same divergence
as $V$. The converse is stronger. Every divergence-free field $W$ can
occur at this scale while preserving the near-minimal energy condition.
Thus the energy and the vortex-counting law determine the compressive
part of the deformation, but leave its divergence-free part free.

A simple example is a slowly varying rotation. If $W(x)=\omega(|x|)Jx$,
then $\op{div}W=0$.
Hence a radially varying twist of the triangular array may be
superimposed on the universal outward field $V$ without changing the
first-order counting law. This does not contradict the single-crystal
statement of Theorem~\ref{th:main}. For a smooth macroscopic twist, the
displacement of each vortex is of order $\delta$ in cell units, while the
change in displacement between neighboring vortices is of order
$\delta^2$. Both vanish at the scale resolved by the single-crystal
theorem, while the displacement itself remains visible after the
$1/\delta$ magnification in~\eqref{eq:scaled-nodes}.

Although $V$ is not the only possible first-order displacement, it is
distinguished variationally. On every centered bulk disk it is the
minimum-$L^2$ representative of the class~\eqref{eq:displacement-class}.

\begin{corollary}[Sharpness of the displacement bound]
\label{co:sharp-displacement}
Let $0<R<\sqrt s$ and let
\[
 H=V+W,\qquad
 \op{div}W=0,
\]
be any attainable first-order limit. Then
\begin{equation}\label{eq:orthogonal-defect}
 \int_{B_R}|H|^2\dd x
 =
 \int_{B_R}|V|^2\dd x
 +
 \int_{B_R}|H-V|^2\dd x .
\end{equation}
If
\[
 H_\delta\to H
 \qquad\text{strongly in }L^2_{\mathrm{loc}}(D;\R^2),
\]
then
\begin{equation}\label{eq:first-order-energy-limit}
 \int_{B_R}|H|^2\dd x
 =
 \lim_{\Omega\uparrow1}
 \sum_{\delta\zeta_\ell\in B_R}
 |\zeta_\ell-a_\ell|^2 .
\end{equation}
In particular, the lower bound in~\eqref{eq:positionlower} is sharp for the projected zeros of Corollary~\ref{co:projected-crystallization}:
there exist near-minimizing families and admissible rigid fits
for which equality is attained in the limit on every fixed centered bulk disk. In the full Gross--Pitaevskii problem, the realizing families can be
chosen so that the same limiting statement also holds for the physical
vortices $z_\ell$.
This construction does not establish attainment among
stationary states or ground states.
\end{corollary}

Consequently, the radial field $V$ is the unique attainable first-order
displacement of least $L^2$ norm on every centered bulk disk. It is the
part of the deformation forced by the inhomogeneous Thomas--Fermi
profile. The remaining divergence-free component represents genuine
first-order freedom that is invisible to the smooth vortex-counting law
and is not selected by the near-minimal energy condition at the precision
considered here.
For the deformation of the ground-state lattice, see the companion paper~\cite{dfsII}.

\subsection{Related work and the rigidity input}

\medskip
\noindent\emph{Abrikosov lattices and rapidly rotating condensates.}
The triangular vortex lattice originates in the Abrikosov theory of
type-II superconductivity~\cite{abrikosov,kra}. In rotating
Bose--Einstein condensates the analogous regime appears when the
rotation frequency approaches the trapping frequency. Ho observed that
in this limit the one-particle Hamiltonian is naturally organized into
Landau levels and proposed a lowest-Landau-level description of
condensates containing many vortices~\cite{ho}; see also the reviews
\cite{cooper,fetter}. Experiments subsequently reached rotation
frequencies close to the centrifugal limit and observed large vortex
arrays in and near the lowest-Landau-level regime~\cite{schweikhard,codd}.

The lowest-Landau-level formulation~\cite{abn,ab08} was developed mathematically by
Aftalion, Blanc and Nier, who placed the problem in the
Bargmann--Fock setting~\cite{bargmann} and analyzed the relation between the microscopic
vortex structure and the slowly varying condensate profile. The
triangular Abrikosov state also plays a distinguished role in the
lowest-Landau-level dynamics. Germain, Schwinte and Thomann recently
proved linear stability of the hexagonal Abrikosov lattice, and
instability of rectangular lattices, for the periodic lowest-Landau-level
equation~\cite{gst}.

\medskip
\noindent\emph{Inhomogeneous density and distorted vortex lattices.}
A trapped condensate is not spatially homogeneous, and this creates a
basic tension between the almost uniform vortex spacing and the strongly
varying particle density. This effect was recognized early in the
lowest-Landau-level literature~\cite{ckr,abnpra}. Watanabe, Baym and Pethick showed that a
Thomas--Fermi profile can be produced within the lowest Landau level by
allowing a nearly triangular vortex lattice to deform slowly across the
cloud~\cite{wbp}. Aftalion, Blanc and Dalibard derived the corresponding
interior law for radial lattice distortions~\cite{abd}, and Aftalion and
Blanc studied the optimal distorted lattice within this framework
\cite{ab}. Baym, Pethick, Gifford and Watanabe subsequently developed an
elastic theory of nonuniform vortex lattices and related the lattice
displacement directly to the gradient of the particle density
\cite{bpgw}.

These works already contain the physical mechanism behind the outward
displacement in Theorem~\ref{th:bulk-count}. In the present normalization
their formulas give the radial first-order profile
\[
 \frac{r}{2\pi(s-r^2)},
\]
or equivalently the field
\[
 -\frac{1}{4\pi}\nabla\log\rhotf .
\]
Our result differs in that no radial deformation ansatz is imposed: the
displacements are recovered from the zeros themselves, and
Theorem~\ref{th:displacement-limits} identifies the full freedom left
after the divergence has been fixed.

Rigorous results on the macroscopic density developed in parallel.
Nguyen and Rougerie established the Thomas--Fermi profile for rapidly
rotating condensates in a range of fast-rotation regimes~\cite{nr}. In a
different regime, associated with the onset and distribution of
vorticity rather than the dense lowest-Landau-level lattice considered
here, Correggi and Rougerie obtained nonuniform limiting vorticity
measures~\cite{cr}; see also the London-type description of Sheehy and
Radzihovsky~\cite{sr}. These results concern the coarse-grained vortex
distribution and do not resolve the individual lattice sites in the
regime studied in the present paper.

\medskip
\noindent\emph{The macroscopic variational limit and the triangular
coefficient.}
The immediate starting point for the present work is~\cite{dfs}. There
we proved the Thomas--Fermi $\Gamma$-limit for the rapidly rotating
Gross--Pitaevskii functional and identified its effective interaction
coefficient with the triangular Abrikosov constant $\bt$. In particular,
for almost minimizers the macroscopic density converges to
$\rhotf$, and the sharp value $\bt$ is obtained without imposing
periodicity on the local lowest-Landau-level fields.

An important feature of that result is precisely what it does
\emph{not} determine. The coefficient $\bt$ gives the optimal energy per
cell and identifies the triangular value, but the $\Gamma$-limit averages
over the vortex scale. It does not by itself say that the same triangular
lattice persists throughout an expanding cloud, nor does it identify the
individual vortex positions. Local defects, changes of phase or
orientation between distant regions, and deformations accumulating over
many cells may all be invisible at that precision. The present paper
starts one scale lower: the assumption $\Egp(\Psi_\Omega)-\min\Egp=o(1-\Omega)$
resolves the energy below that of a single vortex cell and is strong
enough to recover the individual projected zeros and one rigid triangular fit
throughout every fixed bulk fraction.

The identification of $\bt$ in~\cite{dfs} uses the sharp Gaussian
minorant of~\cite[Theorem~1.2]{atomic}. Its role is to produce a Fourier lower bound
whose contact set contains the nonzero reciprocal shells of the triangular
lattice. This belongs to the broader Fourier-interpolation approach to
sharp crystallization inequalities~\cite{cohnkumar}, whose higher-dimensional prototype
is the universal optimality theorem of Cohn, Kumar, Miller, Radchenko
and Viazovska~\cite{ckmrv}. The same contact-circle structure is a
central input in the rigidity argument of the present paper.

\medskip
\noindent\emph{Crystallization and the problem of rigidity.}
The distinction between minimizing an energy density and selecting one
global crystal is familiar in crystallization theory. For systems of
particles with prescribed positions as the variables, Theil proved
two-dimensional crystallization for a class of short-range pair
potentials~\cite{theil}; see~\cite{bl} for a general review. For
Ginzburg--Landau vortices, Sandier and Serfaty derived the renormalized
energy governing the microscopic vortex arrangement and proved that the
triangular lattice minimizes it within the class of lattices~\cite{ss}.
Recent work of Muratov and Simon gives computer-assisted crystallization
and rigidity results for planar Coulomb systems in large periodic boxes
\cite{ms,mslog}.

These results also illustrate an obstruction relevant here. An energy
per unit area may be asymptotically optimal even when a bounded number of
defects is present, or when a small local distortion accumulates over a
large system. Hence triangular minimality at the level of an energy
density is not by itself a single-crystal theorem. In the present
problem this distinction is especially important because the vortex
positions are not independent variables: they must first be recovered as
the zeros of a complex lowest-Landau-level field.

\medskip
\noindent\emph{Rigidity in the lowest Landau level.}
A closely related recent result is due to Cheng~\cite{cheng}. Under a
Gaussian Fourier-certificate hypothesis, Cheng proves the sharp
triangular Abrikosov ratio on compatible magnetic tori, classifies the
equality cases, and establishes quantitative stability there. His
analysis also exhibits the obstruction caused by accumulation: on
growing tori, a vanishing averaged Abrikosov deficit can coexist with a
nonvanishing root-mean-square displacement of the zeros from every
single triangular crystal. Thus local or averaged triangularity alone
does not control a crystal over a region containing an increasing number
of cells.

Our hypothesis is precisely at the scale that excludes this
accumulation. The energy excess is $o(1)$ in cell units rather than
merely $o(\text{number of cells})$. To exploit this stronger information
we need two forms of rigidity. The first identifies the possible local
limits in the plane; the second glues these local limits into one rigid
motion across the entire bulk.

The first is the following deterministic rigidity statement, proved in
this paper. Suppose
\[
 U(z)=e^{-\pi|z|^2/2}F(z)
\]
is a bounded nonzero entire lowest-Landau-level field and every
frequency $k\in\supp\widehat{|U|^2}$
satisfies $(\Imt)|k|^2\in\Z$.
Then $U$ is the triangular lowest-Landau-level state up to scale,
constant phase, rotation and magnetic translation. In particular, all
its zeros are simple and form a rotated translate of $\ltri$; see
Theorem~\ref{th:deterministic} and Lemma~\ref{lem:circles}.

The point is that the shell condition alone is radial and therefore does
not prescribe the directions of the Fourier frequencies. The additional
rigidity comes from the fact that these frequencies belong to the
Fourier transform of the modulus squared of a \emph{single holomorphic
field}. In the representation~\eqref{eq:direct-pairs}, Fourier
transformation in the relative variable acts by a quarter-turn. Combining
this relation with the contact-circle condition yields an arithmetic
constraint on the signed areas spanned by pairs of frequencies.
Lemma~\ref{lem:shear} then confines the Fourier support to a lattice;
two independent periods follow, and lattice reduction identifies the
triangular cell.

This plane rigidity result converts equality in the Fourier lower bound
into local triangularity. The remaining problem is global: one must
prevent the local fits from rotating, translating or shearing slowly as
the observation point moves through a cloud containing order
$\delta^{-2}$ vortex cells. Controlling precisely this accumulation is
the purpose of the one-cell energy estimate and of the geometric
rigidity argument developed below.

\subsection{Proof strategy: from one-cell energy to a single vortex crystal}
\label{sec:architecture}

We conclude the introduction by outlining the mechanism of the proof.
The main difficulty is not to identify the triangular lattice at one
typical point, but to show that the same lattice persists throughout an
expanding cloud containing order $\delta^{-2}$ vortex cells. The proof
therefore proceeds through several rigidity levels. We first use the
one-cell energy scale to identify triangular local limits. We then upgrade
this information from typical centers to every bulk center, remove the
slow variation of the Thomas--Fermi envelope, and finally glue the local
triangular fits into one global rotation and translation. Only after this
step do we pass from the lowest-Landau-level projection to the physical
zeros and derive the first-order displacement law.

A bulk vortex cell occupies a fraction of order $\delta^2$ of the
macroscopic cloud. Since the leading energy above $2\Omega$ is of order
$\eps$, the contribution of one cell is of order
\[
 \eps\delta^2=\frac{\pi(1-\Omega)}{\Omega}.
\]
Thus the near-minimality assumption~\eqref{eq:near-min} gives precisely
the energy resolution needed to distinguish errors that accumulate over
the whole lattice.

At this scale two effects have to be separated. First, allowing a small
component in the higher Landau levels lowers the minimum energy. Second,
the slow variation of the Thomas--Fermi envelope produces a positive
contribution measuring the Fourier error from the Gaussian contact
set. The first effect gives the correction in
Corollary~\ref{co:energy}; once it has been removed, the second provides
the rigidity needed to locate the vortices.

\medskip
\noindent\emph{Step 1: identifying the field at a typical center.}
Let
\[
 p=Pu,\qquad q=|p|^2
\]
be the lowest-Landau-level projection and its density. The Fourier
identity of Lemma~\ref{lem:weightedidentity} rewrites the quartic term as
\[
 \int_{\R^2}q^2
 =
 \int_{\R^2}W\,|\widehat q|^2 .
\]
The Gaussian minorant~\cite{gauss} provides a radial weight $W$ whose
minimum is attained exactly on the contact circles defined by~\eqref{eq:nodes}.
Their union contains all nonzero reciprocal-lattice frequencies. Completing the square around
the macroscopic density then gives a bound on the total squared Fourier
error that is independent of the number of cells.

Since the bulk contains order $\delta^{-2}$ cells, this implies that the
average local error tends to zero. Lemma~\ref{lem:typical} therefore
identifies the field seen from a typical bulk center. At this stage the
same information also suffices to compute the energy gain produced by
the higher Landau levels. The comparison field has the same gain, so this
contribution cancels in the subsequent rigidity estimate
(Proposition~\ref{prop:relax}).

\medskip
\noindent\emph{Step 2: from a typical center to every center.}
Average control is not enough for a single-crystal theorem: a small
exceptional set could still contain defects or regions with a different
local orientation. The next step is therefore to obtain uniform local
rigidity throughout the bulk.

Multiplying a triangular density by the slowly varying Thomas--Fermi
envelope spreads each nonzero reciprocal-lattice frequency into a narrow
neighborhood of its contact circle. The local orientation is not yet
known, but the second angular moment on each circle is independent of
that orientation. A commutator estimate exploits this fact to produce a
lower bound for the energy concentrated near every contact circle
(Lemma~\ref{le:shell}). Poisson summation shows that the sum of these
lower bounds agrees asymptotically with the comparison upper bound
(Lemma~\ref{le:poisson}). Consequently every circle must asymptotically
saturate its lower bound, and no excess Fourier energy can remain between the
contact circles.

The Fourier error therefore tends to zero in full $L^2$ on
compact sets separated from the contact circles. A single smooth
multiplier that fixes the mean and vanishes on the positive integer
circles converts this into a uniform estimate in the cell plane.
Theorem~\ref{th:deterministic} then identifies the limit even at a
center chosen to maximize the local error
(Proposition~\ref{pr:nocore}).

\medskip
\noindent\emph{Step 3: removing the slow variation of the envelope.}
Uniform local triangularity still does not give a single crystal. The
orientation or phase of the fitted lattice could drift slowly from one
window to the next, with an error too small to be seen locally but large
after accumulation over order $\delta^{-1}$ cells.

To exclude this, we use equality on the contact circles a second time.
After dividing the density by the Thomas--Fermi envelope and subtracting
one, any smooth compactly supported Fourier multiplier whose symbol
vanishes on the contact circles produces a quantity tending to zero in
$L^2$ on the entire bulk disk $D_{\eta,\delta}$
(Lemma~\ref{le:normalized}). On a fixed window, division by the slowly
varying envelope can be realized to first order by multiplying the field
by an affine holomorphic factor, which does not change its zeros there.
The resulting linearized rigidity statement
(Lemma~\ref{lem:tangentflat}) forces the integrated squared fitting error
to vanish; see Lemma~\ref{le:tangent}.

This is the step that rules out the accumulation of small local fitting
errors.

\medskip
\noindent\emph{Step 4: from local triangular fits to one rigid lattice.}
At almost every point the corrected fit controls the distance
of the gradient of the lattice map from the rotations. Its squared
distance has vanishing integral over the full bulk disk.

Map each Delaunay triangle of the projected vortex array affinely onto
the corresponding elementary triangle of $\ltri$. The geometric rigidity
theorem of Friesecke, James and M\"uller~\cite{fjm} gives one rotation
$Q_\Omega$ controlling this map throughout the bulk. Poincar\'e's
inequality then produces one translation $t_\Omega$. This yields the
single rigid lattice $Q_\Omega\ltri+t_\Omega$
and, for the projected zeros, the single-crystal and displacement
conclusions recorded in Corollary~\ref{co:projected-crystallization}.

The same rigid motion also determines the oscillatory particle density.
Indeed, after centering the projected field at a zero, its six neighboring
zeros determine the local orientation of the triangular profile. The
mean-square displacement estimate allows the same lattice origin to be
used in every cell. The higher-Landau-level component contributes only
$O(\delta^2)$ to the macroscopic $L^2$ error, which gives the strong
density crystallization in Theorem~\ref{th:density}.

\medskip
\noindent\emph{Step 5: from projected zeros to physical vortices.}
The preceding argument requires only near-minimality and therefore
naturally controls the zeros of $p_\Omega=Pu_\Omega$.
For a general near-minimizer there is no corresponding statement about
the zeros of $u_\Omega$ itself. This is precisely where stationarity
enters.

For constrained stationary states, the Euler--Lagrange equation controls
the higher-Landau-level correction near a zero of $p_\Omega$. In the
gauge centered at such a zero, the limiting triangular field is odd, and
the leading higher-level correction vanishes at the center. This pairs
each projected zero with a unique nearby physical zero
(Lemma~\ref{le:zero-pairs}). The displacement between the two is smaller
than the scale relevant for the single-crystal estimates. Hence the same
rotation and translation fit the physical vortices, giving
Theorem~\ref{th:main}.

\medskip
\noindent\emph{Step 6: extracting the first-order displacement.}
Once the rigid lattice has been identified, the remaining deformation can
be read from the vortex-counting identity. We compute the same smooth
weighted vortex count in two different ways.

On the one hand, the divisor identity for the lowest-Landau-level field,
together with the pairing of projected and physical zeros in the
stationary case, gives the correction to the uniform vortex count. On the
other hand, Taylor expansion of the test function around the rigid sites $a_\ell=Q_\Omega\ell+t_\Omega$
expresses the same correction in terms of the vortex displacements. The
remainder is controlled by the mean-square estimate
\eqref{eq:positions}. Comparing the two formulas yields the displacement
identity~\eqref{eq:displacement} and hence the universal divergence
constraint described in Theorem~\ref{th:displacement-limits}.

The converse part of that theorem is obtained by perturbing the
triangular comparison field by a slowly varying phase before projecting
onto the lowest Landau level. To first order, this phase changes the
vortex displacement by a rotated gradient and therefore generates an
arbitrary divergence-free component. The cell identities of
Section~\ref{sec:trial} show that these perturbations do not change the
energy at the precision of~\eqref{eq:near-min}; see
Section~\ref{sec:attainable}. This proves that the radial field $V$ is
the universal part of the first-order deformation and that the remaining
divergence-free component is genuinely free at this energy scale.

\medskip
\noindent\emph{Notation.}
The variables $y$, $x$ and $z$ denote physical, macroscopic and cell
coordinates, respectively. In the cell plane we also use $t$ and $y$ for
local displacements. We write $\ell$ for a site of $\ltri$, $\gamma$ for
a frequency in $\ltri^*$ and $\Zs(v)$ for the zero set of $v$. For a
symbol $m$, $m(D)$ denotes the Fourier multiplier in the convention
\eqref{eq:fourier}. Constants $C,c$ may change from line to line and are
independent of $\Omega$.

\section{Bargmann--Fock structure and the Fourier energy}
\label{sec:fields}

The purpose of this section is to collect the lowest-Landau-level
structure used throughout the proof. We first pass from the original
Gross--Pitaevskii functional to a magnetic problem with fixed field
strength on the vortex-cell scale. We then record the projection onto the
lowest Landau level, the spectral gap above it, and the magnetic
translations used to recenter the field near different vortices. From
this point onward, unless explicitly stated otherwise, all fields in this
section are written in the cell variable $z$.

\medskip
\noindent\emph{From the Gross--Pitaevskii functional to the cell plane.}
Recall from~\eqref{eq:macro} that
\[
 \eps=\sqrt{1-\Omega},
 \qquad
 x=\sqrt\eps\,y,
 \qquad
 \psi(x)=\eps^{-1/2}\Psi(x/\sqrt\eps).
\]
Set $\hbar_\Omega:=\frac{\eps}{\Omega}$,
and on the macroscopic $x$-plane introduce
\[
 A_{\hbar_\Omega}
   :=2\partial_{\bar x}+\frac{x}{\hbar_\Omega}.
\]
The magnetic kinetic energy admits the factorization
\begin{equation}\label{eq:magnetic-factor}
 \|(\nabla-i\Omega y^\perp)\Psi\|_2^2
 =
 \|(2\partial_{\bar y}+\Omega y)\Psi\|_2^2
 +2\Omega\|\Psi\|_2^2 .
\end{equation}
Hence, on the mass sphere $\|\Psi\|_2=1$, the rescaling
\eqref{eq:macro} gives the exact identity
\begin{equation}\label{eq:exactscaled}
 \widehat{\E}_\eps(\psi)
 :=
 \frac{\Egp(\Psi)-2\Omega}{\eps}
 =
 \|A_{\hbar_\Omega}\psi\|_2^2
 +(1+\Omega)\int_{\R^2}|x|^2|\psi|^2\,\dd x
 +\int_{\R^2}|\psi|^4\,\dd x .
\end{equation}
Indeed, under~\eqref{eq:macro} the first-order magnetic term becomes
$\sqrt\eps\,A_{\hbar_\Omega}$, while the trap coefficient satisfies
\[
 \frac{1-\Omega^2}{\eps}
 =\eps(1+\Omega).
\]
The factorization~\eqref{eq:magnetic-factor}, first proved for smooth
compactly supported fields, extends to the form domain of
\eqref{eq:GP} by density.

We now pass once and for all to the vortex-cell coordinate $x=\delta z$, $u(z)=\psi(\delta z)$,
introduced in~\eqref{eq:microscale}. The choice of $\delta$ gives the
exact relation $\frac{\delta^2}{\hbar_\Omega}=\pi$,
and therefore
\[
 A_{\hbar_\Omega}
 =\delta^{-1}A,
 \qquad
 A:=2\partial_{\bar z}+\pi z.
\]
Thus the cell rescaling removes the dependence on $\Omega$ from the
magnetic operator. All lowest-Landau-level analysis below is carried out
for this fixed operator.

\medskip
\noindent\emph{The lowest Landau level and its projection.}
Let
\begin{equation}\label{eq:LL}
 L=(-i\nabla-\pi Jz)^2-2\pi,
 \qquad
 P(z,z')
 =
 \exp\!\left(
 -\frac{\pi}{2}\bigl(|z|^2+|z'|^2\bigr)
 +\pi z\bar z'
 \right),
\end{equation}
where $P$ denotes the orthogonal projection onto the lowest Landau level.
Writing $D_j=-i\partial_{z_j}-\pi(Jz)_j$,
and using $A^*=-2\partial_z+\pi\bar z$,
one obtains
\begin{equation}\label{eq:factorization}
 D_1+iD_2=-iA,
 \qquad
 [D_1,D_2]=2\pi i,
 \qquad
 L=A^*A,
 \qquad
 AA^*=A^*A+4\pi.
\end{equation}
In particular,
$\ker L=\ker A$.

Since
\[
 Av
 =
 2e^{-\pi|z|^2/2}
 \partial_{\bar z}
 \!\left(e^{\pi|z|^2/2}v\right),
\]
the lowest-Landau-level fields are precisely
\begin{equation}\label{eq:lll}
 v(z)=e^{-\pi|z|^2/2}F(z),
 \qquad
 F\ \text{entire}.
\end{equation}
When $v\in L^2(\R^2)$ these fields form $\ker L$. We shall also use the
term \emph{entire lowest-Landau-level field} for bounded or
polynomially growing fields of the form~\eqref{eq:lll}; such
infinite-mass fields arise naturally as local limits.

The monomials
\[
 \left(\frac{\pi^n}{n!}\right)^{1/2}
 z^n e^{-\pi|z|^2/2},
 \qquad n\ge0,
\]
form an orthonormal basis of $\ker L$. Summing the resulting reproducing
series gives the kernel $P(z,z')$ in~\eqref{eq:LL}. The ladder relation
in~\eqref{eq:factorization} gives
\[
 \sigma(L)=4\pi\mathbb N_0,
 \qquad
 \mathbb N_0=\{0,1,2,\ldots\}.
\]
Consequently, for every $w\in\mathcal D(A)$ with $w\perp\ker L$,
\begin{equation}\label{eq:landau-gap}
 \|L^{1/2}w\|_2^2
 \ge 4\pi\|w\|_2^2.
\end{equation}

For the cell-scale field $u$ we shall always write
\[
 u=p+w,
 \qquad
 p:=Pu,
 \qquad
 w:=(1-P)u.
\]
The dilation from the macroscopic scale to the cell scale preserves
orthogonality and identifies the two lowest-Landau-level spaces. Thus,
if $P_{\hbar_\Omega}$ denotes the orthogonal projection onto
\[
 \ker A_{\hbar_\Omega}
 =
 \left\{
 v\in L^2(\R^2):
 A_{\hbar_\Omega}v=0
 \right\},
\]
then $Pu(z) = (P_{\hbar_\Omega}\psi)(\delta z)$.
In particular, $p$ is exactly the lowest-Landau-level component of the
original condensate expressed in cell coordinates.

The Gaussian projection kernel immediately gives
\begin{equation}\label{eq:projection-bound}
 |p(z)|
 \le
 \|P(z,\cdot)\|_2\,\|p\|_2
 \byeq{eq:LL}{=}
 \|p\|_2,
 \qquad
 |P(z,z')|
 =
 e^{-\pi|z-z'|^2/2}.
\end{equation}

\medskip
\noindent\emph{Magnetic translations.}
To compare the field near different vortices we need to recenter it
without changing the magnetic gauge. For $v\in\R^2$ define
\begin{equation}\label{eq:recenter}
 (\tau_v f)(z)
 :=
 e^{-i\pi v^\perp\cdot z}f(z+v).
\end{equation}
Ordinary translation alone changes the vector potential, while the
phase in~\eqref{eq:recenter} compensates for this change. Direct
differentiation gives $D_j\tau_v=\tau_vD_j$,
and hence $\tau_v$ commutes with $A$, $A^*$, $L$ and $P$. The magnetic
translations satisfy
\begin{equation}\label{eq:weylcomp}
 \tau_{v_1}\tau_{v_2}
 =
 e^{i\pi v_1^\perp\cdot v_2}
 \tau_{v_1+v_2}.
\end{equation}

The kernel in~\eqref{eq:LL} also reproduces every bounded entire
lowest-Landau-level field of the form~\eqref{eq:lll}, even when the
field is not square-integrable. The Gaussian decay in
\eqref{eq:projection-bound} makes the integral absolutely convergent.
After recentering at $v$, the entire factor may be estimated by the
usual Cauchy inequalities. Thus, for every $0<r<R$ and every integer $j\ge0$,
\begin{equation}\label{eq:centered-cauchy}
 \|\tau_v f\|_{C^j(\overline B_r)}
 \le
 C_{j,r,R}
 \|f\|_{L^\infty(B_R(v))}.
\end{equation}
This uniform local estimate provides the compactness needed later when
the observation point moves through the expanding bulk.

\subsection{The triangular comparison field}
\label{sec:triangular-field}

The lowest-Landau-level structure by itself does not yet select a
particular vortex configuration. The role of the Abrikosov problem is to
identify the distinguished microscopic profile: at unit cell area the
optimal periodic state is triangular. This field will serve as the
reference configuration throughout the paper. Local crystallization will
mean convergence, after a suitable magnetic translation, rotation and
constant phase, to this single profile.

We first choose one convenient representative. The relation $\sqrt{\Omega}\,y=\sqrt{\pi}\,z$
from~\eqref{eq:microscale} converts our unit-area cell normalization into
the cell-area-$\pi$ normalization used in~\cite{dfs}. For the triangular
lattice in the orientation~\eqref{eq:geometry}, define
\begin{equation}\label{eq:theta}
 \utri(z)
 =
 C_\triangle
 e^{-\pi|z|^2/2+\pi z^2/2}
 \sum_{n\in\Z}
 e^{i\pi\tau n^2+2\pi i nz/d},
 \qquad
 C_\triangle^2=\sqrt2/d,
 \quad
 C_\triangle>0.
\end{equation}
The Gaussian decay of the summands gives normal convergence on compact
sets, and~\eqref{eq:theta} is of the lowest-Landau-level form
\eqref{eq:lll}. Its modulus is periodic with respect to the triangular
lattice $\ltri$. Indeed, the series is periodic under translation by
$d$, while translation by $d\tau$ followed by a shift of the summation
index multiplies it by $e^{-i\pi\tau-2\pi iz/d}$. Since
$d\Imt=1/d$, the change in this factor is exactly compensated by the
Gaussian prefactor. Hence $q_\triangle:=|\utri|^2$
is $\ltri$-periodic. The normalization in~\eqref{eq:theta} is chosen so
that its cell average is one.

\medskip
\noindent\emph{The orbit of triangular states.}
A local energy argument cannot distinguish a triangular lattice from a
rotated or translated copy of it, nor can it determine the constant
complex phase of the field. It is therefore natural to collect all
equivalent triangular profiles into a single family. Using the magnetic
translations~\eqref{eq:recenter}, set
\begin{equation}\label{eq:orbitdefinition}
 \T
 =
 \left\{
 e^{i\theta}\tau_v[\utri(Q^{-1}\cdot)]:
 Q\in SO(2),\ v\in\R^2,\ \theta\in\R
 \right\}.
\end{equation}
Thus $\T$ is precisely the family of triangular lowest-Landau-level
states obtained from the reference crystal by the symmetries relevant
to the local problem.

At a macroscopic point $x$, the corresponding local comparison fields
have amplitude $\sqrt{\rhotf(x)}$ and shape in $\T$. This is the family
that will appear in the local compactness and rigidity arguments below.

The parameters in~\eqref{eq:orbitdefinition} can be reduced to a compact
set. A magnetic translation by a lattice period preserves the modulus.
If two fields of the form~\eqref{eq:lll} have the same zeros with the
same multiplicities and the same modulus, the quotient of their entire
factors extends across the zeros and is an entire function of modulus
one; hence it is a constant phase. Using also the composition
law~\eqref{eq:weylcomp}, we may therefore restrict $Q^{-1}v$ to a closed
period cell and $\theta$ modulo $2\pi$. Consequently, $\T\subset C^\infty_{\mathrm{loc}}(\R^2)$
is compact. This elementary compactness will be used repeatedly when
passing to local limits.

\medskip
\noindent\emph{Fourier coefficients of the triangular density.}
The energy estimates later in the paper are formulated in Fourier
space, so we need the Fourier spectrum of $q_\triangle$ explicitly.
Write
\[
 \gamma
 =
 \left(\frac{j_1}{d},
       d\left(j_2-\frac{j_1}{2}\right)\right)
 \in\ltri^*,
 \qquad
 j_1,j_2\in\Z,
\]
and let $\av{\cdot}$ denote integration over one unit-area period cell.
Set
\[
 (q_\triangle)_\gamma
 :=
 \av{q_\triangle e^{-2\pi i\gamma\cdot z}}.
\]
The important feature is that the coefficients have a Gaussian
magnitude and an explicit sign.

To compute them, use the rectangle
$[0,d)\times[0,1/d)$ as a period cell. In the double series obtained
from~\eqref{eq:theta}, integration in the first coordinate selects the
pair of indices $n+j_1,n$. With $t=z_2+\frac{n+j_1/2}{d}$,
the remaining phase is
\begin{equation}\label{eq:theta-phase}
 e^{i\pi(nj_1+j_1^2/2)}
 e^{2\pi i(j_2-j_1/2)(n+j_1/2)}
 =
 (-1)^{j_1j_2}.
\end{equation}
In particular, the sign is independent of $n$. The intervals in the
$t$-variable tile $\R$, and completing the square leaves the Gaussian
integral
\begin{equation}\label{eq:theta-integral}
 dC_\triangle^2e^{-\pi\gamma_1^2/2}
 \int_{\R}
 e^{-2\pi t^2-2\pi i\gamma_2t}\,\dd t
 =
 \frac{dC_\triangle^2}{\sqrt2}
 e^{-\pi|\gamma|^2/2}
 \byeq{eq:theta}{=}
 e^{-\pi|\gamma|^2/2}.
\end{equation}
Combining~\eqref{eq:theta-phase} and~\eqref{eq:theta-integral} gives
\begin{equation}\label{eq:thetafourier}
 (q_\triangle)_\gamma
 =
 (-1)^{j_1j_2}e^{-\pi|\gamma|^2/2},
 \qquad
 \av{q_\triangle}=1,
 \qquad
 \av{q_\triangle^2}=\bt.
\end{equation}
The first identity describes the complete reciprocal-lattice spectrum
of the triangular density; the last two are respectively its
normalization and the appearance of the triangular Abrikosov constant.

\medskip
\noindent\emph{Zeros and vortex density.}
The second basic identity connects the lowest-Landau-level field to its
vortices. Let $v(z)=e^{-\pi|z|^2/2}F(z)$
be a nonzero field of the form~\eqref{eq:lll}, and let
$m_\zeta$ denote the multiplicity of a zero $\zeta$ of $F$.
Factoring $F$ locally at each zero and using
$\Delta\log|z|^2=4\pi\delta_0$, while the Gaussian contributes
$-4\pi$, gives the distributional identity
\begin{equation}\label{eq:zeros}
 \Delta\log|v|^2
 =
 4\pi
 \left(
 \sum_{\zeta:\,F(\zeta)=0}
 m_\zeta\delta_\zeta
 -
 \dd z
 \right).
\end{equation}
Thus the Laplacian of the logarithmic density records the deviation of
the vortex measure from the uniform density one. This formula will later
allow us to recover the vortex-counting correction directly from the
lowest-Landau-level density.

For the triangular state, $\log q_\triangle$ is periodic and locally
integrable. Testing~\eqref{eq:zeros} against the constant function on
the unit torus shows that there is exactly one zero, counted with
multiplicity, in each cell. The explicit theta series shows where it is:
the terms indexed by $n$ and $-n-1$ cancel at $z_0=\frac{d(1+\tau)}{2}$.
Hence this zero is simple.

It will often be more convenient to center the triangular lattice at a
zero. Translating $z_0$ to the origin multiplies the Fourier coefficient
in~\eqref{eq:thetafourier} by
\[
 e^{2\pi i\gamma\cdot z_0}
 =
 (-1)^{j_1+j_2}.
\]
The resulting sign is
\[
 (-1)^{j_1^2-j_1j_2+j_2^2}
 =
 (-1)^{(\Imt)|\gamma|^2},
\]
which depends only on $|\gamma|$. Therefore the centered density
$q_\triangle^0$ appearing in Theorem~\ref{th:density} has the full
$\pi/3$ rotational symmetry of the triangular lattice.

The two identities~\eqref{eq:thetafourier} and~\eqref{eq:zeros} are the
main outputs of this subsection. The first describes how the triangular
crystal appears in Fourier space; the second converts information about
the lowest-Landau-level field into information about its vortices. Both
will be used repeatedly in the rigidity argument.

\subsection{The Gaussian input}
\label{sec:gaussian-input}

The Fourier coefficients in~\eqref{eq:thetafourier} show where the
triangular state places its microscopic oscillations: apart from the
constant mode, they lie on the reciprocal lattice $\ltri^*$. To turn
this observation into a rigidity argument, however, it is not enough to
know the energy of the triangular state. We need a nonnegative Fourier
quantity which vanishes on the nonzero triangular frequencies and quantitatively
penalizes Fourier mass away from its zero set.

This is the role of the Gaussian minorant. It produces a radial
nonnegative weight $W$ with two complementary properties. First,
\[
 W(\gamma)=0
 \qquad
 \text{for every }0\ne\gamma\in\ltri^*,
\]
so the oscillatory Fourier modes of the triangular density incur no
cost. Second, $W$ grows at least quadratically away from its zero set.
Consequently one obtains a coercive estimate of the schematic form
(see \eqref{eq:nodes} for the definition of $\mathcal I$)
\[
 \int_{\R^2}
    \dist\!\bigl((\Imt)|k|^2,\mathcal I\bigr)^2
    |\widehat q(k)|^2\,\dd k
 \;\lesssim\;
 \int_{\R^2} W(k)|\widehat q(k)|^2\,\dd k,
\]
up to the explicit radial weight appearing in
Proposition~\ref{prop:gaussian}. Thus small excess in the weighted
Fourier energy forces the Fourier mass of $q$ to concentrate near zero and the
contact circles.

The point is that this is much stronger than the mere identity of the
minimum energy. It gives a quantitative measure of the distance from
the equality set. Combined later with the special structure
$q=|p|^2$ of a lowest-Landau-level field, this concentration near zero and the
contact circles becomes a rigidity statement for the field itself and,
ultimately, for its vortex lattice.

The construction of $W$ is the only external ingredient needed for this
step. In~\cite[Theorem~8.1]{dfs} we identified $\bt$ using the sharp
Gaussian minorant of~\cite[Theorem~1.2]{atomic}, recalled in
\cite[Theorem~8.5]{dfs}. Here we need slightly more information: not
only the contact set, but also a quadratic lower bound measuring the
distance from it. Cheng obtains such an estimate under interpolation
hypotheses~\cite[Hypothesis~4.2 and Proposition~4.3]{cheng}. We use the
September~23 construction of OpenAI~\cite{gauss}.

Our Fourier convention is
\begin{equation}\label{eq:fourier}
 \widehat f(k)
 =
 \int_{\R^2}f(z)e^{-2\pi i k\cdot z}\,\dd z.
\end{equation}
Write
\[
 G(k)=e^{-\pi|k|^2},
 \qquad
 \nu=(\Imt)|k|^2,
\]
and set
\[
 h_0=\frac25,
 \qquad
 \varkappa=\pi\left(\frac1{\Imt}-h_0\right)>2.36.
\]
The construction of~\cite{gauss} singles out the radial values
\begin{equation}\label{eq:nodes}
 \mathcal I
 =
 \bigl(12\Z+\{0,1,3,4,7,9\}\bigr)\cap(0,\infty).
\end{equation}
We call the corresponding circles $(\Imt)|k|^2\in\mathcal I$
the \emph{contact circles}. The first has radius $d$ by
\eqref{eq:geometry}, and every nonzero reciprocal-lattice point
$\gamma\in\ltri^*$ lies on one of them. Indeed,
$\ltri^*=J\ltri$, so $(\Imt)|\gamma|^2=m^2+mn+n^2$
for some $m,n\in\Z$. This number is $(m-n)^2$ modulo three, while an
even value forces $m,n$ to be even and hence the value to be divisible
by four. These elementary restrictions give precisely the relevant
nodes in~\eqref{eq:nodes}.

The following proposition supplies the quantitative positivity away
from these circles.

\begin{proposition}[Quantitative Gaussian minorant~\cite{gauss}]\label{prop:gaussian}
There is a real radial Schwartz function $g\le G$ on $\R^2$ with $\widehat
g\ge0$. On each contact circle, $g=G$ and $\widehat g=0$. For every $k\in\R^2$,
the function $H=G-g+\widehat g$ satisfies
\begin{equation}\label{eq:strict}
 H(k)\ge 0.001776\,\varkappa e^{-\varkappa}e^{-\pi h_0 \nu}
                \dist(\nu,\mathcal I)^2.
\end{equation}
\end{proposition}

Appendix~\ref{sec:gaussinput} derives Proposition~\ref{prop:gaussian}
from~\cite{gauss}. We use only the sum $H$ of $G-g$ and $\widehat g$.
Dividing by $G$ gives a weight that controls the square of a simpler
multiplier vanishing at every integer $\nu$.

\begin{corollary}[The Fourier weight]\label{co:weight}
For $H$ as in Proposition~\ref{prop:gaussian}, put
\begin{equation}\label{eq:slack}
 W(k)=H(k)/G(k),\qquad M(k)=e^{2\pi i(\Imt) |k|^2}-1.
\end{equation}
Then the following properties hold.
\begin{enumerate}
\item[(W1)] $H=G-g+\widehat g$ with $g$ real, radial and Schwartz. The function $H$ is real, radial and Schwartz, and $\widehat H=2G-H$.
\item[(W2)] $W$ is smooth, $W\ge0$ and $W(0)=\bt$.
\item[(W3)] $W$ vanishes exactly on the contact circles. In particular $W(\gamma)=0$ for every nonzero $\gamma\in\ltri^*$, and $W>0$ on the disk $|k|<d$.
\item[(W4)] There is an absolute constant $C$ such that $|M|^2\le CW$ on $\R^2$.
\end{enumerate}
\end{corollary}

\begin{proof}
Our convention~\eqref{eq:fourier} gives $\widehat G=G$, and evenness
gives $\widehat{\widehat g}=g$. Hence $\widehat H=G-\widehat g+g=2G-H$,
as in (W1). Since $G>0$, the quotient in (W2) is smooth. The contact
equalities of Proposition~\ref{prop:gaussian} and strict positivity
elsewhere by~\eqref{eq:strict} give (W3).

To compute the value at zero, apply Poisson summation to $g$. The
lattices $\ltri$ and $\ltri^*$ have covolume one and differ by a
rotation. All nonzero terms are therefore known from the contact
equalities and~\eqref{eq:btri}. We obtain
\begin{equation}\label{eq:poisson-origin}
 g(0)+\bt-1
 =\sum_{\gamma\in\ltri^*}g(\gamma)
 =\sum_{\ell\in\ltri}\widehat g(\ell)
 =\widehat g(0).
\end{equation}
Thus $W(0)=1-g(0)+\widehat g(0)=\bt$, proving (W2). For (W4) we use
$e^{-\pi h_0\nu}/G(k)=e^{\varkappa\nu}\ge1$. Since
$\mathcal I\subset\Z$, we can measure the sine in~\eqref{eq:slack}
from any nearest contact node. By~\eqref{eq:strict},
\begin{equation}\label{eq:W-controls-M}
 |M(k)|^2=4\sin^2(\pi\nu)
 \le 4\pi^2\dist(\nu,\mathcal I)^2
 \byeq{eq:strict}{\le}
 \frac{4\pi^2e^{\varkappa}}{0.001776\,\varkappa}\,W(k).
 \qedhere
\end{equation}
\end{proof}

\begin{remark}[Status of the external input]\label{rem:external}
The preprint~\cite{gauss} is unrefereed. Its proof combines analytic estimates
with computer-assisted interval verification (Appendix~\ref{sec:gaussinput}). See also~\cite{fp}.
For the arguments that follow it suffices to assume (W1)--(W4) of
Corollary~\ref{co:weight}.
\end{remark}

\subsection{The Fourier identity on the plane}

For a general function $q\in L^2(\R^2)$, Plancherel's identity gives
\[
 \int_{\R^2}|q|^2\,\dd z
 =
 \int_{\R^2}|\widehat q(k)|^2\,\dd k.
\]
For densities of lowest-Landau-level fields there is an additional
identity of the same type. If $p$ is a lowest-Landau-level field and
$q=|p|^2$, then the constant Fourier weight $1$ may be replaced by the
nonconstant radial weight $W$ constructed in the previous subsection,
without changing the value of the integral.

This is useful because $W$ is adapted to the triangular state.
Its value at the zero frequency is $W(0)=\bt$,
while its zero set is the union of the contact circles and contains
all nonzero reciprocal-lattice frequencies of the triangular density.
Thus the zero Fourier mode, which describes the local mean density, is
weighted by the Abrikosov constant, whereas the oscillatory modes of the
triangular crystal lie in the zero set of $W$. Modes away from the
contact circles carry a positive weight. Later, after this identity is
combined with the slowly varying Thomas--Fermi profile and the
corresponding square is completed, this positivity provides the Fourier
control needed for the rigidity argument.

The identity is a consequence of a special Fourier symmetry of
lowest-Landau-level densities. It is the plane analogue of the periodic
identities in~\cite[Lemmas~8.8 and~8.9]{dfs}.

\begin{lemma}[Weighted quartic identity]\label{lem:weightedidentity}
Let $p\in L^2(\R^2)$ satisfy $Pp=p$, and set $q:=|p|^2$.
Then
\begin{equation}\label{eq:finite}
 \int_{\R^2}q^2\,\dd z
 =
 \int_{\R^2}W(k)|\widehat q(k)|^2\,\dd k.
\end{equation}
\end{lemma}

\begin{proof}
We use the same calculation for two different fields, since its bilinear
form also gives the relative Fourier identity in Appendix~\ref{sec:nonlinear}.
For $U,V\in\ker L$ put $f=U\overline V$ and
$A_{U,V}=G^{-1/2}\widehat f$, with $G(k)=e^{-\pi|k|^2}$.
Here $\langle V,U\rangle=\int\overline V U$. The projection kernel gives
\begin{equation}\label{eq:plane-wave}
 P(e^{-2\pi i k\cdot z}U)=G(k)^{1/2}\tau_{-Jk}U,\qquad
 A_{U,V}(k)=\langle V,\tau_{-Jk}U\rangle .
\end{equation}
Indeed, writing $U=e^{-\pi|z|^2/2}F$ and identifying $k$ with a complex
number, the kernel reproduces $e^{-i\pi\bar k z}F(z)$ at $z-ik$,
with the prefactor $e^{-\pi|z|^2/2}$. This proves the first identity
for polynomial $F$, hence by $L^2$ approximation in general.
Pairing with $V$ proves the second. In particular
\begin{equation}\label{eq:fourier-Gaussian}
 |\widehat f(k)|\le G(k)^{1/2}\|U\|_2\|V\|_2 .
\end{equation}

Translate the two fields in opposite directions. The phases in
\eqref{eq:weylcomp} cancel, so for $j\in\R^2$,
\begin{equation}\label{eq:complex-shift}
 B_j=(\tau_{-Jj/2}U)\overline{\tau_{Jj/2}V},\qquad
 \widehat B_j(k)=G(k)^{1/2}A_{U,V}(k+j).
\end{equation}
Thus the inverse transform of $G(k-j)^{1/2}A_{U,V}(k)$ is
$e^{i\pi j\cdot z}U(z-Jj/2)\overline{V(z+Jj/2)}$.

Put $T(k)=A_{U,V}(k)A_{U,V}(-k)$ and
$C_f(v)=\int f(z)f(z+v)\dd z$. Since $T$ is even, the bilinear
Plancherel identity gives
\begin{equation}\label{eq:quarticcorrelation}
 (G*T)(j)=\int\widehat B_j(k)\widehat B_{-j}(-k)\dd k
          =\int B_j(z)B_{-j}(z)\dd z=C_f(Jj).
\end{equation}
The fields are bounded by~\eqref{eq:projection-bound}, so these products
are integrable. As $\widehat C_f(k)=\widehat f(k)\widehat f(-k)=G(k)T(k)$,
Fourier transformation gives $G\widehat T=G\,T(J\cdot)$.
Divide by $G$ on compactly supported tests. Both sides after division
are tempered by~\eqref{eq:fourier-Gaussian}, whence
\begin{equation}\label{eq:rotated-measure}
             \widehat T(\xi)=T(J\xi)\qquad\text{in }\mathcal S'(\R^2).
\end{equation}

For $U=V=p$ we have $T=G^{-1}|\widehat q|^2$. Since $H$ is radial,
\eqref{eq:rotated-measure} gives $\int HT=\int\widehat H T$.
Using $\widehat H+H=2G$ from Corollary~\ref{co:weight} now gives
\begin{equation}\label{eq:radial-integral}
 \int W|\widehat q|^2=\int HT
 =\tfrac12\int(H+\widehat H)T=\int GT=\int q^2 .
\end{equation}
\end{proof}

\subsection{Rigidity of entire fields}
\label{sec:rigidity}

The weighted identity of Lemma~\ref{lem:weightedidentity} is designed so
that Fourier modes away from the contact circles carry positive cost.
In the equality regime, or asymptotically at a typical bulk point, this
forces the Fourier transform of the density to be supported at zero and on those
circles. By itself, however, this is not yet enough to identify the
triangular state.

There are two reasons. First, a contact circle contains every direction,
whereas the triangular density uses only the discrete reciprocal-lattice
points on that circle. Second, the contact set is slightly larger than
the set of triangular reciprocal-lattice shells. For example,
$24\in\mathcal I$ by~\eqref{eq:nodes}, but there is no
$\gamma\in\ltri^*$ with $(\Imt)|\gamma|^2=24$.
Indeed, a representation $m^2+mn+n^2=24$
would force $m,n$ to be even; division by four would then give a
representation of $6$, which is impossible by the same divisibility
criterion.

The crucial additional information is that the density is not arbitrary:
it is the squared modulus of a \emph{single entire lowest-Landau-level
field}. This analytic structure is rigid enough to remove both
ambiguities. In fact, for bounded densities the classification remains true under the weaker
condition that the Fourier support is contained in the union of the origin and the integer circles.
For instance, $\nu=2$ satisfies the integer condition but $2\notin\mathcal I$.

Recall from~\eqref{eq:slack} that
\[
 M(k)=e^{2\pi i(\Imt)|k|^2}-1,
\]
so that
\[
 M(k)=0
 \quad\Longleftrightarrow\quad
 (\Imt)|k|^2\in\Z.
\]
Thus the equation $M\widehat q=0$
says that the Fourier transform of the density is concentrated on these
integer circles. The following theorem says that, within the class of
entire lowest-Landau-level fields, this apparently weak spectral
condition already characterizes the triangular state completely.

\begin{theorem}[Fourier classification]\label{th:deterministic}
Let $U\ne0$ be an entire field of the form~\eqref{eq:lll} with tempered
density $q=|U|^2$. Then
\[
 M\widehat q=0
 \qquad\text{in }\mathcal S'(\R^2)
\]
if and only if $U=c\Phi$
for some $c\in\C\setminus\{0\}$ and $\Phi\in\T$ (see \eqref{eq:orbitdefinition}).
\end{theorem}

This is the qualitative rigidity statement that will identify every
blow-up limit obtained later at a typical bulk center. The proof is
given in Appendix~\ref{sec:nonlinear}.

There is one technical point in applying the theorem. Compactness
arguments often give only the support condition
\[
 \supp\widehat v
 \subset
 \{k:(\Imt)|k|^2\in\Z\}.
\]
For a general distribution this does \emph{not} imply
$M\widehat v=0$: a distribution supported on a circle may also contain
derivatives in the normal direction, and multiplication by a function
vanishing on the circle need not annihilate such terms. In our
application the limiting density is bounded, and this excludes the
normal derivatives.

\begin{lemma}[Removing normal derivatives]\label{lem:circles}
Let $v\in L^\infty(\R^2)$. If
\[
 \supp\widehat v
 \subset
 \{k:(\Imt)|k|^2\in\Z\},
\]
then
\[
 M\widehat v=0
 \qquad\text{in }\mathcal S'(\R^2).
\]
\end{lemma}

Together, Lemma~\ref{lem:circles} and Theorem~\ref{th:deterministic}
give the characterization by Fourier support stated in
Section~\ref{sec:intro}. In the bulk estimates below a single
multiplier will give the equation $M\widehat q=0$ directly.

\medskip
\noindent\emph{Linearized rigidity.}
The qualitative classification above identifies a limiting field, but
later we must compare the triangular fits obtained at nearby centers and
control how their parameters vary from cell to cell. For this we need
the infinitesimal version of the same rigidity statement.

The family $\T$ has four continuous parameters: one constant phase, two
magnetic translations, and one rotation. These generate four tangent
directions at every $\Phi_*\in\T$. The next lemma says that, once the low
frequencies are fixed so that an infinitesimal change of amplitude is
excluded, there are no other first-order deformations preserving the
Fourier constraint.

\begin{lemma}[Linearized Fourier rigidity]\label{lem:tangentflat}
Let $\Phi_*\in\T$, let $v$ be a polynomially bounded entire field of the
form~\eqref{eq:lll}, and put $\dot q=2\Ree(\overline{\Phi_*}v)$.
If
\[
 M\widehat{\dot q}=0
 \qquad\text{in }\mathcal S'(\R^2)
\]
and $\widehat{\dot q}$ vanishes in a neighborhood of the origin, then
$v$ is a real linear combination of the infinitesimal constant phase,
the two infinitesimal magnetic translations and the infinitesimal
rotation of $\Phi_*$. Each of these four variations satisfies both
conditions.
\end{lemma}

The condition near the origin removes a real amplitude variation. Indeed,
by~\eqref{eq:thetafourier} the zero Fourier mode records the mean density,
so fixing the low frequencies fixes the amplitude to first order.
Lemma~\ref{lem:tangentflat} therefore says that the only remaining
infinitesimal freedom is motion along the orbit $\T$. Its proof is given
in Appendix~\ref{sec:linear}.

\medskip
\noindent\emph{Comparing two triangular fits.}
One final elementary estimate will be useful when local fits obtained on
overlapping disks are compared. The fitting information is local, while
some of the Fourier arguments below involve the whole plane. We therefore
need to know that two triangular states which are close on one fixed disk
cannot separate rapidly at large distances.

\begin{lemma}[Comparison of triangular fields]\label{lem:orbit}
There is a constant $C$ such that for all
$\Phi_1,\Phi_2\in\T$ and $z\in\R^2$,
\begin{equation}\label{eq:orbit}
 |\Phi_1(z)-\Phi_2(z)|
 \le
 C(1+|z|)^2
 \|\Phi_1-\Phi_2\|_{C^0(\overline B_1)}.
\end{equation}
\end{lemma}

Thus the results of this subsection play three distinct roles. Theorem
\ref{th:deterministic} identifies an exact Fourier-rigid limit as a
triangular state; Lemma~\ref{lem:circles} allows us to pass from Fourier
support information to the multiplier equation required by that theorem;
and Lemmas~\ref{lem:tangentflat}--\ref{lem:orbit} provide the quantitative
control needed to make neighboring local triangular fits compatible.

\section{The energy on the scale of one vortex cell}\label{sec:bounds}

A single defective cell can disappear in an average over the $O(\delta^{-2})$
cells of the cloud. We therefore subtract the Thomas--Fermi minimum and measure
the \emph{total} excess in units of one cell. The optimal correction from the
higher Landau levels will have the same limit for the two projected fields in
Proposition~\ref{prop:relax}.

With $2$ replaced by $1+\Omega$ in the trap term of~\eqref{eq:previousF}, the
mass-one minimizer and its multiplier are
\begin{equation}\label{eq:finiteprofile}
 \rhoom(x)=\frac{(\muTF-(1+\Omega)|x|^2)_+}{2\bt},
 \qquad \muTF=2\sqrt{\frac{\bt(1+\Omega)}{\pi}}.
\end{equation}
Indeed, the first variation $2\bt\rhoom+(1+\Omega)|x|^2$ equals $\muTF$ on the
support and is at least $\muTF$ elsewhere. Strict convexity gives uniqueness,
and radial integration gives $\int_{\R^2}\rhoom=1$ and
$\bt\int_{\R^2}\rhoom^2=\muTF/3$. In the coordinates of~\eqref{eq:microscale}
set
\begin{equation}\label{eq:a}
 \vtrap(z)=(1+\Omega)\delta^2|z|^2,\qquad
 a(z)=\rhoom(\delta z)=\frac{(\muTF-\vtrap(z))_+}{2\bt}.
\end{equation}
Then $\int_{\R^2}a=N=\delta^{-2}$. With $\vout=(\vtrap-\muTF)_+$, the positive
and negative parts in~\eqref{eq:a} give
\begin{equation}\label{eq:trapsplit}
 \vtrap-\muTF=\vout-2\bt a.
\end{equation}

We use the inner product $\langle f,g\rangle=\int_{\R^2}\bar f g$ and write
$\langle v,Lv\rangle$ for the quadratic form $\|L^{1/2}v\|_2^2$. For $\G$ we
require $v$ to belong to the form domain of $L$ and to have finite trap moment.
The term $D_a$ is defined on all of $L^4(\R^2)$, since $a$ has compact support
and is bounded. This distinction allows us to evaluate $D_a$ before projecting
the trial field in Appendix~\ref{sec:trial}. We set
\begin{align}
 \G(v)&=\delta^{-2}\langle v,Lv\rangle+D_a(v)+\int_{\R^2}\vout|v|^2,\label{eq:grand}\\
 D_a(v)&=\int_{\R^2}(|v|^4-2\bt a|v|^2+\bt a^2)\dd z.\label{eq:D}
\end{align}
By~\eqref{eq:trapsplit} and the integral of $\rhoom^2$ computed
after~\eqref{eq:finiteprofile}, at arbitrary mass we have
\begin{equation}\label{eq:grandexpanded}
 \G(v)=\delta^{-2}\langle v,Lv\rangle
   +\int_{\R^2}(\vtrap|v|^2+|v|^4)-\muTF\|v\|_2^2+\frac{\muTF N}{3}.
\end{equation}
Changing variables in~\eqref{eq:exactscaled} and using~\eqref{eq:factorization}
and~\eqref{eq:grandexpanded} at mass $N$ gives
\begin{equation}\label{eq:units}
 \widehat{\E}_\eps(\psi)=\frac{2\muTF}{3}+\delta^2\G(u),
 \qquad \eps\delta^2=\frac{\pi\eps^2}{\Omega}.
\end{equation}
By~\eqref{eq:units}, condition~\eqref{eq:near-min} is equivalent to
$\G(u)-\inf\G=o(1)$ at mass $N$. For $u\in\ker L$, restricted
near-minimality means $\Egp(\Psi_\Omega)-E_\Omega^{\mathrm{LLL}}=o(1-\Omega)$.
Equivalently, the same cell estimate holds with the infimum restricted
to $\ker L$ at mass $N$. Through
Section~\ref{sec:orientation} we allow either class of near-minimizers
and specify when we need stationarity for the full functional.

The field $\sqrt a\,\utri$ has the prescribed density after averaging over the
fast variable by~\eqref{eq:thetafourier}. Projecting it onto the lowest level
can produce terms of order one in~\eqref{eq:D}. We prove their
cancellation in Appendix~\ref{sec:trial}, allowing a smooth phase
in the bulk for the displacement construction of
Section~\ref{sec:attainable}.

\begin{proposition}[Triangular trial]\label{pr:trial}
For fixed real $\chi\in C_c^\infty(B_{\sqrt{s}})$, let
$p_\chi=c_\chi P(\sqrt a\,e^{i\chi(\delta\,\cdot)}\utri)$,
where $c_\chi>0$ gives $\|p_\chi\|_2^2=N$. Then
$D_a(p_\chi)=O_\chi(\delta)$ and
$\int_{\R^2}\vout|p_\chi|^2=O_\chi(\delta)$.
We write $p_0$ for the choice $\chi=0$.
\end{proposition}

\subsection{Bounds from the energy}

Write $p=Pu$, $w=(1-P)u$, $q=|p|^2$ and $\mathcal N(v)=|v|^2v$.
A bound on $\int q^2$ of order $N$ still permits large peaks in a few
cells. To bound $\|p\|_\infty$ independently of $N$, we first estimate
the mass on a single disk in terms of the low frequencies of $q$.

The trial $p_0$ is admissible in both problems. Thus $\G(u)\le\G(p_0)+o(1)$,
where $\G(p_0)=o(1)$ by~\eqref{eq:grand} and Proposition~\ref{pr:trial}. Since
$\delta^{-2}=N$, the nonnegative terms in~\eqref{eq:grandexpanded} satisfy
\begin{equation}\label{eq:coarse0}
 \langle u,Lu\rangle\byeq{eq:grandexpanded}{\le} C,\qquad
 \int_{\R^2}(\vtrap|u|^2+|u|^4)\byeq{eq:grandexpanded}{\le} CN.
\end{equation}
Apply the Sobolev inequality to $|w|$ and use the diamagnetic inequality. The
magnetic form identity~\eqref{eq:LL} and $w\perp\ker L$ then give, for $2\le
j<\infty$,
\begin{equation}\label{eq:magneticembedding}
 \|w\|_j\le C_j\bigl(\|w\|_2+\|(-i\nabla-\pi Jz)w\|_2\bigr)
 \byeq{eq:landau-gap}{\le} C_j\|L^{1/2}w\|_2
 \byeq{eq:coarse0}{\le} C_j.
\end{equation}

The absolute value of the kernel in~\eqref{eq:projection-bound} has integral
two, and $\sqrt{\vtrap}$ is $C\delta$-Lipschitz by~\eqref{eq:a}. Moving this
weight through the kernel costs at most $C\delta\|u\|_2$ in $L^2$ by Young's
inequality. Thus
\begin{equation}\label{eq:projection-moments}
 \|p\|_4^4\le16\|u\|_4^4\byeq{eq:coarse0}{\le} CN,\qquad
 \|\sqrt{\vtrap}\,p\|_2\le C(\|\sqrt{\vtrap}\,u\|_2+\delta\|u\|_2)
 \byeq{eq:coarse0}{\le} C\delta^{-1}.
\end{equation}
The bounds so far also hold for $u=p_0$, since they use only
$\G(u)\le C$ at mass $N$. For either $\tilde p=p$ or $\tilde p=p_0$
we have $\|\tilde p\|_2\le\delta^{-1}$ by orthogonal projection.

For the trap, expanding the square in~\eqref{eq:a} gives
\begin{equation}\label{eq:trapdifference}
 |\vtrap(z+t)-\vtrap(z)|\le C\bigl(\delta |t|\sqrt{\vtrap(z)}+\delta^2|t|^2\bigr).
\end{equation}
We also need a bound for the coupling between the two levels.
For $v\perp\ker L$ of finite trap moment we have
\begin{equation}\label{eq:trapcomm}
 |\langle\sqrt{\vtrap}\,\tilde p,\sqrt{\vtrap}\,v\rangle|\le C\|v\|_2.
\end{equation}
Indeed, multiplication by the complex coordinate $z$ preserves the
lowest level when the product is square-integrable. Since $Pv=0$,
\begin{equation}\label{eq:potential-projection}
 |\langle\sqrt{\vtrap}\,\tilde p,\sqrt{\vtrap}\,v\rangle|
 =(1+\Omega)\delta^2|\langle z\tilde p,[P,z]v\rangle|
 \le C\delta^2\|z\tilde p\|_2\|v\|_2 .
\end{equation}
The commutator kernel has modulus $|z-z'|e^{-\pi|z-z'|^2/2}$,
and $\|z\tilde p\|_2=O(\delta^{-2})$ by~\eqref{eq:projection-moments}.

\subsection{Separating the mean density}

The Fourier transform of $a$ concentrates at the origin. To separate it from the
vortex frequencies, choose a real radial cutoff $\theta\in
C_c^\infty(B_{r_\theta})$ equal to one near zero, with $0<r_\theta<d$. By
Corollary~\ref{co:weight} (W3), $W>0$ on $\supp\theta$. Extend quotients with
numerator $\theta$ by zero off this support and set
\begin{equation}\label{eq:spectrum}
 Z=\sqrt W\,\widehat q-\bt\,\theta\,\widehat a/\sqrt W,\qquad
 c_0=\tfrac14\Delta W(0).
\end{equation}
Lemma~\ref{lem:weightedidentity} gives $\|\sqrt W\,\widehat
q\|_2^2=\int_{\R^2}q^2$. Expanding~\eqref{eq:spectrum} and using Plancherel to
pair $\theta\widehat a$ with $\widehat q$ in~\eqref{eq:D} gives
\begin{equation}\label{eq:square0}
 D_a(p)=\|Z\|_2^2+
   \int_{\R^2}(\bt-\bt^2\theta^2/W)|\widehat a|^2
   -2\bt\int_{\R^2}(a-\check\theta*a)q.
\end{equation}

Write $B=\bt-\bt^2\theta^2/W$. By Corollary~\ref{co:weight} (W1)--(W3), $W$ is
smooth and radial with $W(0)=\bt$. Hence $B(k)=c_0|k|^2+O(|k|^4)$ near zero and
$|B(k)|\le C|k|^2$ everywhere. The profiles in~\eqref{eq:finiteprofile} converge
to~\eqref{eq:tf} uniformly and in $H^1$, since the gradients converge almost
everywhere and are bounded on a common disk. Rescaling by~\eqref{eq:a} and using
Plancherel with~\eqref{eq:fourier}, we obtain
\begin{equation}\label{eq:scalarmultiplier}
 \int_{\R^2} B|\widehat a|^2
 =\int_{\R^2}\frac{B(\delta\xi)}{\delta^2}|\widehat{\rhoom}(\xi)|^2\dd\xi
 \longrightarrow \frac{c_0}{4\pi^2}\|\nabla\rhotf\|_2^2.
\end{equation}
Indeed, the quadratic bound allows us to replace $\rhoom$ by $\rhotf$ with error
$o(1)$ before applying dominated convergence.

The last integral in~\eqref{eq:square0} is concentrated at the edge. Write
$s_z=\dist(z,\partial\{a>0\})$. Since $\theta=1$ near zero, $\check\theta$ has
integral one and all its nonconstant monomial moments vanish. Convolution
therefore reproduces each polynomial branch of~\eqref{eq:a} separately. A
segment from $z$ to $z+t$ crossing the boundary has $|t|\ge s_z$.
Applying~\eqref{eq:trapdifference} from the crossing point bounds the difference
of the two branches at $z+t$ by $C(\delta|t|+\delta^2|t|^2)$. The Schwartz decay
of $\check\theta$ now gives, for every $m\ge1$,
\begin{equation}\label{eq:edgeconv}
 |a-\check\theta*a|(z)\le C_m\delta(1+s_z)^{-m}.
\end{equation}
The level $s_z=r$ has length at most $C(\delta^{-1}+r)$, as the boundary is a
circle of radius $O(\delta^{-1})$. Hence $\|a-\check\theta*a\|_1\le C$.

\emph{Control of the mass on a disk.} Write $X=\|Z\|_2$, finite by
Lemma~\ref{lem:weightedidentity}. We estimate $\|q\|_\infty$ in terms
of $X$ before bounding $X$ itself.
Take a nonzero real even smooth bump $\chi_b$ supported close enough to
zero that $K_0=|\check\chi_b|^2/\|\chi_b\|_2^2$ has
$\supp\widehat K_0\Subset B_d$. For any Schwartz symbol $m$ with
$m(0)=1$ and $m/\sqrt W$ essentially bounded, we have
\begin{equation}\label{eq:symbol-coarse}
 m\widehat q-\widehat a=\frac m{\sqrt W}Z+
 \left(\frac{\bt m\theta}{W}-1\right)\widehat a .
\end{equation}
The last coefficient is $O_m(|k|)$ and $\|\nabla a\|_2=O(1)$.
Taking $m=\widehat K_0$ gives $\|K_0*q-a\|_2\le C(1+X)$.
Choose $r$ with $\int_{B_r}K_0\ge1/2$. Positivity and the mean-value
inequality for the holomorphic factor of $\tau_zp$ imply
\begin{equation}\label{eq:peak}
 q(z)\le C_r\int_{B_r(z)}q\le 2C_r\int_{B_{2r}(z)}K_0*q\le C(1+X).
\end{equation}

The same kernel controls the edge. For $b=(1+s_z)^{-4}$, the Lipschitz
bound on $s_z$ gives $K_0*b\ge cb$. The length estimate after
\eqref{eq:edgeconv} and $a\le C\delta s_z$ give $\|b\|_2=O(\delta^{-1/2})$
and $\int ba=O(1)$. Thus
\[
 \left|\int(a-\check\theta*a)q\right|
 \le C\delta\int bq\le C\delta\int b(K_0*q)
 \le C\delta+C\delta^{1/2}(1+X).
\]
Together with~\eqref{eq:square0} and~\eqref{eq:scalarmultiplier}
this gives $D_a(p)\ge X^2-C(1+X)$.

\emph{Absorbing the higher levels.} To compare $u$ with $p$, use the tangent inequality $|p+w|^4\ge
|p|^4+4\Ree(\overline{\mathcal N(p)}\,w)$. In~\eqref{eq:grandexpanded} the mass
cross term vanishes by orthogonality and $Lp=0$. Estimating the trap cross term
by~\eqref{eq:trapcomm} and using~\eqref{eq:grand} for $p$, we find
\begin{equation}\label{eq:prelower}
\begin{aligned}
 \G(u)\byeq{eq:trapcomm}{\ge}{}&D_a(p)+\int_{\R^2}\vout q+\delta^{-2}\|L^{1/2}w\|_2^2\\
 &+4\Ree\langle\mathcal N(p),w\rangle
       +\|\sqrt{\vtrap}\,w\|_2^2-\muTF\|w\|_2^2-C\|w\|_2.
\end{aligned}
\end{equation}
The cost of the linear term after using the spectral gap is controlled by
\begin{equation}\label{eq:cubic-cost}
 \delta^2\|\mathcal N(p)\|_2^2
 \le \delta^2\|p\|_\infty^2\|p\|_4^4
 \byeq{eq:projection-moments}{\le} C\|p\|_\infty^2
 \byeq{eq:peak}{\le} C(1+X).
\end{equation}
Indeed, by Young's inequality and~\eqref{eq:landau-gap}, the terms in
$\|w\|_2$ and $\|w\|_2^2$ in the lower bound cost at most
$\tfrac12\delta^{-2}\|L^{1/2}w\|_2^2+C(1+X)$ for small $\delta$,
including the contribution of the cubic. Since $\G(u)\le C$, we obtain
\begin{equation}\label{eq:coarse}
 X^2+\int_{\R^2}\vout q+c\delta^{-2}\|L^{1/2}w\|_2^2+\|\sqrt{\vtrap}\,w\|_2^2
 \byeq{eq:prelower}{\le} C(1+X).
\end{equation}
In particular $X^2\le C(1+X)$, so $X$ is bounded. Applying the same argument
to $u=p_0$ and using~\eqref{eq:projection-moments} and~\eqref{eq:peak}
gives, for $\tilde p\in\{p,p_0\}$,
\begin{equation}\label{eq:projected-bound}
 \|\tilde p\|_\infty\le C,\qquad \|\tilde p\|_2\le\delta^{-1},
 \qquad \|\sqrt{\vtrap}\,\tilde p\|_2\le C\delta^{-1}.
\end{equation}
By~\eqref{eq:magneticembedding} and~\eqref{eq:coarse} we also have
$\|w\|_j=O_j(\delta)$ for $2\le j<\infty$.

\emph{A local estimate for stationary states.} To compare individual zeros
in Lemma~\ref{le:zero-pairs} we will need one further estimate. Suppose
for this paragraph that $u$ is stationary for the full problem.
In the first variation of~\eqref{eq:grandexpanded} on the mass sphere, absorb
$\muTF$ into the multiplier $\lambda$. Testing with $h$ and $ih$ in the form
domain with finite trap moment yields the complex weak equation. The test $h=u$
and $\delta^2\|u\|_2^2=1$ determine $\lambda$. Thus
\begin{equation}\label{eq:EL}
 Lu=\delta^2\{(\lambda-\vtrap)u-2\mathcal N(u)\},\qquad
 \lambda=\langle u,Lu\rangle+\delta^2\int_{\R^2}(\vtrap|u|^2+2|u|^4)\byeq{eq:coarse0}{=}O(1).
\end{equation}
We shall estimate $w$ locally from this equation using the inverse
on the higher levels in Section~\ref{sec:relaxation}.

\subsection{Averaging translated bulk profiles}

Now that $X$ is bounded, the edge estimate following~\eqref{eq:peak}
is $O(\delta^{1/2})$. To identify the local profiles we use one
Schwartz multiplier, writing $\nu=(\Imt)|k|^2$ as before,
\begin{equation}\label{eq:onetest}
 m_*(k)=G(k)\frac{\sin(\pi\nu)}{\pi\nu},\qquad m_*(0)=1 .
\end{equation}
By (W2)--(W4), $m_*/\sqrt W$ is essentially bounded and tends to zero
in essential supremum at infinity. Applying~\eqref{eq:symbol-coarse}
to either projected field gives
\begin{equation}\label{eq:tests}
 \|m_*(D)q-a\|_2\le C,\qquad q=|\tilde p|^2,\quad\tilde p\in\{p,p_0\}.
\end{equation}
The quotient
\begin{equation}\label{eq:multiplier-division}
 M/m_*=2\pi i\nu\,e^{i\pi\nu+\pi|k|^2}
\end{equation}
is smooth and vanishes at zero. We use it only on compactly supported
tests. Thus if $m_*(D)|U|^2$ is constant, $M\widehat{|U|^2}=0$.
Finally~\eqref{eq:square0} and~\eqref{eq:scalarmultiplier} give for $p$
\begin{equation}\label{eq:completed}
 D_a(p)=\|Z\|_2^2+\frac{c_0}{4\pi^2}\int_{\R^2}|\nabla\rhotf|^2+o(1).
\end{equation}

\begin{lemma}[The field at a typical center]\label{lem:typical}
Let $\mathbb D$ be a fixed bounded macroscopic disk and write $[U]$ for the
class of $U$ modulo constant phase. Let $\tilde p\in\ker L$
satisfy~\eqref{eq:projected-bound} and the estimate in~\eqref{eq:tests}
with $q=|\tilde p|^2$. Both $p$ and $p_0$ satisfy these hypotheses. Consider the
probability measures
\begin{equation}\label{eq:empirical-profiles}
 \mu_\delta=
 \bigl(x\mapsto(x,[\tau_{x/\delta}\tilde p])\bigr)_\#
             \bigl(|\mathbb D|^{-1}\mathbf1_{\mathbb D}(x)\dd x\bigr).
\end{equation}
They are relatively compact for weak convergence, with the
$C^\infty_{\mathrm{loc}}$ topology on fields modulo phase. In every limit the
conditional law at almost every $x$ is supported on the phase classes of
$\sqrt{\rhotf(x)}\,\T$. Where $\rhotf>0$, conditional on the orientation modulo
$\pi/3$, the shift is uniform in a period cell.
\end{lemma}

\begin{proof}
By~\eqref{eq:projected-bound} and~\eqref{eq:centered-cauchy} the
translated fields lie in a compact family of bounded entire lowest-level
fields, also modulo phase. Every limit $\mu$ of~\eqref{eq:empirical-profiles}
is invariant under $(x,[U])\mapsto(x,[\tau_t U])$ for each fixed $t$.
Indeed, by~\eqref{eq:weylcomp} this amounts to shifting $x$ by $\delta t$.
The resulting change against a continuous test tends to zero by uniform
continuity and the vanishing area of the symmetric difference of the disks.

The map $[U]\mapsto(m_*(D)|U|^2)(0)$ is continuous on this family by
the Schwartz kernel bound. In macroscopic area the squared residual in
\eqref{eq:tests} is $O(\delta^2)$, and $\rhoom\to\rhotf$ uniformly.
Thus $\int|(m_*(D)|U|^2)(0)-\rhotf(x)|^2\dd\mu=0$. Invariance gives
the same identity at every rational translate. By continuity and
\eqref{eq:multiplier-division}, for $\mu$-almost every $(x,[U])$,
\begin{equation}\label{eq:typetests}
 m_*(D)|U|^2\equiv\rhotf(x),\qquad M\widehat{|U|^2}=0 .
\end{equation}
By Theorem~\ref{th:deterministic}, $U=0$ or $U=c\Phi$ with $\Phi\in\T$.
Since $m_*$ keeps exactly the constant mode of $|\Phi|^2$, the first
identity fixes $|c|^2=\rhotf(x)$ and the zero profile occurs precisely
where $\rhotf(x)=0$.

For a continuous observable $F$ on the joint space, invariance and
$\int K_0=1$ give
\begin{equation}\label{eq:shift-average}
 \int F\dd\mu=\int\!\left(\int K_0(t)F(x,[\tau_tU])\dd t\right)\dd\mu .
\end{equation}
For a nonzero profile the integrand $F(x,[\tau_tU])$ is periodic in $t$.
The periodization of $K_0$ is identically one on every rotated unit
lattice, since $\supp\widehat K_0\Subset B_d$. Thus the inner integral
is exactly the cell mean. The zero lattice determines the orientation
modulo $\pi/3$ and the shift modulo periods, and conversely determines
the normalized profile modulo phase by Liouville's theorem applied to
the quotient of the entire factors. As translations preserve $x$ and
orientation, \eqref{eq:shift-average} holds also after restriction to
any measurable set of these parameters. This proves the conditional
uniformity of the shift.
\end{proof}

\subsection{Relaxation in the higher Landau levels}\label{sec:relaxation}

Although $\|w\|_2=O(\delta)$ by~\eqref{eq:coarse}, the cubic field $\mathcal
N(p)$ can have norm of order $\delta^{-1}$. The linear term
in~\eqref{eq:prelower} can therefore change the energy by order one. Minimizing
this term together with the kinetic energy introduces the inverse of $L$ on the
higher levels. Its kernel decays fast enough for Lemma~\ref{lem:typical} to
determine the gain.

Write $S=(L|_{(1-P)L^2})^{-1}(1-P)$. The integral kernel of this operator is
\begin{equation}\label{eq:resolvent}
 S(z,z')=\frac{P(z,z')}{4\pi}
       \bigl(-\gamma_{\mathrm{E}}-\log(\pi|z-z'|^2)\bigr),
\end{equation}
where $\gamma_{\mathrm E}$ is Euler's constant. One can obtain this
kernel from the Landau projections~\cite[(2.2)--(2.3)]{landau} and
the Laguerre generating function~\cite[18.12.13]{dlmf}. For a direct
verification, magnetic translation reduces the calculation to the
column at the origin. Write
$\psi(z)=e^{-\pi|z|^2/2}$ and
$h(z)=(-\gamma_{\mathrm E}-\log(\pi|z|^2))/(4\pi)$.
The angular term of $L$ vanishes on radial functions, so in distributions
\begin{equation}\label{eq:resolvent-column}
 L(\psi h)=\psi(-\Delta h+2\pi z\cdot\nabla h)=\delta_0-\psi,
 \qquad \int\psi^2h=\frac1{4\pi}\int_0^\infty
 e^{-t}(-\gamma_{\mathrm E}-\log t)\dd t=0 .
\end{equation}
Radiality gives orthogonality to the other lowest-level monomials.
Thus the kernel defines a bounded $L^2$ operator by its integrable
majorant, with range orthogonal to $\ker L$. Applying $L$ gives
$1-P$, first on smooth compactly supported data in distributions.
By essential self-adjointness of the magnetic Laplacian on these
tests and~\eqref{eq:landau-gap}, this identifies $S$.
The majorant has all polynomial moments. In particular, by the Lipschitz
bound on
$\sqrt{\vtrap}$ from~\eqref{eq:a} and Young's inequality,
\begin{equation}\label{eq:moment}
 \|\sqrt{\vtrap}\,Sf\|_2\byeq{eq:resolvent}{\le} C(\|\sqrt{\vtrap}\,f\|_2+\delta\|f\|_2).
\end{equation}

\begin{proposition}[Comparison to one-cell accuracy]\label{prop:relax}
For either class of near-minimizers defined after~\eqref{eq:units},
\begin{equation}\label{eq:Dupper}
 \limsup_{\delta\downarrow0}\left(D_a(p)+\int_{\R^2}\vout q\right)\le0.
\end{equation}
\end{proposition}

\begin{proof}
In the lowest level $p=u$ and the expression in parentheses is $\G(p)$
by~\eqref{eq:grand}. It is at most $\G(p_0)+o(1)=o(1)$. For the full
problem we must first compute the gain from $w$.
\emph{Step 1. Minimization in the higher levels.}
For $\tilde p\in\{p,p_0\}$ set $w_{\tilde p}=-2\delta^2 S\mathcal N(\tilde p)$.
The uniform bounds~\eqref{eq:projected-bound} on $\tilde p$ and the
integrability of the kernel in~\eqref{eq:resolvent} give
\begin{equation}\label{eq:relaxednorms}
 \|w_{\tilde p}\|_2+\|\sqrt{\vtrap}\,w_{\tilde p}\|_2\byeq{eq:moment}{\le} C\delta,
 \qquad \|w_{\tilde p}\|_\infty\le C\delta^2.
\end{equation}
Since $LS=1-P$, the field $w_{\tilde p}$ lies in the operator domain and
$Lw_{\tilde p}=-2\delta^2(1-P)\mathcal N(\tilde p)$. Completing the square for
$v\perp\ker L$ in the form domain gives
\begin{equation}\label{eq:relaxsquare}
\begin{aligned}
 \delta^{-2}\|L^{1/2}v\|_2^2+4\Ree\langle\mathcal N(\tilde p),v\rangle
 &=\delta^{-2}\|L^{1/2}(v-w_{\tilde p})\|_2^2\\
 &\quad-4\delta^2\langle\mathcal N(\tilde p),S\mathcal N(\tilde p)\rangle.
\end{aligned}
\end{equation}

\emph{Step 2. Lower bound for the near-minimizer.}
Insert~\eqref{eq:relaxsquare} with $\tilde p=p$ and $v=w$
into~\eqref{eq:prelower}. Dropping the square and $\|\sqrt{\vtrap}\,w\|_2^2$,
and using $\|w\|_2=O(\delta)$ from~\eqref{eq:coarse}, yields
\begin{equation}\label{eq:LLlower}
 \G(u)\byeq{eq:relaxsquare}{\ge} D_a(p)+\int_{\R^2}\vout q
          -4\delta^2\langle\mathcal N(p),S\mathcal N(p)\rangle-C\delta.
\end{equation}

\emph{Step 3. Upper bound for the relaxed trial.}
Take $v=w_{p_0}$ so that the square in~\eqref{eq:relaxsquare} vanishes. In the
expansion of~\eqref{eq:grandexpanded} at $p_0$, the quartic remainder after the
linear term is bounded by $C\int_{\R^2}(|p_0|^2+|v|^2)|v|^2=O(\delta^2)$
by~\eqref{eq:projected-bound} and~\eqref{eq:relaxednorms}. The trap cross term
is $O(\delta)$ by~\eqref{eq:trapcomm}, and the quadratic trap term is
$O(\delta^2)$ by~\eqref{eq:relaxednorms}. Orthogonality gives
$\|p_0+v\|_2^2=N+\|v\|_2^2=N+O(\delta^2)$.

Let $u_0$ be $p_0+v$ normalized to mass $N$. The squared normalization factor is
$1+O(\delta^4)$. In~\eqref{eq:grandexpanded} the mass, trap and quartic
integrals are $O(N)$ by~\eqref{eq:projected-bound} and~\eqref{eq:relaxednorms},
while $\delta^{-2}\langle v,Lv\rangle=-2\Ree\langle v,\mathcal
N(p_0)\rangle=O(1)$. Thus normalization costs $O(\delta^2)$. By
Proposition~\ref{pr:trial} and~\eqref{eq:relaxsquare},
\begin{equation}\label{eq:trialcorrect}
 \G(u_0)=-4\delta^2\langle\mathcal N(p_0),S\mathcal N(p_0)\rangle+o(1).
\end{equation}

\emph{Step 4. The common limit.}
The kernel~\eqref{eq:resolvent} acts on bounded fields and commutes with
rotations and magnetic translations by~\eqref{eq:LL} and~\eqref{eq:recenter}.
The product in the cell average of~\eqref{eq:gamma-intro} is therefore periodic,
and we recall that
\begin{equation}\label{eq:gamma}
 \gtri=\av{\Ree\bigl(\overline{\mathcal N(\utri)}\,S\mathcal N(\utri)\bigr)}.
\end{equation}
We claim that for $\tilde p\in\{p,p_0\}$,
\begin{equation}\label{eq:correction}
 \delta^2\langle\mathcal N(\tilde p),S\mathcal N(\tilde p)\rangle
    \longrightarrow\gtri\int_{\R^2}\rhotf^3\dd x=\frac{\gtri}{\pi\bt}.
\end{equation}

Indeed, on the uniformly bounded profiles of Lemma~\ref{lem:typical} the
function
\begin{equation}\label{eq:profile-relaxation}
 [U]\longmapsto \Ree\bigl(\overline{\mathcal N(U)(0)}\,(S\mathcal N(U))(0)\bigr)
\end{equation}
is continuous by the integrable majorant in~\eqref{eq:resolvent}. By
self-adjointness and translation covariance of $S$, the left side
of~\eqref{eq:correction} is the integral of this function at
$[\tau_{x/\delta}\tilde p]$ against $\dd x$. On any fixed disk
Lemma~\ref{lem:typical} gives the same integral in every subsequential limit. At
each orientation the uniform shift averages the product over one cell, and
rotation invariance makes that average independent of the orientation. The two
cubic factors give $\rhotf(x)^3$, so the conditional mean is $\gtri\rhotf(x)^3$
by~\eqref{eq:gamma}.

Before passage to the limit, the integrand is bounded in modulus by $C|\tilde
p(x/\delta)|^2$ by~\eqref{eq:resolvent} and~\eqref{eq:projected-bound}. Hence
its integral in absolute value over $|x|>R$ is at most $C
R^{-2}\delta^2\int_{\R^2}\vtrap|\tilde p|^2\le C R^{-2}$, again
by~\eqref{eq:projected-bound}. Letting $R\to\infty$
proves~\eqref{eq:correction}, since~\eqref{eq:tf} gives $\int_{\R^2}\rhotf^3=\pi
s^4/(4\bt^3)=1/(\pi\bt)$. Finally $\G(u)\le\G(u_0)+o(1)$
by~\eqref{eq:near-min} and~\eqref{eq:units}. The common
term~\eqref{eq:correction} cancels between~\eqref{eq:LLlower}
and~\eqref{eq:trialcorrect}, proving~\eqref{eq:Dupper}.
\end{proof}
\medskip
\noindent\emph{Local response for stationary states.}
For the full stationary problem, testing~\eqref{eq:EL} against $Sf$,
$f\in C_c^\infty$, is legitimate by~\eqref{eq:moment} and gives
$\delta^{-2}w=S((\lambda-\vtrap)u-2\mathcal N(u))$ in distributions.
We claim that on every fixed disk $B_R$, uniformly for $\delta z$ in
a compact set $K$,
\begin{equation}\label{eq:wC1}
 \left\|\delta^{-2}\tau_z w+2S\mathcal N(\tau_z p)\right\|_{C^1(\overline B_R)}
 \le C_{K,R}\delta .
\end{equation}
In the centered gauge, the kernel~\eqref{eq:resolvent} and its first
output derivatives have at worst logarithmic and inverse-distance
singularities. With the output in $B_R$, the Gaussian decay at infinity
therefore bounds their input $L^{j/(j-1)}$ norms with any fixed polynomial
weight, for $j>2$. These bounds also give continuity by approximation.
Since $S$ commutes with $\tau_z$ and $Sp=0$, the potential acting on
$\tau_zp$ enters only through
$\vtrap(z+t)-\vtrap(z)=O_K(\delta|t|+\delta^2|t|^2)$.
Use~\eqref{eq:projected-bound} for this term. The terms involving $w$
cost $O_{K,R}(\delta)$ by H\"older's inequality, since
$\vtrap(z+t)\le C_K(1+|t|^2)$ and
$\|\mathcal N(u)-\mathcal N(p)\|_j\le C(\|w\|_j+\|w\|_{3j}^3)=O_j(\delta)$
by~\eqref{eq:coarse}. This proves~\eqref{eq:wC1} and in particular
$\|\tau_z w\|_{C^1(\overline B_R)}=O_{K,R}(\delta^2)$.
\section{The energy forced on each Fourier shell}\label{sec:shells}

A single vortex cell occupies only $O(\delta^2)$ of the macroscopic area, so it
can escape detection in Lemma~\ref{lem:typical}. To rule out even one
exceptional cell we must account for the entire order-one energy
in~\eqref{eq:Dupper}. The variation of the envelope spreads each nonzero triangular
Fourier mode across a contact circle. We first compute the cost of this
variation at a fixed orientation. We then show that the same lower bound holds
when the local orientation is unknown.

\begin{figure}[t]
 \centering
 \includegraphics{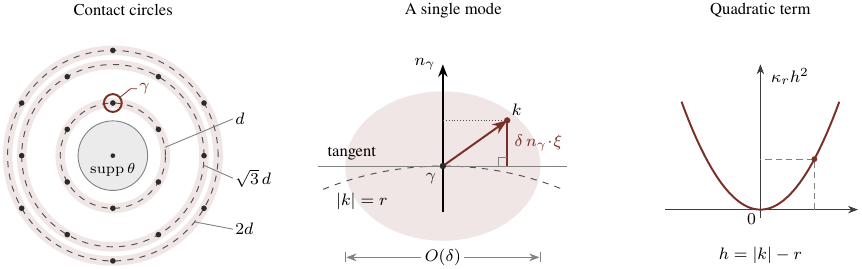}
 \caption{A Fourier mode broadened by the envelope in~\eqref{eq:modelexample}.
 On the left the dots mark $\ltri^*$ and the annuli surround the first
 three contact circles. The center panel enlarges the packet at $\gamma$
 on the circle of radius $r=d$. The vertical segment gives the normal
 component of $k-\gamma=\delta\xi$, hence the first-order change in
 radius. The graph on the right shows the quadratic term of $W$ in
 the radial deviation $h$. The annular widths and packet shape are schematic.}
 \label{fig:shells}
\end{figure}

Write $\mathcal R=\{|\gamma|:0\ne\gamma\in\ltri^*\}$ for the triangular radii.
Each is a contact radius by (W3) of Corollary~\ref{co:weight}. For \emph{every}
contact radius $r$, define
\begin{equation}\label{eq:shell-data}
 c_r=\sum_{\substack{\gamma\in\ltri^*\\|\gamma|=r}}G(\gamma),\qquad
 \kappa_r=\tfrac12 W_{\mathrm{rad}}''(r),\qquad
 L_r=\frac{c_r\kappa_r}{8\pi^2}\int_{\R^2}|\nabla\rhotf|^2.
\end{equation}
By~\eqref{eq:thetafourier}, $c_r$ is the total Fourier intensity of
$q_\triangle$ on the circle. Thus $c_r=L_r=0$ at the extra contacts
$r\notin\mathcal R$. At every contact the radial zero of $M$ in~\eqref{eq:slack}
is simple. Hence (W4) bounds $W$ from below by a positive multiple of
$(|k|-r)^2$ near the circle, so $\kappa_r>0$. Figure~\ref{fig:shells}
shows how this quadratic behavior enters the following example.

\begin{example}[A modulated triangular shell]
Fix $r\in\mathcal R$ and a Schwartz function $\chi_{\mathrm{env}}$ with
compactly supported Fourier transform. Give all modes of $q_\triangle$ on this
circle the same slowly varying amplitude, setting
\begin{equation}\label{eq:modelexample}
 f_\delta(z)=\chi_{\mathrm{env}}(\delta z)
       \sum_{\substack{\gamma\in\ltri^*\\|\gamma|=r}}(q_\triangle)_\gamma
         e^{2\pi i\gamma\cdot z}.
\end{equation}
Put $n_\gamma=\gamma/r$. The matrix below is symmetric, commutes with rotation
by $\pi/3$ and has trace $c_r$ by~\eqref{eq:shell-data}. Thus
\begin{equation}\label{eq:shellmoment}
 \sum_{\substack{\gamma\in\ltri^*\\|\gamma|=r}}
 G(\gamma)\,n_\gamma\otimes n_\gamma=\tfrac12 c_r I.
\end{equation}
The Fourier supports of the summands in~\eqref{eq:modelexample} lie within
$O(\delta)$ of their respective frequencies and are disjoint for small $\delta$.
At $k=\gamma+\delta\xi$ the corresponding transform is
$\delta^{-2}(q_\triangle)_\gamma\widehat{\chi}_{\mathrm{env}}(\xi)$, while $\dd
k=\delta^2\dd\xi$. Taylor expansion at the double zero of $W$ gives
$\delta^{-2}W(\gamma+\delta\xi)\to\kappa_r(n_\gamma\cdot\xi)^2$ uniformly on
$\supp\widehat{\chi}_{\mathrm{env}}$. Using~\eqref{eq:thetafourier} and
then~\eqref{eq:shellmoment} and Plancherel for~\eqref{eq:fourier}, we obtain
\begin{equation}\label{eq:modelexamplecost}
\begin{aligned}
 \lim_{\delta\downarrow0}\int_{\R^2} W|\widehat f_\delta|^2
 &=\kappa_r\sum_{\substack{\gamma\in\ltri^*\\|\gamma|=r}}G(\gamma)
   \int_{\R^2}|n_\gamma\cdot\xi|^2|\widehat{\chi}_{\mathrm{env}}(\xi)|^2\dd\xi\\
 &\byeq{eq:shellmoment}{=}\frac{c_r\kappa_r}{8\pi^2}\int_{\R^2}|\nabla\chi_{\mathrm{env}}|^2.
\end{aligned}
\end{equation}
\end{example}

For the projected density $q$, Lemma~\ref{lem:typical} leaves the orientation
free to vary with the center. The second moment~\eqref{eq:shellmoment} is
independent of that orientation. This suffices to recover the coefficient
in~\eqref{eq:modelexamplecost}.

\begin{lemma}[Energy near a contact circle]\label{le:shell}
For every contact radius $r$ and every sufficiently small fixed open annulus
$U_r$ about $|k|=r$, disjoint from $\supp\theta$ and from all other contact
circles,
\begin{equation}\label{eq:shell}
 \liminf_{\Omega\uparrow1}\int_{U_r}|Z(k)|^2\dd k
      \ge\frac{c_r \kappa_r}{8\pi^2}\int_{\R^2}|\nabla \rhotf|^2.
\end{equation}
\end{lemma}

\begin{proof}
We complete one square for any finite set of circles, keeping its
remainder for the division by the envelope. In macroscopic variables write
\[
 F_\delta(x)=q(x/\delta)-\rhoom(x),\quad D_x=\nabla_x/(2\pi i),
 \quad m_\delta=m(\delta D_x).
\]
By~\eqref{eq:projected-bound}, $\|F_\delta\|_2=O(1)$.
At a contact radius $r$, $W(k)=(|k|-r)^2H_r(k)$ locally with $H_r$
smooth and $H_r(r)=\kappa_r>0$. Thus $W$ has a smooth real radial
signed square root $S_*$, positive at zero and changing sign at each
contact. Only compactly supported multiples will be used. For a smooth
radial cutoff $0\le\chi\le1$ of compact support set
\begin{equation}\label{eq:signedroot}
 S_\chi=\chi S_*,\qquad C_\chi=\frac{1}{8\pi^2}
 \sum_{r\in\mathcal R} c_r\kappa_r\chi(r)^2 .
\end{equation}
For brevity write $\sigma=S_\chi$ in this proof. Rescaling and
\eqref{eq:spectrum} give
\begin{equation}\label{eq:shellmajorant}
 \delta^{-2}\|\sigma_\delta F_\delta\|_2^2
 =\|\sigma(\widehat q-\widehat a)\|_2^2
 =\|\chi Z\|_2^2+o(1).
\end{equation}
Indeed $\sigma(\bt\theta/W-1)$ is bounded and $O(|k|^2)$ near zero.
For every such symbol $b$,
\begin{equation}\label{eq:small-profile}
 \|b\widehat a\|_2=\|\delta^{-1}b(\delta\xi)\widehat{\rhoom}(\xi)\|_2=o(1)
\end{equation}
by strong $H^1$ convergence of $\rhoom$ and domination by $C|\xi|$
for the rescaled multiplier. The remaining term is $\chi Z$ up to
a sign and $\|Z\|_2=O(1)$.

\emph{The local second moment.}
For $m=\partial_i \sigma\,\partial_j \sigma$ and a smooth weight $v$ compactly
supported in the bulk, Lemma~\ref{lem:typical} gives
\begin{equation}\label{eq:measure}
 \int v\overline{F_\delta}\,m_\delta F_\delta\dd x
 \longrightarrow 4\pi^2 C_\chi\,\delta_{ij}\int v\rhotf^2\dd x .
\end{equation}
Indeed, convolution against $\check m$ is continuous on bounded profiles,
and the subtracted mean converges locally to $\rhotf(x)$ in the cell
window. For orientation $Q$ the cell mean of the product, divided by
$\rhotf(x)^2$, is $\sum_{\gamma\ne0}G(\gamma)m(Q\gamma)$ by
\eqref{eq:thetafourier}, with $\gamma\in\ltri^*$.
On each such circle $\nabla \sigma(k)=\pm\chi(r)\sqrt{\kappa_r}\,k/r$.
Thus~\eqref{eq:shellmoment} gives the claimed value independently of
$Q$ and hence along the full sequence.

\emph{The square.}
For a smooth compactly supported symbol $b$ and a bounded $C^2$
weight $v$ with bounded derivatives, Taylor expansion of
$v(x-\delta t)-v(x)$ in the convolution gives
\begin{equation}\label{eq:symbolcomm}
 [b_\delta,v]=\frac{\delta}{2\pi i}
 \sum_j(\partial_j v)(\partial_j b)_\delta+O(\delta^2)
\end{equation}
in $L^2$ operator norm, since $\int|t|^2|\check b(t)|\dd t<\infty$.
For real $\mathbf v\in C_c^\infty(B_{\sqrt{s}};\R^2)$ put
\begin{equation}\label{eq:shelltest}
 \mathcal R_\delta(b,\mathbf v)=\delta^{-1}b_\delta F_\delta
     +\frac{i}{2\pi}\mathbf v\cdot(\nabla b)_\delta F_\delta .
\end{equation}
For $b=\sigma$ replace $\mathbf v\cdot(\nabla \sigma)_\delta$ by its self-adjoint
part $B_\delta$ at cost $O(\delta)$ in operator norm. By
\eqref{eq:symbolcomm} and~\eqref{eq:measure},
\begin{align}
 \frac{\|B_\delta F_\delta\|_2^2}{4\pi^2}
 &\longrightarrow C_\chi\int\rhotf^2|\mathbf v|^2,
 \label{eq:Bnorm}\\
 \frac{i}{2\pi\delta}\langle F_\delta,[\sigma_\delta,B_\delta]F_\delta\rangle
 &\longrightarrow C_\chi\int\rhotf^2\op{div}\mathbf v .
 \label{eq:comm}
\end{align}
In fact the two operators in these quadratic forms have, up to $O(\delta)$,
the same multipliers $(\partial_i \sigma\,\partial_j \sigma)_\delta/(4\pi^2)$
summed with weights $v_i v_j$ and $\partial_jv_i$, respectively.
The second line is the cross term. Integrating by parts and using
\eqref{eq:shellmajorant}, we obtain
\begin{equation}\label{eq:shellsquare}
 \|\chi Z\|_2^2=\|\mathcal R_\delta(S_\chi,\mathbf v)\|_2^2+
 C_\chi\big(\|\nabla\rhotf\|_2^2-\|\nabla\rhotf-\rhotf\mathbf v\|_2^2\big)+o(1).
\end{equation}
Take $\chi$ supported in $U_r$ and equal to one near the circle.
Drop the square and take the lower limit for fixed $\mathbf v$.
Then take $\mathbf v=\eta\nabla\log\rhotf$ with smooth interior cutoffs
$0\le\eta\le1$ increasing to one in the bulk. Since
$\rhotf\mathbf v\to\nabla\rhotf$ in $L^2$, this proves~\eqref{eq:shell}.
\end{proof}

We next sum the lower bounds~\eqref{eq:shell}. The resulting sum cancels the
contribution at the origin in~\eqref{eq:completed}. The identity follows by
evaluating the lattice sum of $\Delta H$ in two ways.

\begin{lemma}[Sum of the shell curvatures]\label{le:poisson}
The curvature coefficients satisfy
\begin{equation}\label{eq:cancellation}
             c_0+\tfrac12\sum_{r\in\mathcal R}c_r \kappa_r=0.
\end{equation}
\end{lemma}

\begin{proof}
\emph{Step 1. Poisson summation.}
The unit-area lattices $\ltri$ and $\ltri^*$ are rotations of one another
by~\eqref{eq:geometry}. Thus Poisson summation gives
$\Theta(t)=t^{-1}\Theta(1/t)$ for $\Theta(t)=\sum_{\gamma\in\ltri^*}e^{-\pi
t|\gamma|^2}$. Differentiating at $t=1$ and using~\eqref{eq:btri} gives
$2\Theta'(1)=-\bt$, or $\sum_{\ell\in\ltri}|\ell|^2G(\ell)=\bt/(2\pi)$. Now
$\widehat H=2G-H$, and $H$ vanishes at every nonzero point of $\ltri$ by (W1)
and (W3) of Corollary~\ref{co:weight}. Applying Poisson summation to $\Delta H$
with convention~\eqref{eq:fourier} yields
\begin{equation}\label{eq:shell-poisson}
 \sum_{\gamma\in\ltri^*}\Delta H(\gamma)
 =-4\pi^2\sum_{\ell\in\ltri}|\ell|^2\widehat H(\ell)
 =-8\pi^2\sum_{\ell\in\ltri}|\ell|^2G(\ell)
 =-4\pi\bt.
\end{equation}

\emph{Step 2. Evaluation at the lattice points.}
At every nonzero $\gamma\in\ltri^*$, $W$ and $\nabla W$ vanish by (W2)--(W3).
Thus in differentiating $H=GW$ only $G\Delta W$ contributes. Since
$W'_{\mathrm{rad}}(|\gamma|)=0$, the radial Laplacian formula
and~\eqref{eq:shell-data} give
\begin{equation}\label{eq:radial-laplacian}
 \Delta H(\gamma)=G(\gamma)W_{\mathrm{rad}}''(|\gamma|)
                 =2\kappa_{|\gamma|}G(\gamma).
\end{equation}
At zero, $\nabla G(0)=0$, $\Delta G(0)=-4\pi$ and $W(0)=\bt$ by (W2). Hence
$\Delta H(0)=4c_0-4\pi\bt$ by~\eqref{eq:spectrum}. Grouping the sum
in~\eqref{eq:shell-poisson} by radii as in~\eqref{eq:shell-data}, we find
\begin{equation}\label{eq:sum-radial}
 4c_0-4\pi\bt+2\sum_{r\in\mathcal R}c_r\kappa_r
       \byeq{eq:shell-poisson}{=}-4\pi\bt.
\end{equation}
Absolute convergence follows from Schwartz decay of $\Delta H$. Cancelling the
common term gives~\eqref{eq:cancellation}.
\end{proof}

\subsection{Excluding an exceptional center}
The comparison~\eqref{eq:Dupper} now implies that on each compact frequency set
away from the contact circles, $Z$ tends to zero in the full $L^2$ norm in cell
coordinates. This estimate survives translation to any center, including one
chosen to maximize the local error.

\begin{proposition}[Uniform local crystallization]\label{pr:nocore}
For either class of near-minimizers defined after~\eqref{eq:units}, every compact
$K\subset\{\rhotf>0\}$ and every $\varrho>0$, we have
\begin{equation}\label{eq:nocore}
 \sup_{\delta z\in K}\inf_{\Phi\in\T}
       \|\tau_z p-\sqrt{a(z)}\,\Phi\|_{C^1(\overline B_\varrho)}
                 \longrightarrow0.
\end{equation}
For stationary states of the full problem the same conclusion holds with $u$
in place of $p$.
\end{proposition}

\begin{proof}
\emph{Step 1. Equality on each shell.}
Substituting~\eqref{eq:completed} into~\eqref{eq:Dupper} and
using~\eqref{eq:shell-data} and~\eqref{eq:cancellation}, we get
\begin{equation}\label{eq:allavailable}
 \limsup_{\delta\downarrow0}
   \left(\|Z\|_2^2+\int_{\R^2}\vout q\right)
 \byeq{eq:Dupper}{\le} -\frac{c_0}{4\pi^2}\|\nabla\rhotf\|_2^2
 =\sum_{r\in\mathcal R} L_r.
\end{equation}
Put $C_\infty=\sum_{r\in\mathcal R}c_r\kappa_r/(8\pi^2)$.
With the cutoffs of $\nabla\log\rhotf$ used above, \eqref{eq:shellsquare}
gives $\liminf\|\chi Z\|_2^2\ge C_\chi\|\nabla\rhotf\|_2^2$.
Taking $\chi$ equal to one on successively larger balls and using
\eqref{eq:allavailable} and~\eqref{eq:completed}, we conclude that
\begin{equation}\label{eq:shell-total}
 \|Z\|_2^2\longrightarrow\sum_{r\in\mathcal R}L_r,\qquad
 \int_{\R^2}\vout q\longrightarrow0,\qquad D_a(p)\longrightarrow0.
\end{equation}

For any annulus $U_r$ as in Lemma~\ref{le:shell}, choose these
cutoffs instead to vanish on $U_r$ and equal one at all other triangular
radii up to a prescribed bound. Here we take $\overline U_r$ disjoint
from the other circles. The complementary lower bound gives
\begin{equation}\label{eq:shellsaturated}
 \int_{U_r}|Z|^2\longrightarrow L_r ,
\end{equation}
also at an extra contact, where $L_r=0$. Likewise, choosing cutoffs
that avoid the radii of a compact set $\mathcal A$ disjoint from all
contacts gives
\begin{equation}\label{eq:shell-tail}
                  \|\mathbf1_{\mathcal A}Z\|_2\longrightarrow0.
\end{equation}

\emph{Step 2. The mean and the oscillations.}
For every fixed $k_0>0$, strong $H^1$ convergence of $\rhoom$ gives
\begin{equation}\label{eq:shell-profile-tail}
 \int_{|k|\ge k_0}|\widehat a(k)|^2\dd k
 \le k_0^{-2}\int_{|\xi|\ge k_0/\delta}|\xi|^2
                  |\widehat{\rhoom}(\xi)|^2\dd\xi\longrightarrow0 .
\end{equation}
Consequently for any smooth $m$ compactly supported away from zero
and the contact circles, \eqref{eq:spectrum} gives
\begin{equation}\label{eq:shell-off}
                    \|m(D)q\|_2=o(1).
\end{equation}
If $\vartheta\in C_c^\infty(B_d)$ equals one near zero, write
\begin{equation}\label{eq:local-low}
 \vartheta\widehat q-\widehat a
 =\frac{\vartheta}{\sqrt W}Z+
 \left(\frac{\bt\vartheta\theta}{W}-1\right)\widehat a .
\end{equation}
The terms tend to zero in $L^2$ by~\eqref{eq:shell-tail}
and~\eqref{eq:small-profile}, respectively. Hence
\begin{equation}\label{eq:shell-low}
                       \|\vartheta(D)q-a\|_2=o(1).
\end{equation}

\emph{Step 3. Uniform control of the profile test.}
Since $m_*/\sqrt W\in L^2$ by~\eqref{eq:onetest} and (W4),
\eqref{eq:shell-tail} and $\|Z\|_2=O(1)$ imply
$\|(m_*/\sqrt W)Z\|_1=o(1)$. Indeed, first restrict to a compact
set off the circles, then exhaust their complement using Cauchy--Schwarz.
The other term in~\eqref{eq:symbol-coarse} is the transform of
$K_1*a-a$, where $\widehat K_1=\bt m_*\theta/W$ is smooth, compactly
supported and equal to one at zero. As $a$ is $C\delta$-Lipschitz,
$\|K_1*a-a\|_\infty=O(\delta)$. Fourier inversion now gives
\begin{equation}\label{eq:translated-residual}
                 \|m_*(D)q-a\|_\infty=o(1).
\end{equation}

For arbitrary centers $z_j$ with $\delta_jz_j\to x\in K$
in the open bulk, the bounds~\eqref{eq:projected-bound}
and~\eqref{eq:centered-cauchy} give a locally smooth subsequential
limit $U$ of $\tau_{z_j}p_j$. Translation of~\eqref{eq:translated-residual}
and dominated convergence against the Schwartz kernel give
$m_*(D)|U|^2\equiv\rhotf(x)$. As in~\eqref{eq:typetests},
$U\in\sqrt{\rhotf(x)}\,\T$. Applying this to any sequence violating
\eqref{eq:nocore} proves the assertion for $p$, and~\eqref{eq:wC1}
gives it for stationary $u$.
\end{proof}

\subsection{The energy to one-cell accuracy}\label{sec:energyproof}
Identity~\eqref{eq:shell-total} leaves only the higher-level correction in the
minimum of $\G$. We also compute the minimum under the lowest-level constraint,
where the same shell bounds apply.

\begin{proof}[Proof of Corollary~\ref{co:energy}]
\emph{Step 1. The unrestricted minimum.}
For a ground state, both $D_a(p)$ and $\int_{\R^2}\vout q$ tend to zero
by~\eqref{eq:shell-total}. Using the common limit~\eqref{eq:correction} in the
lower bound~\eqref{eq:LLlower} and the trial energy~\eqref{eq:trialcorrect}
gives
\begin{equation}\label{eq:shell-minimum}
 \min\G\longrightarrow-\frac{4\gtri}{\pi\bt}.
\end{equation}

\emph{Step 2. The lowest-level minimum.}
Now minimize $\G$ at the same mass $N$ in $\ker L$. The trap gives compactness
as in Section~\ref{sec:model}, and $Pp=p$ is a closed constraint in $L^2$. A
restricted minimizer $p$ therefore exists. Since $p_0$ is admissible,
$\G(p)\le\G(p_0)=o(1)$ by Proposition~\ref{pr:trial}. This gives~\eqref{eq:Dupper}
with $u=p$. Applying Lemmas~\ref{le:shell} and~\ref{le:poisson}
to~\eqref{eq:completed} as in Step~1 of the proof of
Proposition~\ref{pr:nocore} yields~\eqref{eq:shell-total} and hence
\begin{equation}\label{eq:restricted-lower}
 \min_{\substack{v\in\ker L\\ \|v\|_2^2=N}}\G(v)
 \byeq{eq:grand}{=} D_a(p)+\int_{\R^2}\vout|p|^2
 \byeq{eq:shell-total}{\longrightarrow}0.
\end{equation}

\emph{Step 3. Physical units.}
The rescaling~\eqref{eq:microscale} takes the physical lowest-level constraint
to $Ap=0$, or $p\in\ker L$ by~\eqref{eq:factorization}. In both problems,
substituting $\Omega=1-\eps^2$ into~\eqref{eq:finiteprofile} and
using~\eqref{eq:tf} gives
\begin{equation}\label{eq:tf-expansion}
 \frac{2\muTF}{3}
 =\frac43\sqrt{\frac{\bt(2-\eps^2)}{\pi}}
 =e_*\sqrt{1-\eps^2/2}.
\end{equation}
Thus the Thomas--Fermi term contributes $\eps e_*+O(\eps^3)$ to the physical
energy above $2\Omega$. For either choice of admissible class the remaining
term is given by
\begin{equation}\label{eq:energy-conversion}
 \min\Egp-2\Omega-\tfrac23\eps\muTF
 \byeq{eq:units}{=}\frac{\pi\eps^2}{\Omega}\min\G,
\end{equation}
with both minima taken under the corresponding constraint. Inserting
\eqref{eq:restricted-lower} and~\eqref{eq:shell-minimum} gives
\eqref{eq:lllminimum} and~\eqref{eq:physicalenergy}, respectively.

\emph{Step 4. Strict positivity.}
Set $F=\mathcal N(\utri)$. By~\eqref{eq:recenter}, \eqref{eq:LL}
and~\eqref{eq:resolvent}, $F,PF,SF$ have the same magnetic periods as $\utri$.
The plane identities $LSF=F-PF$ and $PSF=0$ extend to this bounded $F$. Indeed,
apply them to compactly supported truncations and pass to the limit locally in
distributions. The integrable kernel bounds in~\eqref{eq:LL}
and~\eqref{eq:resolvent} give local convergence and uniform bounds, also for the
iterated integral defining $PSF$. Elliptic regularity then gives smoothness of
$SF$.

The plane kernel of $P$ defines a self-adjoint operator on the unit-area
magnetic torus. To see this, split its plane integral into translates of a
period cell, translate both variables to put the integration variable in the
reference cell using~\eqref{eq:recenter}, and use the Hermitian symmetry
in~\eqref{eq:LL}. The phases cancel in the pairing and the Gaussian bound
permits summation. Thus $\av{\overline{PF}\,SF}=\av{\bar F\,PSF}=0$.
By~\eqref{eq:gamma} and integration by parts using~\eqref{eq:factorization},
\begin{equation}\label{eq:positive-response}
 \gtri=\Ree\av{\overline F\,SF}
       =\Ree\av{\overline{LSF}\,SF}=\av{|ASF|^2}.
\end{equation}
If this vanished, $ASF=0$ would imply $LSF=0$ and hence $F=PF$. By~\eqref{eq:LL}
this gives $AF=0$. But $AF=2\utri\,\partial_{\bar z}|\utri|^2$ is nonzero
somewhere, since $|\utri|^2$ is real and nonconstant by~\eqref{eq:thetafourier}
and the zeros of $\utri$ are isolated. Thus $\gtri>0$.
\end{proof}

\subsection{Equality on the circles and removal of the envelope}\label{sec:normalized}
An error of order $\delta$ in each of $\delta^{-2}$ cells is consistent with
the bound~\eqref{eq:tests}. Even an undistorted triangular pattern acquires
such a variation from the slope of the envelope. We divide the density by
its macroscopic profile to isolate the distortion of the pattern itself.
The square retained in~\eqref{eq:shellsquare} controls the resulting error.

Fix an open set $U\Subset B_{\sqrt{s}}$. Choose a smooth positive $C_\Omega$ on
$\R^2$ equal to $\sqrt{\rhoom}$ on $U$ and constant outside a slightly larger
bulk disk. By~\eqref{eq:finiteprofile} we can do this with $C_\Omega$,
$C_\Omega^{-1}$ and their first two derivatives uniformly bounded. Write
\begin{equation}\label{eq:normalized-density}
 c(z)=C_\Omega(\delta z),\qquad
 g_\Omega(x)=C_\Omega(x)^{-2},\qquad
 \widetilde q(z)=q(z)/c(z)^2.
\end{equation}
Thus $\widetilde q$ is the density divided by $a$ on $U/\delta$.
The extension lets us apply Fourier multipliers on the whole plane.

\begin{lemma}[Fourier estimates after division by the envelope]\label{le:normalized}
For every compact $K\subset U$ and every $m\in C_c^\infty(\R^2)$
vanishing on all contact circles, as well as for $m=m_*$ in
\eqref{eq:onetest}, we have
\begin{equation}\label{eq:normalized-tests}
 \|m(D)\widetilde q-m(0)\|_{L^2(K/\delta)}\longrightarrow0,\qquad
 K/\delta=\{z:\delta z\in K\}.
\end{equation}
\end{lemma}

\begin{proof}
Take first a compactly supported $m$. Since $S_*$ has a simple
radial zero at every contact, $b=m/S_*$ extends smoothly across all
circles and has compact support. Let $\chi_R(k)=\chi(k/R)$, where
$\chi$ is a smooth radial cutoff equal to one on $B_1$ and valued in
$[0,1]$. For large fixed $R$, $m=b S_{\chi_R}$.
By~\eqref{eq:shellsquare} and~\eqref{eq:shell-total},
\begin{equation}\label{eq:circle-equality}
 \limsup_{\delta\to0}\|\mathcal R_\delta(S_{\chi_R},\mathbf v)\|_2^2
 \le(C_\infty-C_{\chi_R})\|\nabla\rhotf\|_2^2+
 C_{\chi_R}\|\nabla\rhotf-\rhotf\mathbf v\|_2^2 .
\end{equation}
The product rule in~\eqref{eq:shelltest} gives in $L^2$
\begin{equation}\label{eq:local-product-test}
 \mathcal R_\delta(m,\mathbf v)
 =b_\delta\mathcal R_\delta(S_{\chi_R},\mathbf v)+O_{R,\mathbf v,m}(\delta).
\end{equation}
Indeed, commuting $b_\delta$ past $\mathbf v$ costs $O(\delta)$ by
\eqref{eq:symbolcomm}, and the term containing $\nabla b$ has
$(S_{\chi_R})_\delta F_\delta=O_{L^2}(\delta)$ by~\eqref{eq:shellmajorant}.

Choose $\mathbf v=\eta\nabla\log\rhotf$ with a smooth interior cutoff
equal to one near $K$. On $K$, $\nabla g_\Omega=-g_\Omega\mathbf v+o(1)$
uniformly. Moreover $g_\Omega\rhoom-1=0$ throughout $U$, so applying
$m_\delta$ to this bounded function costs $O(\delta^2)$ on $K$ by
Schwartz decay across the gap. Hence~\eqref{eq:symbolcomm} gives
\begin{equation}\label{eq:cancel-envelope}
 \delta^{-1}m_\delta\big(\widetilde q(\cdot/\delta)-1\big)
 =g_\Omega\mathcal R_\delta(m,\mathbf v)+o_{L^2(K)}(1).
\end{equation}
The norm of the left side on $K$ is exactly the norm in
\eqref{eq:normalized-tests}. Take $\delta\to0$ first. The factors
$\|g_\Omega\|_\infty$ and $\|b\|_\infty$ are bounded independently of
$R,\eta$. Now let $R\to\infty$ and exhaust the bulk by the cutoffs
$\eta$. The right side of~\eqref{eq:circle-equality} tends to zero.

Finally, for $h_R=(1-\chi_R)m_*$ with $R$ beyond $\supp\theta$, commute
$h_R(D)$ past $g_\Omega(\delta\,\cdot)$ in cell coordinates. The Lipschitz
bound and~\eqref{eq:spectrum} give
\begin{equation}\label{eq:high-test}
 \|h_R(D)\widetilde q\|_2\le
 C\|h_R/\sqrt W\|_\infty\|Z\|_2+
 C\delta\|q\|_2\int |t||\check h_R(t)|\dd t .
\end{equation}
This tends to zero uniformly in $\delta$ by (W4), $\delta\|q\|_2=O(1)$
and $h_R\to0$ in the Schwartz space. The compact test $\chi_Rm_*$
therefore gives the assertion for $m_*$.
\end{proof}

\section{The positions and number of bulk vortices}\label{sec:orientation}

We first locate the zeros of $p$. For stationary states we can also
measure how far the physical zeros lie from them. This comparison
allows us to use a single lattice for both sets of zeros and for the
particle density.

\subsection{The physical and projected zeros}\label{sec:zero-pairs}
Write $\Zs(v)=\{z:v(z)=0\}$.

\begin{lemma}[Correspondence of the bulk zeros]\label{le:zero-pairs}
Fix $K\Subset B_{\sqrt{s}}$ compact. For either class of near-minimizers defined after~\eqref{eq:units}, all zeros of $p$ in $K/\delta$ are simple of
degree~$+1$ for $\Omega$ sufficiently close to one.

If $u$ is stationary for the full problem, the same holds for its zeros.
There is a one-to-one pairing $\zeta\leftrightarrow z_\zeta$ of projected
and physical zeros covering all zeros of either field in $K/\delta$.
Over the pairs with $\delta\zeta\in K$ or $\delta z_\zeta\in K$ we have
\begin{equation}\label{eq:paired-square}
 |z_\zeta-\zeta|=o_K(\delta^2)\quad\text{uniformly},\qquad
 \sum_\zeta |z_\zeta-\zeta|^2=o_K(\delta^2).
\end{equation}
In both variational problems, without stationarity, the projected field
satisfies on $K/\delta$
\begin{equation}\label{eq:bulk-linear-zero}
 |p(z)|\ge c_K\min\{1,\dist(z,\Zs(p))\}.
\end{equation}
\end{lemma}

\begin{proof}
\emph{Step 1. Local pairing.}
Take a closed bulk disk containing~$K$ in its interior. On each fixed
window centered at $z$ with $\delta z$ in this disk,
Proposition~\ref{pr:nocore} puts $\tau_z p$ within $o(1)$ in $C^1$
of a field $\sqrt{a(z)}\,\Phi$, $\Phi\in\T$. For stationary states of
the full problem, $\tau_z u$ is close to the same field by~\eqref{eq:wC1}.
We apply the following argument to $p$ and, in the stationary case, to
both fields. The amplitudes are bounded above and away from zero
by~\eqref{eq:finiteprofile}
and~\eqref{eq:a}. The reference zeros are simple of degree~$+1$
by~\eqref{eq:lll} and~\eqref{eq:zeros}.

Enlarge the window by a fixed margin. Around each reference zero within half
this margin of the original window take a small disk on which the derivatives of
the fields under consideration differ from the reference derivative at the zero by less than half
its least singular value. Compactness of the family~\eqref{eq:orbitdefinition}
and separation of the reference zeros allow a common radius, disjoint disks and
a uniform positive lower bound on that singular value. Integrating the
difference of the derivatives along segments gives a lower Lipschitz bound for
each field on each disk. On its boundary the straight-line homotopy to the
reference field avoids zero. Thus each field has exactly one zero in the disk,
of degree~$+1$, at distance~$o(1)$ from the reference zero. On the rest of the
original window the reference modulus is bounded away from zero.

Consequently the projected zeros are uniformly separated. The lower
Lipschitz bound and the bound off the disks give~\eqref{eq:bulk-linear-zero}.
For stationary states the two zeros in each disk are mutual nearest
neighbors, so the pairing is independent of the window.

\emph{Step 2. Cancellation at a projected zero.}
For a stationary state of the full problem, evaluate~\eqref{eq:wC1}
at the center of the gauge. Uniformly on the slightly larger disk,
\begin{equation}\label{eq:paired-elliptic}
 \delta^{-2}w(z)=-2S\mathcal N(p)(z)+O_K(\delta).
\end{equation}

Take any sequence of projected zeros $\zeta$ in the larger disk as
$\delta\downarrow0$. By~\eqref{eq:nocore} and compactness of $\T$, a
subsequence of $\tau_\zeta p$ converges locally to $c\Phi$ with $c>0$,
$\Phi\in\T$ and $\Phi(0)=0$. By the calculation following~\eqref{eq:zeros},
$|\Phi(-t)|=|\Phi(t)|$. Hence the holomorphic
factors of $\Phi(-t)$ and $\Phi(t)$ have a quotient of constant modulus
one after removal of their common zeros. The simple zero at the origin
makes this quotient $-1$. Thus $\mathcal N(c\Phi)$ is odd, whereas
$S(0,t)$ is radial.

By translation covariance, the uniform bound~\eqref{eq:projected-bound}
and dominated convergence in~\eqref{eq:resolvent}, every such subsequence gives
\begin{equation}\label{eq:paired-odd}
 (S\mathcal N(p))(\zeta)
 =\int_{\R^2}S(0,t)\mathcal N(\tau_\zeta p)(t)\dd t
 \longrightarrow\int_{\R^2}S(0,t)\mathcal N(c\Phi)(t)\dd t=0.
\end{equation}
This proves uniform convergence by contradiction. At $\zeta$ we have
$u(\zeta)=w(\zeta)$, so~\eqref{eq:paired-elliptic} gives
$|u(\zeta)|=o_K(\delta^2)$. The lower Lipschitz bound for $u$ in
Step~1 gives $|z_\zeta-\zeta|\le C_K|u(\zeta)|$. All pairs under
consideration lie in the larger disk for small $\delta$, and separation
bounds their number by $C_K\delta^{-2}$. Squaring and summing proves
\eqref{eq:paired-square}.
\end{proof}

The estimate~\eqref{eq:paired-square} compares the two fields at the
same vortex. The displacement in~\eqref{eq:displacement} is measured
from a rigid lattice site. For a general near-minimizer of the full
problem, energy control alone allows a disk of zeros. Indeed, a logarithmic cutoff between
radii~$r_1<r_2$ has Dirichlet cost~$2\pi/\log(r_2/r_1)$. For fixed~$\Omega$,
multiply a smooth ground state by this cutoff and normalize the mass.
Taking~$r_2\to0$ and $r_1/r_2\to0$ makes the energy cost tend to zero.

\subsection{Fitting the lattice after removing the local slope}\label{sec:fit}

Lemma~\ref{le:normalized} controls the density $\widetilde q=|p/c|^2$,
but division by $c$ need not preserve the lowest Landau level. We need a
field in that level with the same local zeros as $p$. Freezing $c$ at the
center of each cell costs $O(\delta)$ across the cell. To remove this
first-order error, we write the linear variation of $\log c$ as the real
part of a holomorphic linear function.

Fix~$K\Subset U\Subset B_{\sqrt{s}}$, with $K$ compact and $U$ open, and take
$C_\Omega,c,\widetilde q$ as in~\eqref{eq:normalized-density}.
Identifying~$t=(t_1,t_2)$ with $t_1+it_2$, set
\begin{subequations}\label{eq:fitfield}
\begin{align}
 b_\Omega(x)&=(\partial_{x_1}-i\partial_{x_2})\log C_\Omega(x),\\
 A_z(t)&=\frac{1-\delta b_\Omega(\delta z)t}{c(z)},\qquad
 P_z(t)=A_z(t)(\tau_zp)(t).
\end{align}
\end{subequations}
By~\eqref{eq:lll} and~\eqref{eq:recenter}, $P_z$ is an entire lowest-level
field. On each fixed disk~$A_z$ is bounded away from zero for small $\delta$, so
the zeros there are precisely the translated zeros of $p$.
Since~$\Ree(b_\Omega(x)t)=\nabla\log C_\Omega(x)\cdot t$, the linear terms in
$|A_z(t)|^2$ and $C_\Omega(\delta z+\delta t)^{-2}$ agree. The uniform second
derivative bound in~\eqref{eq:normalized-density} and the
bound~\eqref{eq:projected-bound} on $p$ give
\begin{equation}\label{eq:fitdensity}
 \big||P_z(t)|^2-\widetilde q(z+t)\big|\byeq{eq:projected-bound}{\le} C\delta^2|t|^2
             \qquad (z,t\in\R^2).
\end{equation}
We need the estimate on the whole plane to test against Schwartz kernels.

\begin{lemma}[Integrated error of the corrected fit]\label{le:tangent}
For each fixed~$\varrho>0$, let
\begin{equation}\label{eq:fitdistance}
 \mathsf d(z)=\min_{\Phi\in\T}\|P_z-\Phi\|_{C^0(\overline B_\varrho)}.
\end{equation}
Then
\begin{equation}\label{eq:tangent}
 \int_{K/\delta}\mathsf d(z)^2\dd z\longrightarrow0.
\end{equation}
\end{lemma}

The integral in~\eqref{eq:tangent} is unnormalized. If it stayed bounded away
from zero along a sequence, we could find a center where the fitting error
dominates both the Fourier residuals and the remainder in~\eqref{eq:fitdensity}.
Dividing by that error would give an infinitesimal motion of the reference field
by Lemma~\ref{lem:tangentflat}, contradicting optimality of the fit.

\begin{proof}
It suffices to take $\varrho\ge4$, since enlarging the window cannot decrease
the minimum in~\eqref{eq:fitdistance}. Compactness of $\T$ gives a minimizer.
The error~$\mathsf d$ is continuous and globally bounded by~\eqref{eq:fitfield}
and~\eqref{eq:projected-bound}. On~$U/\delta$ we have~$c=\sqrt a$
by~\eqref{eq:a} and~\eqref{eq:normalized-density}. Thus~\eqref{eq:nocore}
and~\eqref{eq:fitfield} give~$\mathsf d=o(1)$ uniformly on
$K'/\delta$ for every compact~$K'\subset U$.

\emph{Step 1. Change of center.}
For $l\in\Z^2$, also regarded as a complex number, put $x=\delta z$ and
$m=\op{Im}(b_\Omega(x)l)$. We claim that
\begin{equation}\label{eq:fitshift}
 \big\|\tau_lP_z-e^{i\pi l^\perp\cdot z-i\delta m}P_{z+l}\big\|_{C^0(\overline B_\varrho)}
 \le C_\varrho\delta^2(1+|l|)^2.
\end{equation}
By~\eqref{eq:weylcomp} and~\eqref{eq:fitfield}, it suffices to
compare~$A_z(l+t)$ and $e^{-i\delta m}A_{z+l}(t)$. For $0\le\sigma\le1$
set~$f(\sigma)=e^{-i\sigma\delta m}C_\Omega(x+\sigma\delta l)^{-1}$. The phase
supplies the imaginary part in $f'(0)=-\delta b_\Omega(x)l/c(z)$. By the
derivative bounds in~\eqref{eq:normalized-density}, $\|f''\|_\infty\le
C\delta^2|l|^2$. Thus the constant terms~$f(0)+f'(0)$ and $f(1)$ differ by
$O(\delta^2|l|^2)$. The coefficients of $t$ differ by $O(\delta^2|l|)$, since
the derivative of $f(\sigma)b_\Omega(x+\sigma\delta l)$ is $O(\delta|l|)$. The
global bound~\eqref{eq:projected-bound} proves~\eqref{eq:fitshift}.

\emph{Step 2. Choice of center.}
Take~$\chi\in C_c^\infty(U)$ with $0\le\chi\le1$ and $\chi=1$ on $K$.
If~\eqref{eq:tangent} fails, along a sequence~$\delta\downarrow0$ we have
\begin{equation}\label{eq:fitmass}
 I=\int_{\R^2}\chi(\delta z)^2\mathsf d(z)^2\dd z\ge c_*>0.
\end{equation}
Put $r_\delta=m_*(D)\widetilde q-1$. We need small residuals on
fixed windows and a polynomial bound for the errors at other centers.
Define
\begin{equation}\label{eq:selection-cost}
 E(z)=\int G(t)|r_\delta(z+t)|^2\dd t+\delta^4,\qquad
 B(z)=\sum_{l\in\Z^2}\frac{\mathsf d(z+l)^2}{(1+|l|)^8}.
\end{equation}
By~\eqref{eq:normalized-tests} on a slightly larger compact subset of
$U$ and Gaussian decay across the gap, using $\|r_\delta\|_\infty=O(1)$,
\begin{equation}\label{eq:selection-expectation}
                   \int\chi(\delta z)^2 E(z)\dd z=o(1).
\end{equation}
Since $\|\chi(\delta(\cdot-l))-\chi(\delta\,\cdot)\|_2
\le |l|\|\nabla\chi\|_2$ and $\mathsf d$ is bounded, we have
\begin{equation}\label{eq:shiftedI}
 \int\chi(\delta z)^2\mathsf d(z+l)^2\dd z\le2I+C|l|^2,
 \qquad\int\chi(\delta z)^2 B(z)\dd z\le C(I+1).
\end{equation}
Discard the set where $B>C'\mathsf d^2$. For $C'$ sufficiently large
at least half of $I$ remains, by~\eqref{eq:fitmass}. Averaging
$E/\mathsf d^2$ there with weight $\chi(\delta z)^2\mathsf d^2$ gives
centers $z_j$ for $\delta=\delta_j\downarrow0$ such that
\begin{equation}\label{eq:fitselected}
 0<\alpha_j=\mathsf d(z_j)\to0,\qquad E(z_j)=o(\alpha_j^2),\qquad
 \mathsf d(z_j+l)\le C\alpha_j(1+|l|)^4\quad(l\in\Z^2).
\end{equation}
Here $\alpha_j\to0$ by uniform local crystallization on $\supp\chi$,
and $\delta_j^2=o(\alpha_j)$ by the definition of $E$.

\emph{Step 3. Growth of the rescaled error.}
Let $\Phi_j$ minimize~\eqref{eq:fitdistance} at $z_j$, and put
$v_j=(P_{z_j}-\Phi_j)/\alpha_j$. Take a minimizer at $z_j+l$ and undo the
translation and phase in~\eqref{eq:fitshift}. The
family~\eqref{eq:orbitdefinition} is invariant under both operations.
By~\eqref{eq:fitshift} and~\eqref{eq:fitselected} we obtain~$\Phi_{j,l}\in\T$,
with $\Phi_{j,0}=\Phi_j$, such that
\begin{equation}\label{eq:translated-fit}
 \|P_{z_j}-\Phi_{j,l}\|_{C^0(\overline B_\varrho(l))}
 \byeq{eq:fitshift}{\le}\mathsf d(z_j+l)+C_\varrho\delta_j^2(1+|l|)^2
 \byeq{eq:fitselected}{\le} C\alpha_j(1+|l|)^4.
\end{equation}
For neighboring integer points~$l,l'$ both windows contain~$\overline B_1(l)$.
Applying Lemma~\ref{lem:orbit} after recentering at $l$ gives
\begin{equation}\label{eq:orbit-chain}
 |\Phi_{j,l}(t)-\Phi_{j,l'}(t)|
 \bylemma{lem:orbit}{\le} C\alpha_j(1+|l|)^4(1+|t-l|)^2.
\end{equation}
Join~$0$ to an integer point within distance one of $t$ by a shortest coordinate
path. It has $O(1+|t|)$ steps, with $|l|+|t-l|\le C(1+|t|)$ throughout. Summing
the estimate along the path and using the fit on the last window
gives~$|v_j(t)|\le C(1+|t|)^7$. By~\eqref{eq:lll}, the
estimates~\eqref{eq:centered-cauchy} and holomorphic compactness we may
assume~$v_j\to v$ and $\Phi_j\to\Phi_*\in\T$ locally smoothly. The limit~$v$ is
a polynomially bounded entire lowest-level field.

\emph{Step 4. Linearized constraints.}
By~\eqref{eq:fitfield} and~\eqref{eq:projected-bound}, $|P_{z_j}(t)|\le
C(1+|t|)$. Step~3 thus bounds~$(|P_{z_j}|^2-|\Phi_j|^2)/\alpha_j$ by
$C(1+|t|)^8$. The cost of replacing~$|P_{z_j}(t)|^2$ by $\widetilde q(z_j+t)$ in
this quotient is at most~$C(\delta_j^2/\alpha_j)|t|^2$ by~\eqref{eq:fitdensity}.
Dominated convergence against Schwartz tests and~\eqref{eq:fitselected} give
\begin{equation}\label{eq:fitvariation}
 \frac{\widetilde q(z_j+\cdot)-|\Phi_j|^2}{\alpha_j}
 \longrightarrow \dot q:=2\Ree(\overline{\Phi_*}v)
                       \quad\text{in }\mathcal S'(\R^2).
\end{equation}
By~\eqref{eq:thetafourier}, $m_*(D)|\Phi_j|^2=1$.
Applying $m_*(D)$ to~\eqref{eq:fitvariation} gives on the left
$r_{\delta_j}(z_j+\cdot)/\alpha_j$, which tends to zero in
$L^2_{\rm loc}$ by~\eqref{eq:fitselected} since $G$ is strictly
positive on each compact set. Thus
\begin{equation}\label{eq:tangent-tests}
 m_*\widehat{\dot q}=0,\qquad
 M\widehat{\dot q}=0,\qquad \widehat{\dot q}|_{B_d}=0 .
\end{equation}
The last two conclusions follow by local division using
\eqref{eq:multiplier-division} and the positivity of $m_*$ on $B_d$.

\emph{Step 5. Improving the fit.}
By Lemma~\ref{lem:tangentflat}, $v$ is the derivative of a curve of triangular
fields. Use the action $T$ of~\eqref{eq:local-action} and choose
$a_0=(\theta,y,\omega)$ so that $v=\left.\frac{\dd}{\dd\sigma}T_{\sigma
a_0}\Phi_*\right|_{\sigma=0}$. The same change of parameters applied to $\Phi_j$
gives a better fit. Indeed, $\Phi_j\to\Phi_*$ locally smoothly, so Taylor
expansion in $\sigma$ on $\overline B_\varrho$ gives
\begin{equation}\label{eq:fit-motion}
 T_{\alpha_j a_0}\Phi_j=\Phi_j+\alpha_jv+o(\alpha_j)
                      =P_{z_j}+o(\alpha_j),
\end{equation}
where the last equality uses $v_j\to v$ on this disk. Since $T_{\alpha_j
a_0}\Phi_j\in\T$, the error in~\eqref{eq:fit-motion} contradicts $\mathsf
d(z_j)=\alpha_j$ in~\eqref{eq:fitdistance}.
\end{proof}

\subsection{Developing the vortex triangles}\label{sec:develop}

On each face the corrected fit gives a rotation close to the gradient
of the development. Geometric rigidity then gives a single rotation
for the disk, and Poincar\'e's inequality fixes the translation.

\begin{proof}[Proof of Theorem~\ref{th:main} and the lattice assertion of Corollary~\ref{co:projected-crystallization}]
In Steps~1--5 we work with the zeros of $p$, writing $z_\ell$ for a
projected zero. In Step~6 we transfer the labels to the physical zeros
of stationary states.
Fix~$0<\eta<1$ and $\max\{\eta,1/2\}<\eta'<1$. Take a closed disk~$K$
containing~$\overline B_{\eta'\sqrt{s}}$ in its interior and an open set~$U$
with $K\Subset U\Subset B_{\sqrt{s}}$. We construct the labelling on a disk
strictly between~$D_{\eta',\delta}$ and $K/\delta$, with a fixed macroscopic
margin on both sides. Thus every face meeting~$D_{\eta',\delta}$ can be used in
full. Lemma~\ref{le:zero-pairs} gives simplicity and degree~$+1$
throughout~$K/\delta$.

\emph{Step 1. Neighbors and labels.}
By~\eqref{eq:geometry} the first two lattice distances are~$d$ and $\sqrt3\,d$.
The uniform matching on fixed windows in the proof of Lemma~\ref{le:zero-pairs}
gives exactly six vortices within~$4d/3$ of each vortex under consideration.
Their positions relative to it agree up to $o(1)$ with the vertices of a regular
hexagon of radius~$d$. Their bisectors with the central vortex bound a hexagon
of circumradius~$d/\sqrt3+o(1)$. Every other bisector is at distance at least
$3d/4$ from that vortex for small $\delta$. Hence the hexagon is its actual
Voronoi cell. In the regular configuration only two of the six bisectors are
active at each corner, and the intersections are transverse. This persists under
the perturbation, so exactly three cells meet at each corner.

The dual Delaunay triangles therefore agree on overlaps, with six faces at each
vortex. These triangles cover the larger disk on which we construct the labels.
Indeed, by the covering radius of the lattice~\eqref{eq:geometry} and the same
local matching, every point lies within~$d/\sqrt3+o(1)$ of a vortex. The six
incident faces contain the disk of radius~$\sqrt3\,d/2-o(1)$ about that vortex,
by the altitude of the limiting equilateral triangle. All these comparisons
involve only the finite set of vortices in $K/\delta$.

Choose a vortex nearest the origin, label it~$0$, and identify one incident face
with an elementary triangle of $\ltri$, preserving orientation. Across a shared
edge reflect the image triangle in that edge and map the next face affinely onto
the reflected triangle. Around a vertex the six image sectors have angle~$\pi/3$
each, so continuation returns the initial labels (Figure~\ref{fig:development}).
Thus labels extend consistently in a neighborhood of every point, including
edges and vertices. Subdividing a homotopy into pieces lying in these
neighborhoods shows that continuation depends only on the homotopy class of a
path with fixed endpoints. The disk is simply connected, so we obtain a
continuous piecewise affine map~$Y=Y_\Omega$. For each $\Omega$ fix the same
initial labelled face for every disk. Uniqueness of continuation then gives
compatibility under restriction.

\begin{figure}[t]
 \centering
 \includegraphics[width=10.2cm]{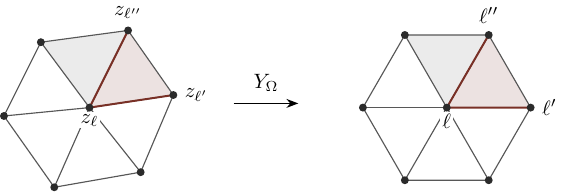}
 \caption{Developing the six Delaunay faces at an interior vortex. The labels of one face determine those of the next across their common edge. Six equilateral sectors fill one turn about~$\ell$. The distorted star on the left is schematic.}
 \label{fig:development}
\end{figure}

\emph{Step 2. The gradient on a face.}
Take $\varrho$ larger than the diameter of every face meeting
$D_{\eta',\delta}$, and let $z$ be an interior point of such a face
$T$ with vertices $z_1,z_2,z_3$. The vectors $z_i-z$ are zeros
of $P_z$ by~\eqref{eq:fitfield}. Every $\Phi\in\T$ satisfies
$|\Phi(t)|\ge c\min\{1,\dist(t,\Zs(\Phi))\}$ by simplicity and
periodicity. Since $\mathsf d=o(1)$ uniformly on $K/\delta$, a
minimizer in~\eqref{eq:fitdistance} has zeros $v_i$ satisfying
\begin{equation}\label{eq:edgefit}
                  \max_i |z_i-z-v_i|\le C\mathsf d(z).
\end{equation}
By the distance gaps of Step~1 the $v_i$ form an elementary triangle
in the same cyclic order. A rigid motion with rotation $R_z$ therefore
takes $v_i$ to the assigned labels $Y(z_i)$. With
$B_T=(z_2-z_1,z_3-z_1)$ and $A_T=\nabla Y|_T$ we get
\begin{equation}\label{eq:face-matrix}
 (A_T-R_z)B_T=R_z\big((v_2-v_1,v_3-v_1)-B_T\big).
\end{equation}
Step~1 bounds $B_T^{-1}$ uniformly. Hence
\begin{equation}\label{eq:face-distortion}
 \dist(\nabla Y(z),SO(2))\le |A_T-R_z|\le C\mathsf d(z)
\end{equation}
almost everywhere. Integrating and applying Lemma~\ref{le:tangent}
gives the full strain estimate
\begin{equation}\label{eq:totalstrain}
 \int_{D_{\eta',\delta}}\dist(\nabla Y,SO(2))^2\dd z
 \le C\int_{K/\delta}\mathsf d^2\dd z=o(1).
\end{equation}

\emph{Step 3. A common rotation.}
The continuous piecewise affine map~$Y$ belongs to $W^{1,2}$ on this disk. Apply
the rigidity theorem of Friesecke, James and M\"uller~\cite[Theorem~3.1]{fjm} on
the unit disk to $Y(r\,\cdot)/r$, where $r=\eta'\sqrt{s}/\delta$. Scaling back
gives~$Q'\in SO(2)$ with
\begin{equation}\label{eq:one-R}
 \int_{D_{\eta',\delta}}|\nabla Y-Q'|^2\dd z
 \le C\int_{D_{\eta',\delta}}\dist(\nabla Y,SO(2))^2\dd z
 \byeq{eq:totalstrain}{=}o(1).
\end{equation}
Choose~$Q_\Omega^{-1}$ by the same theorem on $D_{1/2,\delta}$. By compatibility
of the labels, the two estimates~\eqref{eq:one-R} on the common disk
give~$|D_{1/2,\delta}|\,|Q_\Omega^{-1}-Q'|^2=o(1)$.
Hence~$|Q_\Omega^{-1}-Q'|=o(\delta)$. Substitution in~\eqref{eq:one-R} yields
\begin{equation}\label{eq:common-strain}
 \int_{D_{\eta',\delta}}|\nabla Y-Q_\Omega^{-1}|^2\dd z=o(1).
\end{equation}
Every face meeting~$D_{\eta,\delta}$ lies in $D_{\eta',\delta}$ for small
$\delta$. Its area is bounded below and its gradient is constant. Thus we
obtain~\eqref{eq:gradmain} from the estimate
\begin{equation}\label{eq:uniform-rotation}
 \max_{T\cap D_{\eta,\delta}\ne\varnothing}|A_T-Q_\Omega^{-1}|^2
 \le C\int_{D_{\eta',\delta}}|\nabla Y-Q_\Omega^{-1}|^2\dd z
 \byeq{eq:common-strain}{=}o(1).
\end{equation}

\emph{Step 4. Injectivity and bond vectors.}
Put~$\varsigma_\Omega=\|\nabla Y-Q_\Omega^{-1}\|_{L^\infty(D_{\eta,\delta})}$.
Integration along segments in the disk gives, for $z,z'\in D_{\eta,\delta}$,
\begin{equation}\label{eq:segmentdevelopment}
 |Y(z)-Y(z')-Q_\Omega^{-1}(z-z')|\byeq{eq:uniform-rotation}{\le}\varsigma_\Omega|z-z'|.
\end{equation}
Since~$\varsigma_\Omega=o(1)$ by~\eqref{eq:uniform-rotation}, $Y$ is injective
and bi-Lipschitz. An elementary triangle contains no lattice sites other than
its vertices. Thus each site in the image has a unique vortex preimage,
including on faces cut by the boundary. Delaunay edges map to lattice edges.
Conversely, by~\eqref{eq:segmentdevelopment}, adjacent labels have preimages at
distance at most~$d/(1-\varsigma_\Omega)<4d/3$ whenever both lie in the disk.
Step~1 makes them Delaunay neighbors.

For any choice of translation and each such edge of $T$ we
have~$h_{\ell'}-h_\ell=Q_\Omega(Q_\Omega^{-1}-A_T)(z_{\ell'}-z_\ell)$. Using the
uniform upper length and lower area bounds of Step~1 and counting at most three
edges per face, we obtain~\eqref{eq:bonds} in the form
\begin{equation}\label{eq:bond-sum}
 \sum_{\substack{\ell\sim\ell'\\z_\ell,z_{\ell'}\in D_{\eta,\delta}}}
 |h_{\ell'}-h_\ell|^2
 \le C\int_{D_{\eta',\delta}}|\nabla Y-Q_\Omega^{-1}|^2\dd z
 \byeq{eq:common-strain}{=}o(1).
\end{equation}

\emph{Step 5. A common translation.}
Fix the mean on the same central disk used to choose the rotation. Set
\begin{subequations}\label{eq:translationfit}
\begin{align}
 V_\delta(x)&=Y(x/\delta)-Q_\Omega^{-1}x/\delta,\\
 b_\delta&=\frac{1}{|B_{\sqrt{s}/2}|}\int_{B_{\sqrt{s}/2}}V_\delta(x)\dd x,
 \qquad t_\Omega=-Q_\Omega b_\delta.
\end{align}
\end{subequations}
Under the change of variables $x=\delta z$, the integral in~\eqref{eq:common-strain}
is exactly $\|\nabla V_\delta\|_{L^2(B_{\eta'\sqrt{s}})}^2$, since the scaling
factors cancel in dimension two. By Poincar\'e's inequality we
can subtract the mean over this disk. Averaging the difference over its fixed
subdisk $B_{\sqrt{s}/2}$ controls the change of mean to $b_\delta$. Thus
\begin{equation}\label{eq:positionfield}
 \|V_\delta-b_\delta\|_{H^1(B_{\eta'\sqrt{s}};\R^2)}
 \le C_{\eta'}\|\nabla V_\delta\|_{L^2(B_{\eta'\sqrt{s}})}
 \byeq{eq:common-strain}{=}o(1).
\end{equation}
Here $\eta'<1$ is fixed, and $V_\delta$ is defined on this disk for all
sufficiently small $\delta$ by Step~1.

Put~$E(z)=Y(z)-Q_\Omega^{-1}z-b_\delta$. Integrating the affine interpolant in
barycentric coordinates gives
\begin{equation}\label{eq:vertexnorm}
 \int_T|E|^2\dd z=\frac{|T|}{12}
       \left(\sum_{z_i\in{\mathrm{vert}}(T)}|E(z_i)|^2+
             \left|\sum_{z_i\in{\mathrm{vert}}(T)}E(z_i)\right|^2\right).
\end{equation}
By~\eqref{eq:translationfit}, $E(z_\ell)=-Q_\Omega^{-1}h_\ell$.
Sum~\eqref{eq:vertexnorm} over the full faces meeting~$D_{\eta,\delta}$ and use
the lower area bound of Step~1. This gives
\begin{equation}\label{eq:vertex-sum}
 \delta^2\sum_{z_\ell\in D_{\eta,\delta}} |h_\ell|^2
 \byeq{eq:vertexnorm}{\le} C\delta^2\int_{D_{\eta',\delta}}|E|^2\dd z
 =C\int_{B_{\eta'\sqrt{s}}}|V_\delta-b_\delta|^2\dd x
 \byeq{eq:positionfield}{=}o(1).
\end{equation}
This proves~\eqref{eq:positions} with the same~$Q_\Omega$ and $t_\Omega$ for
every fixed~$\eta<1$.

\emph{Step 6. The physical lattice.}
Suppose $u$ is stationary for the full problem. Give each physical zero
the label of its partner from Lemma~\ref{le:zero-pairs}. Work on a
slightly larger disk to include every face meeting $D_{\eta,\delta}$.
By~\eqref{eq:paired-square} the vertices move by $o(\delta^2)$ uniformly.
The strict distance gaps and transverse intersections in Step~1 therefore
give the same neighbors and oriented faces. In particular these are the
Delaunay faces of the physical zeros.

Let $Y^p$ and $Y^u$ be the two affine interpolants of these labels.
On corresponding faces the edge matrices differ by $o(\delta^2)$ and
have uniformly bounded inverses by Step~2. Since their images have
identical edge vectors, the two gradients on those faces differ by
$o(\delta^2)$. This proves~\eqref{eq:gradmain} for $Y^u$ with the same
$Q_\Omega$, and Step~4 gives injectivity and the assertion about the
sites in its image. Points with the same barycentric coordinates on
corresponding faces are $o(\delta^2)$ apart and have the same image
under the respective maps.
The uniform Lipschitz bound on $Y^p$ therefore gives
$\|Y^u-Y^p\|_{L^\infty(D_{\eta,\delta})}=o(\delta^2)$.

Keep $t_\Omega$ from Step~5. The sum of the squared changes in the
displacements is $o(\delta^2)$ by~\eqref{eq:paired-square}. The sum for
the bond vectors is at most twelve times as large, since each endpoint
has six neighbors. Applying~\eqref{eq:bonds} and~\eqref{eq:positions}
on the larger disk for $p$ proves both estimates for $u$.
\end{proof}

\subsection{The smooth count and the displacement of the vortices}\label{sec:count}

We compute the smooth count first for $p$. For stationary states we
transfer it to $u$ by~\eqref{eq:paired-square}. The same Taylor expansion
then gives the displacement law for both arrays.

\begin{proof}[Proof of Theorem~\ref{th:bulk-count} and the corresponding assertions of Corollary~\ref{co:projected-crystallization}]
\emph{Step 1. The projected count.}
The projection~$p$ is nonzero by~\eqref{eq:coarse} and $\|u\|_2=\delta^{-1}$.
For $p=e^{-\pi|z|^2/2}F$ as in~\eqref{eq:lll}, let $m_\zeta$ denote the
multiplicity of $\zeta$ as a zero of $F$. The divisor identity~\eqref{eq:zeros}
reads
\begin{equation}\label{eq:projected-divisor}
 \Delta_z\log |p|^2
      =4\pi\left(\sum_{\zeta\in \Zs(p)}m_\zeta\,\delta_\zeta-1\right)
      \qquad\text{in }\mathcal D'(\R^2).
\end{equation}
Testing~\eqref{eq:projected-divisor} with $\varphi(\delta z)$ and changing
variables to $x=\delta z$ gives
\begin{equation}\label{eq:projected-count}
 \sum_{\zeta\in \Zs(p)}m_\zeta\varphi(\delta \zeta)-\delta^{-2}\int_{\R^2}\varphi(x)\dd x
  =\frac{1}{4\pi}\int_{\R^2}\log|p(x/\delta)|^2\,\Delta\varphi(x)\dd x.
\end{equation}

\emph{Step 2. Density in the developed coordinates.}
Write $Y=Y_\Omega$ for the development of the projected zeros.
On every closed bulk disk $K$ we claim that
\begin{equation}\label{eq:developed-density}
 q(z)=\rhotf(\delta z)q_\triangle^0(Y(z))+o(1)
             \qquad\text{uniformly for }\delta z\in K .
\end{equation}
Indeed, center at a vertex $\zeta_\ell$ of the face containing $z$,
working in a slightly larger disk. Along any sequence we may assume
$\delta\zeta_\ell\to x$, $Q_\Omega\to Q$ and, by~\eqref{eq:nocore},
$\tau_{\zeta_\ell}p\to\sqrt{\rhotf(x)}\,\Phi$ locally, with
$\Phi\in\T$ and $\Phi(0)=0$. The six neighboring zeros converge
relative to $\zeta_\ell$ to $Qe$ for the six shortest vectors $e$
by~\eqref{eq:bonds}. These determine the orientation modulo $\pi/3$,
so $|\Phi(t)|^2=q_\triangle^0(Q^{-1}t)$ by the symmetry established
after~\eqref{eq:zeros}. On the face,
$Y(z)=\ell+Q_\Omega^{-1}(z-\zeta_\ell)+o(1)$ by~\eqref{eq:gradmain}.
The face diameters are bounded, proving~\eqref{eq:developed-density}
by compactness.

\emph{Step 3. Averaging the logarithm.}
On each such full face $T$, for either $f=q$ or
$f=\rhotf(\delta\,\cdot)\,q_\triangle^0(Y)$, we have uniformly
\begin{equation}\label{eq:count-sublevels}
 |\{z\in T:f(z)<\sigma\}|\le C_K\sigma,\qquad 0<\sigma<1.
\end{equation}
For $q$ use~\eqref{eq:bulk-linear-zero} and separation. For the other
density use the simple triangular zeros, the lower bound on $\rhotf$
and the uniformly bounded inverse face gradients. Thus replacing
$\log f$ by $\max\{\log f,-M\}$ costs at most $C_K e^{-M}$ in
$L^1(T)$ by integration in the level. For fixed $M$ the truncated
logarithm is Lipschitz. By~\eqref{eq:developed-density} and then
$M\to\infty$, the two logarithms differ by $o(1)$ in $L^1(T)$,
uniformly in $T$.

The two elementary triangles of a period parallelogram have equal
means of $\log q_\triangle^0$ by inversion and periodicity.
As $Y$ is affine on each face, $\log q_\triangle^0(Y)$ has that same
mean there. For a smooth macroscopic test supported in the interior
of $K$, freeze its value on each face at one vertex. The total cost
in macroscopic area is $O(\delta)$ by uniform integrability, bounded
diameters and the $O_K(\delta^{-2})$ face count. Hence, writing
$\mathcal C_\triangle$ for a unit period cell,
\begin{equation}\label{eq:bulk-log-limit}
 \log|p(x/\delta)|^2\longrightarrow
 \log\rhotf(x)+\int_{\mathcal C_\triangle}\log|\utri(y)|^2\dd y
 \quad\text{in }\mathcal D'(B_{\sqrt{s}}).
\end{equation}
The cell integral drops out of~\eqref{eq:projected-count}
because~$\int_{\R^2}\Delta\varphi=0$.

\emph{Step 4. The two counts.}
Equations~\eqref{eq:projected-count} and~\eqref{eq:bulk-log-limit} give
the first equality of~\eqref{eq:bulk-count} for the projected zeros.
For stationary states of the full problem, sum over pairs with at
least one rescaled endpoint in $\supp\varphi$.
Lemma~\ref{le:zero-pairs} gives~$O_\varphi(\delta^{-2})$ such pairs, all of
multiplicity one. The mean value theorem and Cauchy--Schwarz yield
\begin{equation}\label{eq:physical-count-transfer}
 \sum_\zeta|\varphi(\delta z_\zeta)-\varphi(\delta \zeta)|
 \le \delta\|\nabla\varphi\|_\infty
          \bigl(\#\{\zeta\}\bigr)^{1/2}
          \left(\sum_\zeta|z_\zeta-\zeta|^2\right)^{1/2}
 \byeq{eq:paired-square}{=} o_\varphi(\delta).
\end{equation}
Thus~\eqref{eq:physical-count-transfer} gives the same limit for the
physical zeros. For the second equality in~\eqref{eq:bulk-count},
integrate by parts twice and
use~$\Delta\log\rhotf(x)=-4s/(s-|x|^2)^2$ from~\eqref{eq:tf}.
Multiplying~\eqref{eq:bulk-count} by $\delta^2$ before approximating~$\mathbf
1_{B_{\eta\sqrt{s}}}$ from above and below by smooth bulk weights gives, for
each $0<\eta<1$ and $v=p$ (also $v=u$ in the stationary case),
\begin{equation}\label{eq:sitecount}
 \delta^2\#\{z\in D_{\eta,\delta}:v(z)=0\}\longrightarrow\pi\eta^2s.
\end{equation}

\emph{Step 5. Comparison with the rigid lattice.}
Use $z_\ell$ and $Y_\Omega$ for the zeros and the map of the array under
consideration, with any rigid fit satisfying~\eqref{eq:positions}
on every fixed bulk disk.
Fix~$\eta$ with $\supp\varphi\subset B_{\eta\sqrt{s}}$ and take
$\eta<\eta'<1$. To include every rigid site in the support we must
check coverage near the observation boundary. On $B_{\eta'\sqrt{s}}$ set
\begin{equation}\label{eq:macrodevelopment}
 X_\delta(x)=\delta\big(Q_\Omega Y_\Omega(x/\delta)+t_\Omega\big).
\end{equation}
At each vertex, $X_\delta(\delta z_\ell)-\delta z_\ell=-\delta h_\ell$.
For small $\delta$, every face meeting $D_{\eta,\delta}$ lies in
$D_{\eta',\delta}$. Affine interpolation therefore gives
\[
 \|X_\delta-\op{id}\|_{L^\infty(B_{\eta\sqrt{s}})}
 \le \delta\max_{z_\ell\in D_{\eta',\delta}}|h_\ell|
 \le \left(\delta^2\sum_{z_\ell\in D_{\eta',\delta}}|h_\ell|^2\right)^{1/2}
 \byeq{eq:positions}{=}o(1).
\]
The straight-line homotopy to
the identity on $\partial B_{\eta\sqrt{s}}$ therefore avoids~$\supp\varphi$. The
degree is one at every point of the support. By~\eqref{eq:macrodevelopment} and
Section~\ref{sec:develop}, each rigid site~$\delta a_\ell$ in the support has a
unique preimage~$\delta z_\ell$ with $z_\ell\in D_{\eta,\delta}$.

Poisson summation with~\eqref{eq:geometry} and~\eqref{eq:fourier} gives
\begin{equation}\label{eq:rigidcount}
 \sum_{\ell\in\ltri}\varphi(\delta a_\ell)
       =\delta^{-2}\int_{\R^2}\varphi(x)\dd x+o(1).
\end{equation}
Indeed, $|\widehat\varphi(k)|\le C_\varphi(1+|k|)^{-4}$ bounds the nonzero modes
by $C_\varphi\delta^2\sum_{0\ne\gamma\in\ltri^*}|\gamma|^{-4}$ uniformly in the
rigid motion. By coverage, the sum in~\eqref{eq:rigidcount} can be restricted to
the labels of vortices in $D_{\eta,\delta}$. Taylor's formula
and~\eqref{eq:positions} give
\begin{equation}\label{eq:count-taylor}
\begin{aligned}
 &\sum_{z_\ell\in D_{\eta,\delta}}
      \big(\varphi(\delta z_\ell)-\varphi(\delta a_\ell)\big)\\
 &\qquad=\delta\sum_{z_\ell\in D_{\eta,\delta}}
                    h_\ell\cdot\nabla\varphi(\delta a_\ell)
      +O_\varphi\left(\delta^2\sum_{z_\ell\in D_{\eta,\delta}}|h_\ell|^2\right).
\end{aligned}
\end{equation}
The remainder is $o(1)$ by~\eqref{eq:positions}. The same bound
allows~$\nabla\varphi(\delta z_\ell)$ in place of $\nabla\varphi(\delta
a_\ell)$. Subtracting~\eqref{eq:rigidcount} from the count
in~\eqref{eq:bulk-count} and integrating by parts once
proves~\eqref{eq:displacement}, since~\eqref{eq:tf}
gives~$-\nabla\log\rhotf(x)/(4\pi)=x/(2\pi(s-|x|^2))$.

\emph{Step 6. Total displacement.}
Write $V=-\nabla\log\rhotf/(4\pi)$ on $B_{\eta\sqrt{s}}$. Apply Cauchy--Schwarz
in~\eqref{eq:displacement} and bound the squared gradient sum by the full
lattice sum in~\eqref{eq:rigidcount} with weight~$|\nabla\varphi|^2$. Taking the
supremum over real tests gives
\begin{equation}\label{eq:gradient-sup}
 \liminf_{\Omega\uparrow1}\sum_{z_\ell\in D_{\eta,\delta}}|h_\ell|^2
   \byeq{eq:displacement}{\ge}\sup_{\substack{\varphi\in C_c^\infty(B_{\eta\sqrt{s}})\\
                       \nabla\varphi\ne0}}
     \frac{\big(\int_{B_{\eta\sqrt{s}}}V\cdot\nabla\varphi\dd x\big)^2}
          {\int_{B_{\eta\sqrt{s}}}|\nabla\varphi|^2\dd x}
   =\int_{B_{\eta\sqrt{s}}}|V|^2\dd x.
\end{equation}
For the last equality, subtract the constant boundary value of
$-\log\rhotf/(4\pi)$ and approximate the resulting potential in
$H^1_0(B_{\eta\sqrt{s}})$ by smooth compactly supported functions. Their
gradients converge to $V$, attaining the Cauchy--Schwarz bound in the limit.
By~\eqref{eq:tf} and the substitution~$t=r^2/s$,
\begin{equation}\label{eq:radial-integral-D}
 \int_{B_{\eta\sqrt{s}}}|V|^2\dd x
 =\frac{1}{2\pi}\int_0^{\eta\sqrt{s}}\frac{r^3}{(s-r^2)^2}\dd r
 =\frac{1}{4\pi}\int_0^{\eta^2}\frac{t}{(1-t)^2}\dd t.
\end{equation}
The primitive~$(1-t)^{-1}+\log(1-t)$ gives~\eqref{eq:positionlower}.
\end{proof}

\begin{remark}
The constants in the bulk estimates may depend on $\eta$. The divergence
of~\eqref{eq:positionlower} as $\eta\uparrow1$ concerns successive limits. It
gives no rate for disks approaching the edge as $\Omega\uparrow1$.
\end{remark}

\subsection{The particle density}\label{sec:density}

\begin{proof}[Proof of Theorem~\ref{th:density}]
Sections~\ref{sec:develop} and~\ref{sec:count} give the assertions about
the projected zeros $\zeta_\ell$ in Corollary~\ref{co:projected-crystallization}. We use the same map $Y$ and rigid motion as in
Section~\ref{sec:develop}.

\emph{Step 1. The microscopic pattern.}
For $K=\overline B_{\eta\sqrt s}$, $0<\eta<1$, the uniform estimate
\eqref{eq:developed-density} gives
\begin{equation}\label{eq:centered-density}
 \|q(\cdot/\delta)-\rhotf\,q_\triangle^0(Y(\cdot/\delta))\|_{L^2(K)}
 \longrightarrow0 .
\end{equation}

\emph{Step 2. The common origin.}
By~\eqref{eq:translationfit} and~\eqref{eq:positionfield} on a slightly
larger disk,
\begin{equation}\label{eq:cell-density}
 \|Y(\cdot/\delta)-Q_\Omega^{-1}(\cdot/\delta-t_\Omega)\|_{L^2(K)}
 =\|V_\delta-b_\delta\|_{L^2(K)}=o(1).
\end{equation}
The periodic function $q_\triangle^0$ is Lipschitz. Combining the two
estimates gives~\eqref{eq:density} on $K$ for the projected density
$q(\cdot/\delta)$.

\emph{Step 3. The whole cloud.}
On each such disk the integral of $q(x/\delta)$ tends to $\int_K\rhotf$.
Indeed, the periodic factor has mean one and its Fourier series converges
absolutely by~\eqref{eq:thetafourier}. Each nonzero mode has frequency
of length $|\gamma|/\delta$ in $x$, so the Riemann--Lebesgue lemma
applies uniformly in the rigid motion. The total mass is
$\delta^2\|p\|_2^2=1-\delta^2\|w\|_2^2\to1$ by~\eqref{eq:coarse}.
Exhausting $B_{\sqrt{s}}$ by disks therefore leaves arbitrarily little
mass outside them in the limit. By~\eqref{eq:projected-bound} the same
holds for $q(x/\delta)^2$. The square of the comparison density is
bounded by $C\rhotf^2$, so the convergence holds on $\R^2$.

Finally, $\rho_\eps(x)=|u(x/\delta)|^2$ by~\eqref{eq:microscale}. Using
\eqref{eq:projected-bound} and~\eqref{eq:magneticembedding}, we obtain
\begin{equation}\label{eq:physical-density}
 \|\rho_\eps-q(\cdot/\delta)\|_2
 \le \delta\bigl(2\|p\|_\infty\|w\|_2+\|w\|_4^2\bigr)
 \byeq{eq:coarse}{=} O(\delta^2).
 \qedhere
\end{equation}
\end{proof}

\begin{remark}[Fourier amplitudes]\label{rem:amplitudes}
The common translation also fixes the phases of the density oscillations.
For $\gamma\in\ltri^*$ and $\chi\in C_c^\infty(\R^2)$, Cauchy--Schwarz
and the periodic averaging in Step~3 give
\begin{equation}\label{eq:amplitudes}
 \int_{\R^2}\chi(x)\rho_\eps(x)
  e^{-2\pi i\gamma\cdot Q_\Omega^{-1}(x/\delta-t_\Omega)}\dd x
 \byeq{eq:density}{\longrightarrow}
 (q_\triangle^0)_\gamma\int_{\R^2}\chi(x)\rhotf(x)\dd x .
\end{equation}
By~\eqref{eq:thetafourier}, $|(q_\triangle^0)_\gamma|=e^{-\pi|\gamma|^2/2}$.
\end{remark}

\subsection{Which first-order displacements can occur?}\label{sec:attainable}

\begin{proof}[Proof of Theorem~\ref{th:displacement-limits}]
We first pass from the count to a condition on the interpolant. 
To see the effect of the centering in~\eqref{eq:translationfit},
observe that $H_\delta=-Q_\Omega(V_\delta-b_\delta)/\delta$
for that fit, first at the vertices by~\eqref{eq:scaled-nodes} and
then on each face by affinity. This proves the mean-zero assertion
following the theorem. The argument below works for every admissible fit.
To prove the converse we insert a phase into the trial of
Proposition~\ref{pr:trial}. The first moment of the projection
determines the motion of each zero. Appendix~\ref{sec:trial} gives
the energy estimate for all fixed smooth bulk phases at once.

\emph{Step 1. The restriction imposed by the count.}
Put $x_\ell=\delta\zeta_\ell$. In each triangle join the barycenter
to the three edge midpoints. Let $C_\ell$ be the union of the pieces
assigned to $x_\ell$ in its six incident triangles, and let $H_\delta^0$
take the value $H_\delta(x_\ell)$ on $C_\ell$. Each piece has one
third of the area of its triangle. By~\eqref{eq:gradmain} and the unit
area of a lattice cell,
\begin{equation}\label{eq:node-cells}
 |C_\ell|=\delta^2(1+o(1)),\qquad \op{diam}C_\ell\le C\delta
\end{equation}
uniformly on compact subsets of $D$. On each triangle the difference
from a vertex value is bounded by the largest difference between the
three vertex values. Thus for concentric disks $K\Subset K'\Subset D$,
with $h_\ell=\zeta_\ell-a_\ell$,
\begin{equation}\label{eq:node-interpolation}
 \|H_\delta-H_\delta^0\|_{L^2(K)}^2
 \le C\sum_{\substack{\ell\sim\ell'\\ x_\ell,x_{\ell'}\in K'}}
           |h_\ell-h_{\ell'}|^2
 \byeq{eq:bonds}{=}o(1).
\end{equation}
If $H_\delta\rightharpoonup H$ locally in $L^2$, the same holds for
$H_\delta^0$. For a smooth test supported in $K$, evaluating the test
at $x_\ell$ and replacing $|C_\ell|$ by $\delta^2$ costs $o(1)$
by~\eqref{eq:node-cells} and the local $L^1$ bound. In particular,
\begin{equation}\label{eq:displacement-test}
 \int_D H\cdot\nabla\varphi\dd x
 =\lim_{\delta\downarrow0}\delta\sum_{x_\ell\in K'}
             h_\ell\cdot\nabla\varphi(x_\ell)
 \byeq{eq:displacement}{=}\int_D V\cdot\nabla\varphi\dd x .
\end{equation}
Here we used the version with the test at the vortex, justified
after~\eqref{eq:count-taylor}. This proves necessity.

\emph{Step 2. The zeros of a trial with prescribed phase.}
Fix a real $\chi\in C_c^\infty(D)$ and use the field $\utri$
of~\eqref{eq:theta}, whose zeros are $a_\ell=\ell+z_0$ with
$z_0=d(1+\tau)/2$. Write
\begin{equation}\label{eq:phase-trial}
 A=\sqrt{\rhoom}\,e^{i\chi},\qquad
 p'_\chi=P\big(A(\delta\,\cdot)\utri\big),\qquad
 p_\chi=c_\chi p'_\chi,\qquad
 c_\chi>0,\quad\|p_\chi\|_2^2=N .
\end{equation}
For $\chi=0$ this gives $p_0$ of Proposition~\ref{pr:trial}.
Put $\partial_+=\partial_1+i\partial_2$. For $x=\delta z$ in
a fixed $K\Subset D$, the first moment~\eqref{eq:Kmoments} gives
\begin{equation}\label{eq:phase-expansion}
 p'_\chi(z)=A(x)\utri(z)
 +\tfrac{\delta}{2}\partial_+A(x)D_\triangle(z)+O_{K,\chi}(\delta^2).
\end{equation}
Indeed, the derivatives of $A$ are bounded on a slightly larger compact
set, and the kernel tail outside it is exponentially small.

On a fixed disk centered at $a_\ell$ the field in the gauge
of~\eqref{eq:recenter} differs from
$A(\delta a_\ell)\tau_{a_\ell}\utri$ by $O_{K,\chi}(\delta)$ in $C^2$.
Indeed the uniform bound follows from~\eqref{eq:phase-expansion}
on a larger disk, and the centered holomorphic factors satisfy
the Cauchy estimates. At its central zero the differential of
$\tau_{a_\ell}\utri$ is complex multiplication by
$\pi D_\triangle(a_\ell)$ by~\eqref{eq:Dfield}. Its modulus is a
positive constant independent of the site. Rouch\'e's theorem gives
one simple zero $\zeta_{\ell,\chi}$ in a small disk about each
$a_\ell$, and the uniform lower bound away from these disks excludes
further bulk zeros. The displacement is $O_{K,\chi}(\delta)$ by
simplicity. Expanding at the center now gives
\begin{equation}\label{eq:phase-shift}
 \begin{aligned}
 \zeta_{\ell,\chi}-a_\ell
 &\byeq{eq:phase-expansion}{=}
 -\frac{\delta}{2\pi}\frac{\partial_+ A}{A}(\delta a_\ell)
       +O_{K,\chi}(\delta^2)\\
 &=\delta\left(V-\frac{1}{2\pi}J\nabla\chi\right)(\delta a_\ell)
       +O_{K,\chi}(\delta^2).
 \end{aligned}
\end{equation}
Multiplication by $i$ acts as $J$, and~\eqref{eq:finiteprofile}
gives $\nabla\log\rhoom=\nabla\log\rhotf+O_K(1-\Omega)$ in the bulk.
Normalization leaves the zeros unchanged.

\emph{Step 3. The energy of the projected trial.}
The energy estimate of Proposition~\ref{pr:trial} applies with this
same phase. The two quadratic terms involving the first moment cancel
on averaging because
\begin{equation}\label{eq:phase-moments}
 \av{(2q_\triangle-\bt)|D_\triangle|^2}=0,\qquad
 \av{(\overline{\utri}D_\triangle)^2}=0 .
\end{equation}
These are the cell identities~\eqref{eq:cancel}
and~\eqref{eq:trial-rotation} of Appendix~\ref{sec:trial}.
Together with~\eqref{eq:trial-normalization} the trial estimate gives
\begin{equation}\label{eq:phase-restricted}
 c_\chi^2=1+O_\chi(\delta^2(1+|\log\delta|)),\qquad
 \G(p_\chi)=D_a(p_\chi)+\int\vout|p_\chi|^2=O_\chi(\delta).
\end{equation}
Thus $p_\chi$ is a restricted near-minimizer by~\eqref{eq:restricted-lower}
and~\eqref{eq:units}.

\emph{Step 4. The full problem.}
Normalize $p_\chi+w_\chi$ to mass $N$ and call the result $u_\chi$,
where $w_\chi=-2\delta^2 S\mathcal N(p_\chi)$. By Step~3, $p_\chi$
belongs to the restricted class defined after~\eqref{eq:units}.
In particular~\eqref{eq:projected-bound} and~\eqref{eq:correction}
apply to it. The calculation of~\eqref{eq:trialcorrect} uses just
these norm bounds and~\eqref{eq:phase-restricted} for the projected
trial. It yields
\begin{equation}\label{eq:phase-relaxation}
 \G(u_\chi)
 =-4\delta^2\langle\mathcal N(p_\chi),S\mathcal N(p_\chi)\rangle+o(1)
 \byeq{eq:correction}{=}-\frac{4\gtri}{\pi\bt}+o(1).
\end{equation}
By~\eqref{eq:shell-minimum} and~\eqref{eq:units} this gives an
unrestricted near-minimizer.
The projected zeros are unchanged since $Pw_\chi=0$. In a centered
gauge $w_\chi$ is $O(\delta^2)$ in $C^1$ on fixed disks. Indeed the
kernel in~\eqref{eq:resolvent} has an integrable logarithmic singularity,
and its first derivatives there have at worst an integrable inverse
distance singularity. At infinity the Gaussian controls both bounds.
Near each zero the derivative of the projected field is uniformly
close on a small disk to an invertible complex multiplication. This
remains true after adding $w_\chi$, so the perturbed map is injective
there by integration along segments. Its boundary degree is still
one, and the lower bound off the disks excludes other zeros. Thus
the physical zeros also satisfy~\eqref{eq:phase-shift}.

In both constructions the fit $a_\ell=\ell+z_0$ works on all
interior disks. Indeed, the uniform $O_{K,\chi}(\delta)$ shifts
preserve the six nearest neighbors and their cyclic order. The Voronoi argument in Step~1
of Section~\ref{sec:develop} identifies them as the Delaunay neighbors
for both arrays.
Neighboring shifts differ by $O_{K,\chi}(\delta^2)$
by~\eqref{eq:phase-shift}, so the sum in~\eqref{eq:bonds} is
$O_{K,\chi}(\delta^2)$, as is the left side of~\eqref{eq:positions}.
The face gradients tend uniformly to $I$. For this fit the density
approximation follows on compact sets from~\eqref{eq:phase-expansion}
and~\eqref{eq:phase-restricted}, since $q_\triangle^0(z-z_0)=q_\triangle(z)$.
The tail argument in Step~3 of Section~\ref{sec:density} gives the
global approximation. Affine interpolation in~\eqref{eq:phase-shift}
now gives local uniform convergence to $V-J\nabla\chi/(2\pi)$.

\emph{Step 5. Realization of an arbitrary limit.}
Let $W\in L^2_{\mathrm{loc}}(D;\R^2)$ have distributional divergence
zero. Take $B_{R_j}\uparrow D$. On a slightly larger disk compactly
contained in $D$, mollify the curl-free field $2\pi JW$ at a scale
small enough that the $L^2(B_{R_j})$ error is at most $1/j$.
The mollification is curl-free there. Integrate along radial segments
to obtain a smooth potential and multiply by a cutoff supported in
the larger disk and equal to one near $\overline B_{R_j}$. This gives
real $\chi_j\in C_c^\infty(D)$ with
$\|\nabla\chi_j-2\pi JW\|_{L^2(B_{R_j})}\le1/j$. For each fixed
$j$, Steps~2--4 give both trials. Choose $\delta_j\downarrow0$ so
that for $0<\delta\le\delta_j$ their respective energy excesses
divided by $1-\Omega$ and the $L^2(B_{R_j})$ errors relative to
$V-J\nabla\chi_j/(2\pi)$ are all below $1/j$. Require also the fit
and density errors in Step~4 to be below $1/j$ on the same disk,
using a larger disk for the incident faces. Use $\chi_j$ when
$\delta_{j+1}<\delta\le\delta_j$. This gives the required strong
local convergence to $V+W$ without any bound uniform in $j$ on the
derivatives of the phases.
\end{proof}

\begin{proof}[Proof of Corollary~\ref{co:sharp-displacement}]
Subtracting the boundary value of $-\log\rhotf/(4\pi)$ on
$\partial B_R$ gives a potential in $H^1_0(B_R)$ with gradient $V$.
Testing $\op{div}(H-V)=0$ by this potential, by density, gives
$\int_{B_R}V\cdot(H-V)\dd x=0$, proving~\eqref{eq:orthogonal-defect}.

For strong convergence let $U_\delta$ be the union of the cells
$C_\ell$ with $\delta\zeta_\ell\in B_R$. By~\eqref{eq:node-cells},
$U_\delta$ differs from $B_R$ only in a strip of width $O_R(\delta)$.
Since $H_\delta^0\to H$ strongly in $L^2$ on a slightly larger disk
by~\eqref{eq:node-interpolation}, we obtain
\begin{equation}\label{eq:sharp-trial}
 \sum_{\delta\zeta_\ell\in B_R}|\zeta_\ell-a_\ell|^2
 \byeq{eq:node-cells}{=}
 (1+o(1))\int_{U_\delta}|H_\delta^0|^2\dd x
 \longrightarrow\int_{B_R}|H|^2\dd x .
\end{equation}
Taking $\chi=0$ in~\eqref{eq:phase-shift} and using the admissible
fit $a_\ell=\ell+z_0$ gives $H_\delta\to V$ locally uniformly. The same
cell argument applies to the physical zeros by Step~4 above.
For $R=\eta\sqrt s$ the integral of $|V|^2$ is the right side
of~\eqref{eq:positionlower} by~\eqref{eq:radial-integral-D}.
\end{proof}

\begin{remark}[Loss of compactness at first order]\label{rem:noncompact}
Even after optimizing the rigid fit, the energy condition alone gives
no local $L^2$ bound on $H_\delta$. Fix $B_R\Subset D$ and a nonzero
real $\chi\in C_c^\infty(B_R)$. Use the phases $j\chi$ and take
$\delta_j\downarrow0$ as in Step~5. On $B_R$ the resulting fields
are within $o(1)$ in $L^2$ of $V-jJ\nabla\chi/(2\pi)$. Their distance
from the space of affine fields tends to infinity since $J\nabla\chi$
is nonzero and compactly supported. Replacing the sites by
$Oa_\ell+c$, with $O\in SO(2)$, replaces the interpolant by
\begin{equation}\label{eq:change-of-fit}
 O H_\delta(x)+\delta^{-2}(I-O)x-\delta^{-1}c .
\end{equation}
This preserves the distance from affine fields. The choice of
compatible labels makes no further difference, since the labels
of a single oriented face determine all the others.

Even bounded sequences can fail to be strongly precompact. Use instead
$\chi_j(x)=j^{-1}\chi(x)\sin(jx_1)$. The additional displacement is
$-\chi(x)\cos(jx_1)Je_1/(2\pi)+o(1)$ in $L^2(B_R)$, where $e_1=(1,0)$.
It converges weakly to zero but its squared norm tends to
$\|\chi\|_2^2/(8\pi^2)$ by the Riemann--Lebesgue lemma. A strongly
convergent refit would have a bounded affine term
in~\eqref{eq:change-of-fit}. Passing to a subsequence, both the rotation
and the affine term would converge, forcing strong convergence in
the original fit.
\end{remark}

\appendix

\section{Fourier rigidity for one entire field}\label{sec:nonlinear}

To recover the directions of the Fourier frequencies we apply
\eqref{eq:rotated-measure} to two opposite translates of the same field.
The resulting symmetry in the relative variable turns the integer-circle
condition into a shear. Using both signs of the shear will force every pair
of frequencies to span an integer area. We begin with the passage from a
support condition to the multiplier equation.

\begin{proof}[Proof of Lemma~\ref{lem:circles}]
Fix $\varphi\in C_c^\infty(\R^2)$. Only finitely many of the circles meet its
support. Cut off $M\varphi$ within distance $2\sigma$ of these circles and the
origin, retaining it within distance $\sigma$. Call the result $h_\sigma$. We
may take the neighborhoods disjoint and the cutoff derivatives of order $j\le2$
bounded by $C_j\sigma^{-j}$. On the annuli, of total area $O(\sigma)$, we have
$M=O(\sigma)$ by~\eqref{eq:slack}, and at zero $M=O(|k|^2)$. Thus
$\|h_\sigma\|_2=O(\sigma^{3/2})$ and $\|\Delta h_\sigma\|_2=O(\sigma^{-1/2})$.
By Cauchy--Schwarz on $B_{\sigma^{-1}}$ and with weight $|z|^{-2}$ on its
complement, Plancherel's theorem in the convention~\eqref{eq:fourier} gives
\begin{equation}\label{eq:kernel-L1}
 \|\check h_\sigma\|_1
 \le C\bigl(\sigma^{-1}\|h_\sigma\|_2+
             \sigma\|\Delta h_\sigma\|_2\bigr)=O(\sigma^{1/2}).
\end{equation}
Since $M\varphi-h_\sigma$ vanishes near $\supp\widehat v$, the pairing of
$M\varphi$ with $\widehat v$ is bounded in modulus by $\|v\|_\infty\|\check
h_\sigma\|_1$. Letting $\sigma\downarrow0$ proves the assertion.
\end{proof}

Boundedness is essential here. For instance, the density of $z\utri(z)$ has
Fourier transform $-(4\pi^2)^{-1}\Delta\widehat q_\triangle$.
By~\eqref{eq:thetafourier} and~\eqref{eq:slack} its support lies in the
prescribed set, but $M\Delta\delta_0=(\Delta M)(0)\delta_0\ne0$.

\subsection{From magnetic translations to the shear}\label{sec:rel-shear}

For the forward implication of Theorem~\ref{th:deterministic}, assume $M\widehat
q=0$. We first show that $q$ is bounded. Choose $K_1=|\check\chi_b|^2$ with
$\chi_b$ a nonzero nonnegative smooth bump supported so close to zero that
$M(k)/|k|^2$ extends smoothly without zeros near $\supp\widehat K_1$, as allowed
by~\eqref{eq:slack}. Then $\Delta(q*K_1)=0$. This nonnegative harmonic function
is constant, say $A_1$. Choose $r,c>0$ with $K_1\ge c$ on $B_r$. Apply the
mean-value inequality to the holomorphic factor of $\tau_z U$ in~\eqref{eq:lll}.
By~\eqref{eq:recenter},
\begin{equation}\label{eq:plane-bounded}
 q(z)\le \frac{e^{\pi r^2}}{\pi r^2}\int_{B_r(z)}q
 \le \frac{e^{\pi r^2} A_1}{c\pi r^2}.
\end{equation}

For polynomially bounded entire lowest-level fields $U,V$ define
\begin{equation}\label{eq:ambiguity-density}
 A_{U,V}=G^{-1/2}\widehat{U\overline V}
\end{equation}
first on compactly supported tests. We need to know that $A_{U,V}$ is
tempered. Approximate $U$ by $P(\mathbf1_{B_R}U)$ and similarly for $V$.
The Gaussian reproduces polynomially bounded fields by angular averaging
in a centered gauge. The approximants thus converge locally uniformly
and have a common polynomial bound by~\eqref{eq:projection-bound}.

On each window $j+B_2$, $j\in\Z^2$, identity~\eqref{eq:complex-shift}
expresses $A_{U,V}(j+k)$ as $G(k)^{-1/2}\widehat B_j(k)$.
It passes to the limit there since the translated products converge
in $\mathcal S'$ for each fixed $j$. More precisely, for the approximants
and their limits, $|B_j(z)|\le C(1+|j|+|z|)^m$ for some fixed $m$.
Testing against the Fourier transform of $G^{-1/2}\varphi$, with
$\varphi\in C_c^\infty(B_2)$, bounds the pairing by
$C(1+|j|)^m\|\varphi\|_{C^{m+4}}$ after increasing $m$ to an integer.
A smooth partition into these windows and rapid decay of Schwartz tests
give convergence of the $A_{U,V}$ in $\mathcal S'$. The tensor products
converge there as well, by the same bounds on pairs of windows and density
of finite sums of tensor tests.

Write $A_0=A_{U,U}$ for the field under consideration. By radiality of
$M$ and local division in~\eqref{eq:ambiguity-density}, for
$\alpha=2\Imt=\sqrt3$ we have
\begin{equation}\label{eq:ambiguity-phase}
 e^{i\pi\alpha |v|^2}A_0(v)=A_0(v),\qquad
 \Sigma:=\supp A_0=\supp\widehat q\subset\{v:(\Imt)|v|^2\in\Z\}.
\end{equation}

\begin{lemma}[Area constraint on pairs of frequencies]\label{lem:shear}
The set $\Sigma\times\Sigma$ is invariant in both directions under
\begin{equation}\label{eq:shear}
 (v,w)\longmapsto(v-\alpha J(v+w),\,w+\alpha J(v+w)).
\end{equation}
Consequently $\det(v,w)\in\Z$ and $\sqrt3\,v\cdot w\in\Z$
for all $v,w\in\Sigma$.
\end{lemma}

\begin{figure}[t]
 \centering
 \includegraphics{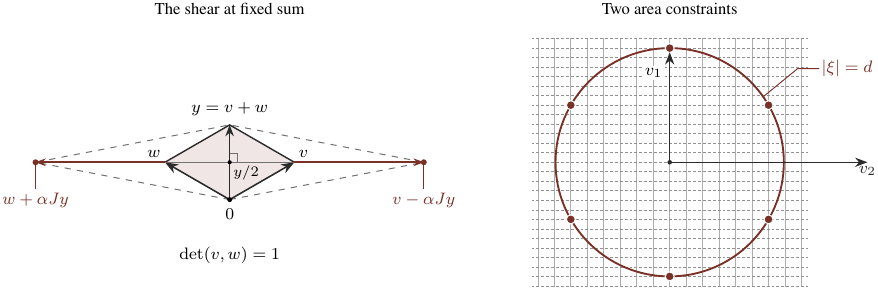}
 \caption{The shear~\eqref{eq:shear} for $v=d(\sqrt3/2,1/2)$ and
 $w=d(-\sqrt3/2,1/2)$. Left, the midpoint stays fixed as the endpoints
 move perpendicular to $y$. The two integers in~\eqref{eq:integral-area}
 are $7$ and $1$, and the shaded parallelogram has area one.
 Right, take $v_1=v+w$ and $v_2=v-w$. The vertical lines give
 $6\det(\xi,v_1)\in\Z$ and the horizontal lines give $6\det(\xi,v_2)\in\Z$.
 In this example only six grid points lie on the first circle.}
 \label{fig:area}
\end{figure}

\begin{proof}
The shear fixes $y=v+w$ and translates the relative variable $x=(v-w)/2$
by $-\alpha Jy$ (Figure~\ref{fig:area}). In these coordinates set
\begin{equation}\label{eq:direct-pairs}
 D(y,x)=A_0(y/2+x)A_0(y/2-x).
\end{equation}
\emph{Step 1. The relative Fourier identity.} This is a tensor product in invertible linear coordinates. We claim
\begin{equation}\label{eq:relative-fourier}
                   (\F_x D)(y,\xi)=D(y,J\xi).
\end{equation}
Indeed for $U\in \ker L$, take the two fields $\tau_{-Jy/4}U,\tau_{Jy/4}U$
in~\eqref{eq:rotated-measure}. By~\eqref{eq:complex-shift},
$A_{\tau_{-Jy/4}U,\tau_{Jy/4}U}(x)=A_0(x+y/2)$, so $T(x)=D(y,x)$. These functions
are bounded uniformly in $y$ by~\eqref{eq:plane-wave}. Integrating in
$y$ against Schwartz tests and passing to the approximants above proves
\eqref{eq:relative-fourier} jointly in $\mathcal S'(\R^4)$.

\emph{Step 2. From the phase to the shear.}
Apply the phase in~\eqref{eq:ambiguity-phase} to the first factor
in~\eqref{eq:direct-pairs} and the inverse phase to the second. Since
$|y/2+x|^2-|y/2-x|^2=2y\cdot x$, we have $D=e^{2\pi i\alpha y\cdot x}D$.
Fourier transformation in $x$
turns this modulation into a translation,
\begin{equation}\label{eq:direct-shear}
 D(y,J\xi)\byeq{eq:relative-fourier}{=}(\mathcal F_xD)(y,\xi)
 =(\mathcal F_xD)(y,\xi-\alpha y)
 \byeq{eq:relative-fourier}{=}D(y,J\xi-\alpha Jy).
\end{equation}
Setting $x=J\xi$ yields $D(y,x)=D(y,x-\alpha Jy)$.
The shear and its inverse therefore preserve $\supp(A_0\otimes A_0)
=\Sigma\times\Sigma$. Put $\nu(v)=(\Imt)|v|^2$, $b=\sqrt3\,v\cdot w$
and $a=\det(v,w)$. For $v,w\in\Sigma$ both values
\begin{equation}\label{eq:integral-area}
 \nu(v\pm\alpha Jy)=4\nu(v)+3\nu(w)+3b\mp3a
\end{equation}
are integers. Thus $6a,6b\in\Z$. The area identity gives
\[
 (6b)^2+3(6a)^2=144\,\nu(v)\nu(w).
\]
Reduction modulo three first gives $3\mid6b$, then $3\mid6a$.
Dividing by nine, we see that $2a,2b$ are integers of the same parity.
If both were odd the left side after division would be four modulo eight,
whereas the right side is divisible by sixteen. Hence $a,b\in\Z$.
\end{proof}

\subsection{Recovering the primitive cell}

\begin{proof}[Proof of Theorem~\ref{th:deterministic}]
\emph{Step 1. The period lattice.}
If $\Sigma\subset\{0\}$, then $q$ is a polynomial and hence constant
by~\eqref{eq:plane-bounded}, contradicting~\eqref{eq:zeros} since $U\ne0$.
Choose $0\ne v_1\in\Sigma$. Shearing $(v_1,v_1)$ produces
$v_2=v_1-2\alpha Jv_1\in\Sigma$ independent of $v_1$.
By Lemma~\ref{lem:shear}, the invertible map
$v\mapsto(\det(v,v_1),\det(v,v_2))$ embeds
$\Gamma_f=\Span_\Z\Sigma$ into $\Z^2$. Thus $\Gamma_f$ is a lattice
of positive integer covolume, by the same determinant identity on a basis.

Each isolated frequency carries only a scalar atom. Indeed, after smooth
localization at that frequency the inverse transform is a polynomial times
an exponential, and is bounded by~\eqref{eq:plane-bounded}. Hence $q$
has period lattice $\Gamma=\Gamma_f^*$. Integrating~\eqref{eq:zeros}
on this torus gives
\begin{equation}\label{eq:period}
 \text{total zero multiplicity per cell}
 =\covol(\Gamma)=1/\covol(\Gamma_f).
\end{equation}
As both covolumes are positive integers, they equal one.

\emph{Step 2. The shape of the cell.}
The form $\sqrt3\,v\cdot w$ is integral on $\Gamma_f$ by
Lemma~\ref{lem:shear}, and even on the diagonal since it is even
on the generators. Its determinant is $3\covol(\Gamma_f)^2=3$.
Extend a shortest nonzero vector to a basis and reduce the second vector
modulo the first. The Gram entries satisfy $g_{22}\ge g_{11}$ and
$|g_{12}|\le g_{11}/2$, so
\begin{equation}\label{eq:reduced-form}
 3=g_{11}g_{22}-g_{12}^2\ge 3g_{11}^2/4.
\end{equation}
Evenness gives $g_{11}=2$, and then $g_{22}=2$ and $|g_{12}|=1$.
Both $\Gamma_f$ and its dual are equilateral triangular of area one.

\emph{Step 3. Identification.}
Step~1 gives one simple zero per cell. Rotate and magnetically translate $\utri$
to match this zero set, using \eqref{eq:geometry} and~\eqref{eq:zeros}. The
quotient of the holomorphic factors extends to an entire function of periodic
modulus. It is bounded on a period cell, hence constant by Liouville's theorem.
Conversely, for $\Phi\in\T$, the transform of $|c\Phi|^2$ consists of atoms on a
rotation of $\ltri^*$ by~\eqref{eq:orbitdefinition} and~\eqref{eq:thetafourier}.
Equations~\eqref{eq:geometry} and~\eqref{eq:slack} show that $M$ annihilates
each atom.
\end{proof}

\section{The four infinitesimal symmetries}\label{sec:linear}

A real amplitude variation $v=c\Phi_*$ contributes $2c\delta_0$ near the origin
in $\widehat{\dot q}$ by~\eqref{eq:thetafourier}. Lemma~\ref{lem:tangentflat}
excludes this freedom. To identify the remaining variations, we separate the two
terms of $\dot q$ by translating one factor in~\eqref{eq:plane-wave}.
Their Fourier transforms are then determined by four real coefficients at the
origin. We use the resulting independence of the four symmetry directions to
prove Lemma~\ref{lem:orbit}.

\begin{proof}[Proof of Lemma~\ref{lem:tangentflat}]
\emph{Step 1. Translation of the two terms.}
Set $\mathcal K=A_{\Phi_*,v}$ and
$\mathcal K^\#(\xi)=\overline{\mathcal K(-\xi)}=A_{v,\Phi_*}$
as in~\eqref{eq:ambiguity-density}. Then
$\widehat{\dot q}=G^{1/2}(\mathcal K+\mathcal K^\#)$, so
\begin{equation}\label{eq:linear-constraints}
 M(\mathcal K+\mathcal K^\#)=0,\qquad
 \mathcal K^\#=-\mathcal K\quad\text{near }0 .
\end{equation}
By~\eqref{eq:plane-wave} and~\eqref{eq:weylcomp},
\begin{equation}\label{eq:oneslot}
 A_{\tau_b U,V}(\xi)=e^{i\pi \xi\cdot b}A_{U,V}(\xi+Jb).
\end{equation}
The approximation after~\eqref{eq:ambiguity-density} extends this identity
to polynomially bounded fields. Let $\Gamma$ be $J$ times the period
lattice of $|\Phi_*|^2$. For $\ell=Jb\in\Gamma$, equality of moduli
gives $\tau_b\Phi_*=\omega_b\Phi_*$ with $|\omega_b|=1$ and
$\omega_{-b}=\overline{\omega_b}$. Since $\det(\xi,\ell)=\xi\cdot b$,
\begin{equation}\label{eq:twophases}
 \begin{aligned}
 \mathcal K(\xi+\ell)&=\omega_b e^{-i\pi\det(\xi,\ell)}\mathcal K(\xi),\\
 \mathcal K^\#(\xi+\ell)&=\omega_b e^{i\pi\det(\xi,\ell)}\mathcal K^\#(\xi).
 \end{aligned}
\end{equation}

\emph{Step 2. Two frequencies inside the first circle.}
Both supports are $\Gamma$-periodic. Translate an off-lattice point
$\xi$ into the Voronoi cell of zero, so $0<|\xi|\le d/\sqrt3$.
Choose a shortest vector $\ell$ making an angle in $(0,\pi/3]$ with
$\xi$, using an adjacent direction in case of alignment. Then
\[
 0<|\xi-\ell|^2\le d^2+|\xi|^2-d|\xi|<d^2,\qquad
 0<|\det(\xi,\ell)|\le d^2/\sqrt3=2/3 .
\]
Thus $M$ is nonzero near both $\xi$ and $\xi-\ell$. By
\eqref{eq:linear-constraints} and~\eqref{eq:twophases}, near $\xi$
we have $\mathcal K+\mathcal K^\#=0$ and
$e^{2\pi i\det(\cdot,\ell)}\mathcal K+\mathcal K^\#=0$.
The phases differ there, so both distributions vanish locally.
This proves $\supp\mathcal K\cup\supp\mathcal K^\#\subset\Gamma$.

\emph{Step 3. The distribution at the origin.}
For each $0\ne\ell\in\Gamma$,~\eqref{eq:linear-constraints}
and~\eqref{eq:twophases} give
\begin{equation}\label{eq:local-product}
 M(\xi+\ell)\sin(\pi\det(\xi,\ell))\,\mathcal K=0\qquad\text{near }0.
\end{equation}
Since $(\Imt)|\ell|^2\in\Z$, the two factors are, by~\eqref{eq:slack}, smooth
nonvanishing multiples of $2\xi\cdot\ell+|\xi|^2$ and $\det(\xi,\ell)$,
respectively. Dividing and adding the equations for $\ell$ and $-\ell$ gives
\begin{equation}\label{eq:quadratic-jets}
 (\xi\cdot\ell)\det(\xi,\ell)\,\mathcal K=0\qquad\text{near }0.
\end{equation}
In orthonormal coordinates take $\ell=d(1,0)$ and $\ell=d(1/2,\sqrt3/2)$. The
quadratics in~\eqref{eq:quadratic-jets}, divided by $d^2$, are $-\xi_1\xi_2$ and
$\bigl(\sqrt3(\xi_1^2-\xi_2^2)+2\xi_1\xi_2\bigr)/4$. Thus $\xi_1\xi_2$ and
$\xi_1^2-\xi_2^2$ annihilate $\mathcal K$ locally. So does every cubic monomial,
since, for example, $\xi_1^3=\xi_1(\xi_1^2-\xi_2^2)+\xi_2(\xi_1\xi_2)$. By
Step~2, locally $\mathcal K$ is supported at zero. Taylor's formula with
integral remainder now shows that it kills every test vanishing through order
two there. The two quadratic relations remove the mixed derivative and equate
the diagonal coefficients, giving
\begin{equation}\label{eq:fourjets}
 \mathcal K=c_0'\delta_0+c_1'\partial_1\delta_0+
             c_2'\partial_2\delta_0+c_3'\Delta\delta_0
 \qquad\text{near }0.
\end{equation}
Reflection multiplies a derivative of order $j$ by $(-1)^j$.
By~\eqref{eq:linear-constraints} the even coefficients in~\eqref{eq:fourjets}
are purely imaginary and the odd ones real. These four real parameters determine
$\mathcal K$ on all of $\Gamma$ by~\eqref{eq:twophases}.
By~\eqref{eq:ambiguity-density}, $\mathcal K$ determines
$\Phi_*\bar v$, hence $v$ by continuity across the isolated zeros.
The admissible space therefore has real dimension at most four.

\emph{Step 4. Realizing the four directions.}
Write $R_\omega$ for rotation through $\omega$ and, for
$p=(\theta,b,\omega)\in\R\times\R^2\times\R$, put
\begin{equation}\label{eq:local-action}
 T_p\Phi=e^{i\theta}\tau_b[\Phi(R_{-\omega}\cdot)].
\end{equation}
For $\Phi\in\T$ the fields $\tau_z\Phi$ are uniformly bounded. Cauchy's estimate
for their holomorphic factors on $B_1$ gives, by \eqref{eq:lll}
and~\eqref{eq:recenter},
\begin{equation}\label{eq:orbit-gradient}
 |\nabla\Phi(z)-i\pi Jz\,\Phi(z)|=|\nabla(\tau_z\Phi)(0)|\byeq{eq:centered-cauchy}{\le} C.
\end{equation}
In~\eqref{eq:local-action} the translation derivatives thus grow at most
linearly and the rotation derivative at most quadratically. In particular
\begin{equation}\label{eq:action-growth}
 \sup_{\Phi\in\T,\ |p|\le1}\|D_p(T_p\Phi)(z)\|\byeq{eq:orbit-gradient}{\le} C(1+|z|)^2.
\end{equation}
The derivatives at $p=0$ remain in~\eqref{eq:lll} by local smooth
differentiation. By~\eqref{eq:thetafourier} the Fourier transform of
$|T_p\Phi_*|^2$ has a fixed unit atom at zero, with all other frequencies on
zeros of $M$ at distance at least $d$ from zero. Differentiation against
Schwartz tests, justified by~\eqref{eq:action-growth}, gives both conditions of
the lemma.

At any zero $\zeta$ of $\Phi_*$ the derivative of~\eqref{eq:local-action} at
zero in direction $(\theta,b,\omega)$ equals $D\Phi_*(\zeta)(b-\omega J\zeta)$.
The zeros are simple by~\eqref{eq:zeros} and the unit cell area. Thus a
vanishing variation forces $b-\omega J\zeta=0$ at two distinct zeros, so $b=0$
and $\omega=0$. Then $i\theta\Phi_*=0$ forces $\theta=0$. These four independent
directions exhaust the space by Step~3.
\end{proof}

\begin{proof}[Proof of Lemma~\ref{lem:orbit}]
Write $\|\cdot\|_B=\|\cdot\|_{C^0(\overline B_1)}$. By Step~4 of the proof of
Lemma~\ref{lem:tangentflat} and holomorphic continuation, the differential at
$p=0$ of $p\mapsto T_p\Phi|_{\overline B_1}$ is injective for every $\Phi\in\T$.
Its norm on unit directions has a positive minimum by compactness of $\T$ in
$C^\infty_{\mathrm{loc}}$. Uniform Taylor expansion in~\eqref{eq:local-action}
and integration of~\eqref{eq:action-growth} thus give, for $|p|<r$ with $r>0$
fixed sufficiently small,
\begin{equation}\label{eq:orbit-local}
 \|T_p\Phi-\Phi\|_B\ge c|p|,\qquad
 |T_p\Phi(z)-\Phi(z)|\byeq{eq:action-growth}{\le} C(1+|z|)^2|p|.
\end{equation}

Every pair sufficiently close in $\|\cdot\|_B$ has this form. Indeed, the
transformations~\eqref{eq:local-action} form a group by \eqref{eq:weylcomp} and
rotation covariance. If the assertion failed, take pairs $g_j\utri,h_j\utri$
whose disk distance tends to zero and which admit no relative transformation
with $|p|<r$. By compactness of the parameter representatives
in~\eqref{eq:orbitdefinition}, pass to $g_j\to g$ and $h_j\to h$. Holomorphic
continuation gives $g\utri=h\utri$. But $h_jh^{-1}gg_j^{-1}$ sends the first
field to the second and tends to the identity, a contradiction. Combining the
bounds in~\eqref{eq:orbit-local} gives~\eqref{eq:orbit} for close pairs. The
uniform bound on $\T$ handles all other pairs.
\end{proof}

\section{The projected triangular trial}\label{sec:trial}

For the trial of Proposition~\ref{pr:trial} the derivative of
$\sqrt a$ is singular at the edge. We expand only at points at least
one cell unit inside the cloud. The distance to the edge controls both
the Taylor remainder and the error in replacing periodic factors by
their cell averages. This treats $\chi=0$ and the phases in
Section~\ref{sec:attainable} in one calculation.

\subsection{Expansion in the interior and estimates at the edge}\label{sec:trial-edge}

Write $R_\Omega$ for the radius of $\{a>0\}$ in cell coordinates.
Set
\begin{equation}\label{eq:trial-profile}
 r=R_\Omega-|z|,\qquad f(z)=\sqrt{a(z)}e^{i\chi(\delta z)},\qquad
 p'=P(f\utri)=p'_\chi.
\end{equation}
All constants in this appendix may depend on the fixed phase $\chi$.
Since $R_\Omega\asymp\delta^{-1}$, the quadratic formula~\eqref{eq:a}
gives for $r\ge1$ and every $j\ge0$
\begin{equation}\label{eq:trial-derivatives}
 a\asymp\delta r,\qquad |\nabla^ja|\le C_j a r^{-j},\qquad
 |\nabla^jf|\le C_j\sqrt a\,r^{-j}.
\end{equation}
Indeed the first two derivatives of $a$ are $O(\delta)$ and
$O(\delta^2)$, and $\delta r$ is bounded. On the whole plane
$a(z+t)\le C\delta(r+|t|)_+$. Thus for $r\le 2$ the Gaussian in
\eqref{eq:projection-bound} gives, with $r_-=\max\{-r,0\}$,
\begin{equation}\label{eq:trial-strip}
 |p'(z)|^2\le C\int e^{-\pi|t|^2/2}a(z+t)\dd t
 \le C\delta e^{-c r_-^2}.
\end{equation}
Here and below $c>0$ may decrease. Since
$\vout\le C(\delta r_-+\delta^2r_-^2)$ and the level circles have
length $O(\delta^{-1}+r_-)$, the exterior potential energy is $O(\delta)$.
The part of $D_a(p')$ in $r\le2$ has the same bound in absolute value.

For $r\ge1$ use the moments of the projection kernel
\begin{equation}\label{eq:K}
 K_t(z)=P(z,z+t)\utri(z+t),\qquad
 T_j(z)=\frac1{j!}\int K_t(z)(t\cdot\nabla)^jf(z)\dd t .
\end{equation}
By reproduction $T_0=f\utri$. Taylor expansion gives
\begin{equation}\label{eq:trial-expansion}
 p'=\sum_{j=0}^3 T_j+O(\sqrt a\,r^{-4}),\qquad
 |T_j|\le C\sqrt a\,r^{-j}.
\end{equation}
Use~\eqref{eq:trial-derivatives} on $|t|\le r/2$ (the same derivative
bounds hold for $r\ge1/2$). On the complement, the Gaussian bounds
the Taylor terms and $\sqrt{\delta(r+|t|)}$ with an exponentially
small tail. For each fixed $t$ the kernel $K_t$ has the magnetic
periods of $\utri$, so its moments do also.

In the expansion of $|p'|^4-2\bt a|p'|^2+\bt a^2$ each term of total
degree $j\le3$ is a periodic factor times a coefficient $b_j$ with
\begin{equation}\label{eq:coefficient}
                 |\nabla^k b_j|\le C_k a^2 r^{-j-k}.
\end{equation}
The remaining terms are $O(a^2r^{-4})$. Suppose a periodic factor $h$
has zero mean. After multiplying $b_j$ by a smooth cutoff $\eta(r)$
which vanishes for $r\le1$ and equals one for $r\ge2$, integrate by
parts $4-j$ times on its nonzero Fourier modes. Since $h$ is smooth,
the resulting series converges absolutely. The cutoff derivatives
are confined to $1\le r\le2$, so
\begin{equation}\label{eq:trial-average}
 \left|\int\eta(r)b_j h\right|
 \le C_h\int_{r\ge1} a^2 r^{-4}\dd z
 \le C_h\delta\int_1^\infty r^{-2}\dd r .
\end{equation}
The same integral bounds the remainder. It remains to check the
cell means at each degree.

\subsection{Cancellation on a triangular cell}

\emph{Moments of the projection.} Write $\utri=e^{-\pi|z|^2/2}F_\triangle$ as
in~\eqref{eq:lll} and set
\begin{equation}\label{eq:Dfield}
 D_\triangle=e^{-\pi|z|^2/2}\bigl(F_\triangle'/\pi-\bar z F_\triangle\bigr).
\end{equation}
For $t=t_1+it_2$, the kernel~\eqref{eq:LL} and the definition~\eqref{eq:Dfield}
give
\begin{equation}\label{eq:Ktaylor}
 e^{\pi|t|^2}K_t(z)=e^{-\pi|z|^2/2-\pi\bar z t}F_\triangle(z+t)
 =\utri(z)+\pi t D_\triangle(z)+O(|t|^2).
\end{equation}
The middle expression is entire in $t$. Angular integration on $|t|=r$ selects
its constant term, and multiplication by $\bar t$ before averaging selects $r^2$
times its linear coefficient. Since $\int_{\R^2}|t|^2e^{-\pi|t|^2}\dd t=1/\pi$,
we obtain from~\eqref{eq:Ktaylor}
\begin{equation}\label{eq:Kmoments}
 \int_{\R^2}|t|^2K_t\dd t=\utri/\pi,\qquad
 J_1:=\int_{\R^2}t_1K_t\dd t=\tfrac12D_\triangle,\qquad
 J_2:=\int_{\R^2}t_2K_t\dd t=\tfrac i2D_\triangle.
\end{equation}
By~\eqref{eq:LL} and~\eqref{eq:recenter}, $K_t$ acquires the same phase as
$\utri$ under a lattice translation. Hence $\overline{\utri}K_t$,
$\overline{\utri}D_\triangle$ and $|D_\triangle|^2$ are periodic.

For the next two terms write $\partial_+=\partial_1+i\partial_2$,
$M_{ij}=\int t_it_jK_t\dd t$. Then
\begin{equation}\label{eq:trial-two}
 T_1=\tfrac12(\partial_+f)D_\triangle,\qquad
 T_2=\tfrac12\sum_{i,j}(\partial_{ij}f)M_{ij}.
\end{equation}

\begin{proof}[Proof of Proposition~\ref{pr:trial}]
\emph{Cell averages.}
At degree zero the mean vanishes since
\begin{equation}\label{eq:trial-zero}
             \av{q_\triangle^2-2\bt q_\triangle+\bt}=0 .
\end{equation}
Center $\utri$ at its zero $z_0$ by magnetic translation.
Under rotation through $\pi/3$ the centered field changes by a
constant phase, by the symmetry after~\eqref{eq:zeros} and division
of the entire factors. The centered kernel $K_t(z)$ changes by the
same phase under simultaneous rotation of $z$ and $t$. These phases
cancel in the products in the density. In particular inversion gives
a factor $(-1)^j$ on every periodic product of total moment degree $j$,
so degrees one and three have zero mean.

At degree two put $B=q_\triangle-\bt$. Expanding the quartic term
and using $|f|^2=a$ gives
\begin{equation}\label{eq:trial-quadratic}
 4aB\Ree(\bar f\,\overline{\utri}T_2)
 +2a(2q_\triangle-\bt)|T_1|^2
 +2\Ree\big((\bar f\,\overline{\utri}T_1)^2\big).
\end{equation}
Each cell mean is taken with the slow coefficients fixed. The
symmetric matrix $\av{B\overline{\utri}M_{ij}}$ is scalar by rotation
and has trace $\av{Bq_\triangle}/\pi$ by~\eqref{eq:Kmoments}. Thus
\begin{equation}\label{eq:trial-second}
 \av{B\overline{\utri}M_{ij}}
       =\frac{\delta_{ij}}{2\pi}\av{Bq_\triangle}=0 .
\end{equation}
Also
\begin{equation}\label{eq:trial-first}
 \overline{\utri}D_\triangle=\int\bar t\,\overline{\utri}K_t\dd t
\end{equation}
acquires a factor $e^{-i\pi/3}$, whence
\begin{equation}\label{eq:trial-rotation}
                   \av{(\overline{\utri}D_\triangle)^2}=0 .
\end{equation}
These two cancellations dispose of the first and last terms of
\eqref{eq:trial-quadratic}. For the middle term use the following
Laplacian identities.
By~\eqref{eq:Dfield}, $\partial_z q_\triangle=\pi\overline{\utri}D_\triangle$.
Differentiating in $\bar z$ and using $|\nabla
q_\triangle|^2=4\pi^2q_\triangle|D_\triangle|^2$ in the product rule gives
\begin{align}
 \Delta q_\triangle&=4\pi^2|D_\triangle|^2-4\pi q_\triangle,\label{eq:lapq}\\
 \Delta(q_\triangle^2)&=16\pi^2q_\triangle|D_\triangle|^2-8\pi q_\triangle^2.\label{eq:lapq2}
\end{align}
Averaging~\eqref{eq:lapq}--\eqref{eq:lapq2} over the torus and
using~\eqref{eq:thetafourier}, we obtain
\begin{equation}\label{eq:cancel}
 \av{|D_\triangle|^2}=\frac1\pi,\qquad
 \av{q_\triangle|D_\triangle|^2}=\frac{\bt}{2\pi},\qquad
 \av{(2q_\triangle-\bt)|D_\triangle|^2}=0.
\end{equation}
Thus all periodic factors in~\eqref{eq:trial-quadratic} have
zero mean after grouping as in~\eqref{eq:trial-two}. The strip bound
\eqref{eq:trial-strip} and averaging estimate~\eqref{eq:trial-average}
now yield
\begin{equation}\label{eq:trial-unnormalized}
             D_a(p')=O(\delta),\qquad \int\vout|p'|^2=O(\delta).
\end{equation}

\emph{Mass restoration.}
For $a^{m-1}|p'|^2$, $m=1,2$, the term of degree zero is
$a^mq_\triangle$ and that of degree one has zero cell mean by
inversion. Integrate the oscillatory parts of these two terms
$2-j$ times as in~\eqref{eq:trial-average}. Together with the
terms of higher degree and the strip this costs at most
\[
 C\delta^{m-1}\left(1+\int_1^{R_\Omega}r^{m-2}\dd r\right).
\]
Indeed, the interior bound is $C\int_{r\ge1}a^m r^{-2}\dd z$ and
the strip bound follows from~\eqref{eq:trial-strip}. Hence
\begin{align}
 \|p'\|_2^2&=N+O(1+|\log\delta|),\qquad
 c_\chi^2=N/\|p'\|_2^2=1+O(\delta^2(1+|\log\delta|)),
 \label{eq:trial-normalization}\\
 \int a|p'|^2&=\int a^2+O(1).
 \label{eq:trial-cross}
\end{align}
By~\eqref{eq:trial-unnormalized} and~\eqref{eq:trial-cross},
$\int(|p'|^4-\bt a|p'|^2)=O(1)$ and $\int|p'|^4=O(N)$.
Writing $h=c_\chi^2-1$, we conclude that
\begin{equation}\label{eq:mass}
 D_a(c_\chi p')-D_a(p')
 =2h\int(|p'|^4-\bt a|p'|^2)+h^2\int|p'|^4
 =O(\delta^2(1+|\log\delta|)^2).
\end{equation}
Together with~\eqref{eq:trial-unnormalized} this proves the
proposition for every fixed $\chi$.
\end{proof}

\section{The external Gaussian input}\label{sec:gaussinput}
The minorant in Proposition~\ref{prop:gaussian} is used only through
Corollary~\ref{co:weight}. In particular, the proof of Lemma~\ref{le:shell}
needs a quadratic lower bound at \emph{every} contact, including those which
carry no triangular Fourier mode. We record how this bound follows from the
September~23 construction.

\emph{From normalized differences to the Fourier weight.} Use the Gaussian
parameter $\alpha=1$ in~\cite[Theorem~2.1, Proposition~4.1 and
Lemma~6.2]{gauss}. Write $F_1=T_\varkappa-H_1$ and $F_2=H_2$ in the notation of
that paper. Both functions and their first derivatives vanish at the positive
nodes~\eqref{eq:nodes}. For $\nu\ge 1/2$, choose a nearest positive node
$m\in\mathcal I$. At $\nu=89.5$ choose $m=91$ so that the interval between $\nu$ and $m$ stays in the tail. The estimates in the proof of~\cite[Lemma~5.2, p.~29]{gauss}
and in~\cite[Lemmas~5.3--5.4, pp.~30--32]{gauss} give, for $i=1,2$,
\begin{equation}\label{eq:normalized-slacks}
 F_i(\nu)\ge
 \begin{cases}
  0.000888, & 0\le \nu\le 1/2,\\
  0.000888\,(\nu-m)^2, & 1/2<\nu<89.5,\\
  0.00126\,(\nu-m)^2, & \nu\ge 89.5.
 \end{cases}
\end{equation}
The last coefficient is $0.68\cdot 0.002-0.0001$. The estimates at the nodes
follow by interpolation. On the first interval $\dist(\nu,\mathcal
I)=1-\nu\le1$. Hence the rescaling in \cite[Lemma~6.2]{gauss} gives
\begin{equation}\label{eq:gaussian-rescaling}
 \begin{aligned}
 H(k)&=\varkappa e^{-\varkappa}e^{-\pi h_0\nu}
                       \big(F_1(\nu)+F_2(\nu)\big)\\
 &\byeq{eq:normalized-slacks}{\ge}
 0.001776\,\varkappa e^{-\varkappa}e^{-\pi h_0\nu}
                   \dist(\nu,\mathcal I)^2.
 \end{aligned}
\end{equation}
This proves~\eqref{eq:strict}.

\emph{Scope of the numerical checks.} The finite interval estimates
in~\cite[Proposition~3.3 and Appendix~A]{gauss} use computer assistance. The two
verification programs were run with the input manifest of revision
\texttt{adc7f1241b} of~\cite{gauss}. The archived results identify the same
manifest. The 256-bit interval calculation completed $37{,}310$ Bernstein
comparisons and ten tail comparisons. The second program certified the scalar
inequalities using 512-bit interval arithmetic and exact rational arithmetic.
These records concern the finite inequalities. The passage
to~\eqref{eq:normalized-slacks} also uses the interpolation and analytic tail
estimates cited above.

\section*{AI use declaration}
The authors acknowledge the use of AI tools (Claude Opus 5.5 and GPT-6.2 Astra). The authors take full responsibility for
the manuscript, including its mathematical correctness and the integrity and
accuracy of its citations.

\end{document}